\documentclass[10pt,a4paper]{amsart}

\usepackage{verbatim}
\usepackage{geometry}
\newgeometry{tmargin=2.5cm, bmargin=3cm, lmargin=2.5cm, rmargin=2.5cm}

\usepackage[T1]{fontenc}
\usepackage{graphicx}
\usepackage{enumerate}
\usepackage{amsmath,amsfonts,amssymb}
\usepackage{color}
\usepackage[dvipsnames]{xcolor}
\usepackage{cite}
\usepackage{mathrsfs}
\usepackage{dsfont}
\usepackage{array,multirow}
\usepackage[colorlinks=true,linkcolor=blue,citecolor=blue,urlcolor=blue]{hyperref}

\title[Sharp Wolff potential estimates with generalized Orlicz growth]{Sharp Wolff potential estimates for measure data problems with generalized Orlicz growth}

\author{Sabri Bahrouni}\address{Sabri Bahrouni \\ Institut Sup\'erieur des Math\'ematiques Appliqu\'ees et de l'informatique de Kairouan, Avenue Assad Iben Fourat, 3100 Kairouan, Tunisia,
\texttt{e-mail: sabribahrouni@gmail.com}
}
\author{Iwona Chlebicka}\address{Iwona Chlebicka \\
Institute of Applied Mathematics and Mechanics, University of Warsaw \\ ul. Banacha 2, 02-097 Warsaw, Poland\\  \texttt{e-mail: i.chlebicka@mimuw.edu.pl}}
\author{Arttu Karppinen}\address{Arttu Karppinen \\
Institute of Applied Mathematics and Mechanics, University of Warsaw \\ ul. Banacha 2, 02-097 Warsaw, Poland\\  \texttt{e-mail: a.karppinen@uw.edu.pl}}

\subjclass[2020]{35J62, 35J92, 31C45, 35B65}
\keywords{Wolff potentials, measure data problems, H\"older continuity, Hedberg--Wolff theorem, generalized Orlicz spaces, Musielak--Orlicz spaces, double phase, nonlinear potential theory}

\date{}

\newcommand{\barint}{
         \rule[.036in]{.12in}{.009in}\kern-.16in
          \displaystyle\int  }
\def\R{{\mathbb{R}}}
\def\rp{{[0,\infty)}}
\def\vpx{{\vp(\cdot)}}
\def\vpcx{{\wt{\vp}(\cdot)}}
\def\esssup{\operatornamewithlimits{ess\,sup}}
\def\essinf{\operatornamewithlimits{ess\,inf}}
\def\rn{{\mathbb{R}^{n}}}

\newtheorem{theo}{Theorem}
\newtheorem{coro}{Corollary}[section]
\newtheorem{lem}[coro]{Lemma}
\newtheorem{prop}[coro]{Proposition}

\theoremstyle{definition}
\newtheorem{defi}[coro]{Definition}
\theoremstyle{remark}
\newtheorem{rem}[coro]{Remark}

\newcommand{\dv}{{\rm div}}
\newcommand{\opA}{{\mathcal{ A}}}
\newcommand{\wt}{\widetilde}
\newcommand{\ve}{\varepsilon}
\newcommand{\vp}{\varphi}
\newcommand{\vt}{\vartheta}
\newcommand{\vr}{\varrho}
\newcommand{\cW}{{\mathcal{W}}}
\newcommand{\cS}{{\mathcal{S}}}
\newcommand{\cZ}{{\mathcal{Z}}}
\newcommand{\supp}{{\rm supp}}
\newcommand{\Phiw}{\Phi_{\rm w}}
\newcommand{\Phic}{\Phi_{\rm c}}
\newcommand{\data}{\textit{\texttt{data}}}
\newcommand{\psmi}[1]{\big(\psi^{-}_{#1}\big)^{-1}}
\newcommand{\pspi}[1]{\big(\psi^{+}_{#1}\big)^{-1}}
\newcommand{\Wf}{\cW^{\mu}_{\vpx}}
\newcommand{\Wm}{\cW^{\mu,-}_{\vpx}}
\newcommand{\Wp}{\cW^{\mu,+}_{\vpx}}
\newcommand{\Wb}{\widehat{\cW}^{\mu,-}_{\vpx}}
\newcommand{\Ann}[2]{A(#1,#2)}
\newcommand{\Aonem}{{(A1\textrm{-meas})}}
\newcommand{\Aonemx}{{(A1\textrm{-meas})$_{x_0}$}}

\begin{document}

\begin{abstract}
We establish two-sided pointwise Wolff potential estimates for very weak solutions to measure data problems $-\dv\opA(x,Du)=\mu\ge0$ with generalized Orlicz growth, with constants independent of any norm of the solution. We identify the balance condition \Aonem\ as the one under which the potential frozen at a point controls the solution from above and from below. The standard condition (A1) does not suffice. The condition is sharp: for the double phase case $t^p+a(x)t^q$ with $a$ vanishing at rate $\alpha$ on its zero set, both estimates hold for all such coefficients if and only if $q\le p+\alpha\frac{p-1}{n-1}$, including the endpoint, whereas (A1) reads $q\le p+\alpha\frac pn$. If the comparison in \Aonem\ is required only on balls away from the point under consideration, the estimates hold with potentials frozen on annuli.

As applications, we characterize H\"older continuity of solutions and prove a Hedberg--Wolff theorem characterizing the dual space to the generalized Orlicz version of the Sobolev space.
 
\end{abstract}

\maketitle

\section{Introduction}\label{sec:intro}

We study measure data problems $-\dv\opA(x,Du)=\mu\ge0$ whose operator has generalized Orlicz growth, $\opA(x,\xi)\cdot\xi\approx\vp(x,|\xi|)$. This framework is built upon the $p$-Laplacian and covers at once its weighted, variable exponent, Orlicz, double phase, and multi-phase versions. We establish sharp pointwise estimates of solutions by Wolff-type potentials. We use them to characterize H\"older continuity of solutions and the dual of the corresponding generalized Orlicz--Sobolev space.

Potential estimates are precise tools in the analysis of measure data problems~\cite{KuMi2014}. Kilpel\"ainen and Mal\'y~\cite{KiMa92,KiMa94} showed that a nonnegative $p$-superharmonic function $u$ generating a measure $\mu$, although possibly unbounded, is controlled pointwise from above and from below by the same nonlinear potential:
\begin{equation}
    \label{wolff-p-est}
\tfrac 1c\cW_p^{\mu}(x_0,R)\leq u(x_0)\leq c\Big(\inf_{B(x_0,R)}u+\cW_p^{\mu}(x_0,R)\Big),\qquad \cW_p^{\mu}(x_0,R)= \int_0^R \left(\frac{\mu(B(x_0,r))}{r^{n-1}}\right)^{\frac{1}{p-1}}\,dr.
\end{equation}
Estimates of this type are at the heart of nonlinear potential theory \cite{adams-hedberg,hekima,HaMa2,HedWol,LiMa,Lind86,Ma,MaZi}. They were studied in various settings~\cite{Ci-pot,LuMaMa,hara,lu,Maly-Orlicz,KoKu,Mik,tru-wa,PV2}, including nonlocal and mixed local-nonlocal problems~\cite{KMS,ChYoZG-mixed}, and they yield sharp regularity results and characterizations of function spaces~\cite{BaHa,RnW,CiSch,HedWol,KiMa92}.  In the variable exponent case the counterpart of~\eqref{wolff-p-est} was obtained in~\cite{LuMaMa}, and in the Orlicz case in~\cite{CGZG-Wolff,Maly-Orlicz,ChKiLiZh} (see also~\cite{CYZG-Wolff} for systems). Gradient potential estimates are also available, see e.g.~\cite{Baroni-Riesz,DF-pot,DuMi',DuMi-lin,DuMi,KuMi-univ,KuMi2018,NP,ChKiWe-grad}.

The aim of this paper is to find the sharp potential estimates in the generalized Orlicz setting, to identify precisely when they hold, and to use them to prove a criterion for H\"older continuity of solutions and a Hedberg--Wolff-type description of the dual space.

In the generalized Orlicz setting, a new question arises, which is invisible for the $p$-Laplacian, in the variable exponent case, and in the Orlicz case. The growth $\vp(x,\cdot)$ changes from point to point, so one has to decide where the potential is to be frozen. The natural choice is the point $x_0$ at which the solution is estimated. Our first finding is that this choice is correct exactly when $\vp(x,\cdot)$ is comparable for nearby $x$ at the levels attained by the fundamental solution, namely up to $r^{-\frac{n-1}{p-1}}$ at distance $r$ from the pole. This is condition \Aonem\ below. The standard condition (A1), which governs the regularity of energy solutions, requires the comparison only in the energy range and does not suffice for measure data. For double phase functions, the two conditions correspond to two different relations between $p$, $q$, and the rate $\alpha$ at which the coefficient vanishes. In the window between them both the upper and the lower estimate with the potential frozen at a point fail (Theorem~\ref{theo:sharp}). Our second finding is that without \Aonem\ the estimates still hold with potentials frozen on annuli around $x_0$, provided that the comparison is available away from $x_0$ (Theorem~\ref{theo:annular}). In all cases the constants depend on the solution only through the mass of the measure. The proofs rest on a Harnack inequality on spheres at the levels of measure data, which we prove by the De Giorgi method (Section~\ref{ssec:harnack}). As applications, we characterize H\"older continuity of solutions by a decay condition on the measure (Theorem~\ref{theo:hold}) and prove a Hedberg--Wolff-type description of the dual space (Theorem~\ref{theo:HW}).

\subsection{Setting}
Given a bounded open set $\Omega\subset\rn$, $n\geq 2$, we consider a~Carath\'eodory function $\opA:\Omega\times \rn\to\rn$, which is monotone, that is
\begin{equation}
    \label{mon-op}
(\opA(x,\xi)-\opA(x,\eta))\cdot(\xi-\eta)>0\qquad\text{for every } \ \xi\neq\eta,
\end{equation}
and satisfies growth and coercivity conditions expressed by means of a weak $\Phi$-function $\vp$:
\begin{equation}
\label{ass-op}\begin{cases}
c_1^\opA \vp(x,|\xi|)\leq \opA(x,\xi)\cdot\xi,\\
|\opA(x,\xi)|\leq c_2^\opA \vp(x,|\xi|)/|\xi|,
\end{cases}
\end{equation}
with absolute constants $c_1^\opA,c_2^\opA>0$. We assume that $\vp$ satisfies the standard structural conditions (A0), (A1), (aInc)$_p$, (aDec)$_q$ with $1<p\le q\le n$, $p<n$, which involve constants $\beta_0,\beta_1,p,L_p,q,L_q$, see Section~\ref{ssec:basics} and \cite{hh_book}. We collect all parameters as \[\data=\data(n,c_1^\opA,c_2^\opA,\beta_0,\beta_1,p,L_p,q,L_q).\]
The model example is $\opA(x,\xi)=\frac{\vp(x,|\xi|)}{|\xi|^2}\xi$  with $\vp$ being e.g. $t^{p(x)}$, $G(t)$, $t^p+a(x)t^q$, $t^p+\sum_k a_k(x)t^{p_k}$, $t^p(1+a(x)\log({\rm e}+t))$, or their compositions, see~\cite{bcm-cv,bcm-st,IC-pocket,IC-book,CiMa,CO,comi,DFM-Invent,DFM-Duke,DiMa,hh_book,hht,kale,MR}. Nonlocal operators with nonstandard growth are studied e.g. in~\cite{ChKiWe-reg,ChKiWe-Harnack,DFMN}. We study
\begin{equation}
    \label{eq:intro:general}
-\dv \opA(x,D u)=\mu\quad\text{ with a nonnegative bounded Radon measure $\mu$}.
\end{equation}
Weak solutions to~\eqref{eq:intro:general} may not exist for general measures and distributional solutions can be wild~\cite{Serrin-pat}. Among the notions of very weak solutions~\cite{BG,bbggpv,hekima,CiMa,ACCZG,IC-book,IC-measure-data,CZG-gOp,GSZG,KKT,ChKiLiZh} we work with $\opA$-superharmonic functions, defined by the Comparison Principle with respect to $\opA$-harmonic functions (Section~\ref{ssec:sols}), cf.~\cite{hekima,Lind86} for the $p$-Laplacian and~\cite{CZG-gOp} in our setting. Relations between various notions of solutions are studied e.g. in~\cite{KKT,ChKiLiZh,FaZh1,FaZh2}. This allows us to include solutions not belonging to $W^{1,1}_{loc}$ and to dismiss restrictions like $p>2-\frac1n$. We work with two classes of $\opA$-superharmonic functions. The locally bounded ones are $\opA$-supersolutions and generate nonnegative Radon measures $\mu_u$ (Lemmas~\ref{lem:cont-supersol-are-superharm} and~\ref{lem:mu-great}). The second class consists of solutions obtained by approximation, which may be unbounded and need not belong to $W^{1,1}_{loc}$.

\begin{defi}\label{def:S}
Let $M>0$. We say that $u\in\cS_M(\Omega)$ if $u$ is the pointwise limit of a nondecreasing sequence of weak solutions $u_m\in W^{1,\vpx}_0(\Omega)$ to $-\dv\opA(x,Du_m)=f_m$, where $0\le f_m\in C_c^\infty(\Omega)$ and $\int_\Omega f_m\,dx\le M$. A nonnegative Radon measure $\mu$ on $\Omega$ is \emph{associated with} $u$ if, for some sequence $\{(u_m,f_m)\}_m$ as above, $f_m\,dx\to\mu$ weakly-$*$ in $\Omega$, i.e. $\int_\Omega\zeta f_m\,dx\to\int_\Omega\zeta\,d\mu$ for every $\zeta\in C_c(\Omega)$.
\end{defi}
As the masses are bounded, passing to a subsequence we see that every $u\in\cS_M(\Omega)$ has an associated measure, and $\mu(\Omega)\le M$  (a subsequence of $\{(u_m,f_m)\}_m$ is again admissible for $u$, and
$\mu(\Omega)\le\liminf_m\int_\Omega f_m\,dx\le M$ by lower semicontinuity
of the mass under weak-$*$ convergence). If $u$ is bounded, or if the growth restriction~\eqref{R} holds, then the associated measure is unique and $-\dv\opA(x,Du)=\mu$ in the sense of distributions (Proposition~\ref{prop:S-basic}).

Approximable solutions vanish on $\partial\Omega$ in the sense that all their truncations belong to $W^{1,\vpx}_0(\Omega)$. Their superlevel sets are uniformly small in terms of $M$, they are $\opA$-harmonic away from the support of the measure, and the bounded ones are weak solutions with data in $(W^{1,\vpx}_0(\Omega))'$, see Section~\ref{ssec:approx}. It is the zero boundary values that make the upper potential estimate available on all small balls without any additional condition. Note that every weak solution $u\in W^{1,\vpx}_0(\Omega)$ to $-\dv\opA(x,Du)=f$ with $0\le f\in C_c^\infty(\Omega)$ belongs to $\cS_M(\Omega)$ for $M\ge\int_\Omega f\,dx$ (take the constant sequence).

\subsection{The main result: sharp Wolff potential estimates}
Let $\psi(x,t)=\vp(x,t)/t$ and let $\psi^{-1}(x,\cdot)$ be the left-continuous generalized inverse of $\psi(x,\cdot)$. The Wolff potential of a nonnegative Radon measure $\mu$ is
\begin{equation}
\label{Wolff-potential}
\Wf(x_0,R)=\int_0^R \psi^{-1}\left(x_0,\frac{\mu(B(x_0,r))}{r^{n-1}}\right)\,dr.
\end{equation}
In the $p$-Laplace case it is $\cW^\mu_p$ from~\eqref{wolff-p-est} and~\cite{KiMa92,KiMa94}, in the Orlicz case $\vp(x,t)=G(t)$ it is comparable to $\int_0^Rg^{-1}(\mu(B(x_0,r))r^{1-n})\,dr$, $g=G'$, from~\cite{CGZG-Wolff,Maly-Orlicz,ChKiLiZh}, while for $\vp(x,t)=t^{p(x)}$ it is the potential used in~\cite{LuMaMa}. As $\vp$ is only measurable in $x$, we evaluate the potential at \emph{regular points} of $\vp$, i.e. points $x_0$ at which $\vp(x_0,\cdot)$ is comparable to the essential infimum and supremum of $\vp(\cdot,t)$ on every ball centred at $x_0$ (Definition~\ref{def:regular}). Almost every point is regular, and every point is regular if $\vp$ is continuous in $x$.\newline

{\bf Anti-jump assumption tied to very weak solutions. } The key condition is (A1) extended to the range of levels attained by measure data:
\begin{itemize}
\item[\Aonem] for every $\Lambda\ge1$ there exists $c_\Lambda\ge1$ such that for every ball $B_r$ with $r\le1$
\[
\vp^+_{B_{4r}}(t)\le c_\Lambda\,\vp^-_{B_r}(t)\qquad\text{for}\quad t\in\big[1,\Lambda\, r^{-\frac{n-1}{p-1}}\big],
\]
\end{itemize}
where $\vp^+_B(t)=\esssup_{x\in B\cap\Omega}\vp(x,t)$ and $\vp^-_B(t)=\essinf_{x\in B\cap\Omega}\vp(x,t)$. \newline

Condition (A1) (via its consequence~\eqref{(A1-n)}) gives the same comparison only for $t\le r^{-1}$, which is the energy range. For measure data the relevant levels are larger: for the Dirac measure $\mu(B_r)/r^{n-1}=r^{1-n}$ and $\psi^{-1}(r^{1-n})\approx r^{-\frac{n-1}{p-1}}$. In the terminology of~\cite{bhhk}, (A1) is the condition (A1-$\omega$) with $\omega=\vp$, while \Aonem\ corresponds to (A1-$\omega$) with $\omega(t)=t^{\frac{n(p-1)}{n-1}}$, i.e. to (A1-$s_*$) for the limiting exponent $s=\frac{n(p-1)}{n-p}$ of supersolutions introduced there. Note that $\frac{n(p-1)}{n-1}$ is the borderline integrability exponent of gradients of solutions with measure data. Thus (A1) is adapted to energy solutions and \Aonem\ to measure data solutions.
Condition \Aonem\ holds in the Orlicz case and for $\log$-H\"older continuous variable exponents. In the double phase case $t^p+a(x)t^q$ whose coefficient decays at rate $\alpha>0$ on its zero set in the sense of~\eqref{Z-alpha} below, it holds provided $q\le p+\alpha\frac{p-1}{n-1}$, see Lemma~\ref{lem:dp-Z}. This applies to all $a\in\cZ^\alpha$, $\alpha>0$, described below, in particular to all nonnegative $a\in C^{0,\alpha}$, $\alpha\in(0,1]$.\newline

Our main result reads as follows.

\begin{theo}[Sharp Wolff potential estimates]\label{theo:main}
Suppose $\vp \in \Phiw(\Omega)$ satisfies (A0), (A1), \Aonem, (aInc)$_p$, and (aDec)$_q$ with $1<p\le q\leq n$, $p<n$, and $\opA$ satisfies~\eqref{mon-op}--\eqref{ass-op}. Let $M>0$ and $R_\cW:=\frac1{32}$. There exist $C_L,C_U>0$, depending only on $\data$, $M$, $|\Omega|$, and the function $\Lambda\mapsto c_\Lambda$ in \Aonem, such that the following holds. Let $B(x_0,2R) \Subset\Omega$ with $R\in(0,R_\cW)$, let $x_0$ be a regular point of $\vp$, and let $u$ be an $\opA$-superharmonic function in $\Omega$ which is nonnegative in $B(x_0,2R)$. Assume that either
\begin{enumerate}[(a)]
\item $u$ is locally bounded in $\Omega$ and $\mu=\mu_u$, or
\item $u\in\cS_M(\Omega)$ and $\mu$ is a measure associated with $u$,
\end{enumerate}
and that $\mu(B(x_0,2R))< M$. Then
\begin{equation}
\label{eq:main-low} \tfrac1{C_L}\,\Wf(x_0,R)-C_LR\leq u(x_0 ).
\end{equation}
If, moreover, in case {\rm(a)} the radius $R$ is admissible for $u$ at $x_0$ in the sense that
\begin{equation}\label{UR}
S_R\le R^{\,1-\frac{n-1}{p-1}},\qquad\text{where}\quad S_R:=\max\Big\{R,\ \sup_{B(x_0,\frac38R)\setminus\overline{B(x_0,\frac14R)}}u\Big\},
\end{equation}
then (in both cases) for every $\lambda\in[0,\inf_{B(x_0,2R)}u]$
\begin{equation}
\label{eq:main-up} u(x_0 )-\lambda\leq C_U\left( \inf_{B(x_0,R/3)} u-\lambda+\Wf(x_0,2R)+R\right).
\end{equation}
\end{theo}

We point out that the constants $C_L,C_U$ do not depend on any norm of $u$. They depend on $u$ only through the upper bound $M$ for the mass of the measure. For nonnegative $u$, the term $\inf_{B(x_0,R/3)}u$ in~\eqref{eq:main-up} is not larger than $3^n$ times  the average $\barint_{B(x_0,R)}|u|\,dx$ which appears in the upper bound of~\cite[Theorem~1.10]{Baroni} for signed data in the double phase case. The alternative in the upper bound is explained in Section~\ref{ssec:method}. If $u\le S$ in $B(x_0,R)$ with $S\ge1$, then~\eqref{UR} holds for all $R\le S^{-\frac{p-1}{n-p}}$, (indeed, with $m=\frac{n-1}{p-1}$, $\max\{R,S\}\le R^{1-m}$ is equivalent to
$R\le S^{-1/(m-1)}$, and $m-1=\frac{n-p}{p-1}$). In particular, the upper bound applies on all sufficiently small balls to every locally bounded solution, and to every approximable solution. Theorem~\ref{theo:main} is the full counterpart of~\eqref{wolff-p-est} and of~\cite[Theorem~2]{CGZG-Wolff}.

\subsection{Optimality: (A1) is not enough}
The following result shows that the extension \Aonem\ of (A1) cannot be dropped, and that it is optimal for double phase problems. It is based on the general estimate of Theorem~\ref{theo:annular} below.

Following~\cite{BCDFM}, for $\alpha>0$ we say that a measurable $a:\Omega\to[0,\infty)$ satisfies the \emph{$\cZ^\alpha$-condition} if there is $C_a\ge1$ such that
\begin{equation}\label{Z-alpha}
a(x)\le C_a\big(a(y)+|x-y|^\alpha\big)\qquad\text{for a.e. }x,y\in\Omega\,.
\end{equation}
For given $C_0$ let $\cZ_a^{C_0}$ be the class of  functions $a:\Omega\to[0,1]$ satisfying~\eqref{Z-alpha} with $C_a\le C_0$.

Condition~\eqref{Z-alpha} quantifies the rate at which $a$ may decay near its zero set. For $\alpha\in(0,1]$, every nonnegative $a\in C^{0,\alpha}$ satisfies~\eqref{Z-alpha} with $C_a=\max\{1,[a]_{C^{0,\alpha}}\}$. For $\alpha>1$, the condition has no H\"older interpretation. It is satisfied e.g. by $a={\rm dist}(\cdot,E)^\alpha$ for any closed set $E$, with $C_a=2^{\alpha-1}$. As $\Omega$ is bounded, \eqref{Z-alpha} implies $a\in L^\infty(\Omega)$. We express the restrictions on the exponents as lower bounds on the decay rate required to reach a given $q$, namely
\begin{equation}\label{alpha-thresholds}
\alpha_{\rm A1}(p,q,n):=\frac{n(q-p)}{p}\qquad\text{and}\qquad \alpha_{\rm meas}(p,q,n):=\frac{(n-1)(q-p)}{p-1}\,.
\end{equation}
For double phase functions with coefficients satisfying~\eqref{Z-alpha}, condition (A1) holds if $\alpha\ge\alpha_{\rm A1}$, i.e. $q\le p+\alpha\frac pn$, and \Aonem\ holds if $\alpha\ge\alpha_{\rm meas}$, i.e. $q\le p+\alpha\frac{p-1}{n-1}$ (Lemma~\ref{lem:dp-Z}). As $\frac{n-1}{p-1}>\frac np$ for $p<n$, we have $\alpha_{\rm meas}>\alpha_{\rm A1}$. The threshold $\alpha_{\rm meas}$ is the limiting case $s\to\frac{n(p-1)}{n-p}$ of the condition $\alpha\ge(\frac ns+1)(q-p)$, under which Benyaiche, Harjulehto, H\"ast\"o, and Karppinen~\cite[Corollary~1.5]{bhhk} proved the weak Harnack inequality for supersolutions in $L^s$, and showed its sharpness~\cite[Section~5]{bhhk}. For $a\in C^{0,\alpha}$, the strict condition $\alpha>\alpha_{\rm meas}$, i.e. $\frac{q-1}{p-1}<1+\frac{\alpha}{n-1}$, was introduced by Song and Youn~\cite{Song} in the degenerate case $2\le p\le n$, and by Song, Youn, and Zatorska-Goldstein~\cite{SYZG} in the singular case $2-\frac1n<p<2$, to obtain gradient estimates for solutions obtained as limits of approximations. Very recently, Baroni~\cite{Baroni} developed a potential theory for double phase equations with $a\in C^{0,\alpha}$, $\alpha\in(0,1]$, signed measure data, and a quantitatively monotone operator. He proved linear Riesz potential bounds for the flux, a criterion for $C^1$-regularity, and, in the strict range $\alpha>\alpha_{\rm meas}$ (for $p\le n$), the upper bound $|u(x_0)|\le c\int_0^R h_{x_0}^{-1}(|\mu|(B_\rho(x_0))\rho^{1-n})\,d\rho+c\barint_{B_R(x_0)}|u|\,dx$ with $h_{x_0}(t)=t^{p-1}+a(x_0)t^{q-1}$, where the constants depend also on $\int_{\Omega_1}h(x,Du)\,dx$ for a set $\Omega_1\Subset\Omega$. In the double phase case our contribution is the following. We include the endpoint $\alpha=\alpha_{\rm meas}$. We prove the lower bound as well, so that the estimates are two-sided. Our constants do not depend on any norm of the solution. The operator is only strictly monotone. The coefficient may vanish at any rate $\alpha>0$, also $\alpha>1$. Finally, we show that the range $\alpha\ge\alpha_{\rm meas}$ cannot be enlarged (Theorem~\ref{theo:sharp}).

\begin{theo}[Optimality for the double phase]\label{theo:sharp}
Let $1<p<q\le n$, $\alpha>0$, $C_0=C_0(n,p,q,\alpha)$ be sufficiently large, and $\Omega=B(0,1)$. Suppose that $\alpha\ge\alpha_{\rm A1}(p,q,n)$, so that, by Lemma~\ref{lem:dp-Z}, $\vp_a(x,t)=t^p+a(x)t^q$ satisfies (A0), (A1), (aInc)$_p$, and (aDec)$_q$ for every $a\in\cZ_a^{C_0}$, with constants depending only on $n,p,q,\alpha,C_0$. Let $\opA_a(x,\xi)=\vp_a(x,|\xi|)|\xi|^{-2}\xi$.
\begin{enumerate}[(i)]
\item If $\alpha\ge\alpha_{\rm meas}(p,q,n)$, then every $\vp_a$ with $a\in\cZ_a^{C_0}$ satisfies \Aonem\ with $c_\Lambda$ depending only on $n,p,q,\alpha,C_0,\Lambda$, and Theorem~\ref{theo:main} applies.
\item If $\alpha<\alpha_{\rm meas}(p,q,n)$, then both estimates of Theorem~\ref{theo:main} fail, even for nonnegative continuous weak solutions $u_d\in W^{1,\vpx}_0(\Omega)$ to $-\dv\opA(x,Du_d)=f_d$, where $0\le f_d\in C_c^\infty(\Omega)$, $\int_\Omega f_d\,dx=1$, and $\mu_d=f_d\,dx$ is a mollified Dirac measure:
\begin{enumerate}[(a)]
\item for $a(x)=|x|^\alpha$, $\opA=\opA_a$, and $f_d$ concentrated near a point $y_d$ with $|y_d|=d$, we have
\[
\frac{u_d(0)}{\cW^{\mu_d}_{\vp_a(\cdot)}(0,R)}\to0\qquad\text{as }\ d\to0{,}
\]
\item for $a_d(x)=d^\alpha\min\{1,(d/|x|)^{\vartheta}\}$ with a sufficiently large $\vartheta=\vartheta(n,p,q,\alpha)$, $\opA=\opA_{a_d}$, and $f_d$ concentrated near a point $y_d$ with $|y_d|=d/2$, we have
\[
\frac{u_d(0)}{\inf_{B(0,R/3)}u_d+\cW^{\mu_d}_{\vp_{a_d}(\cdot)}(0,2R)+R}\to\infty\qquad\text{as }\ d\to0.
\]
\end{enumerate}
\end{enumerate}
\end{theo}
Both coefficients belong to $\cZ_a^{C_0}$ and satisfy the comparison condition \Aonemx\ of Section~\ref{ssec:annular-intro} at $x_0=0$ with constants independent of $d$, see Section~\ref{sec:sharp}. Hence Theorem~\ref{theo:annular} applies to them. The window $\alpha_{\rm A1}\le\alpha<\alpha_{\rm meas}$, i.e. $p+\alpha\frac{p-1}{n-1}<q\le p+\alpha\frac pn$, is nonempty, and there (A1) holds while the sharp estimates fail. The faster $a$ vanishes on its zero set, the further apart $p$ and $q$ may be, and this holds for every $\alpha>0$. In particular, the range keeps growing for $\alpha>1$, where~\eqref{Z-alpha} has no H\"older interpretation. The mechanism is transparent: the flux of $\opA(x,Du)$ passes through spheres around $x_0$, not through $x_0$ itself. In (a) the coefficient vanishes only at the center, so the potential frozen at $x_0$ sees $p$-growth, while the solution feels $a\approx r^\alpha$ on the spheres of radius $r$. In (b) the coefficient is large only in a small neighbourhood of $x_0$, which the flux on larger spheres does not see. The dichotomy is also visible in the radial fundamental solution for $a(x)=|x|^\alpha$ and $\mu=\delta_0$ computed in~\cite[Section~2]{Baroni}: for $\alpha>\alpha_{\rm meas}$ its gradient behaves near the pole like the $p$-Laplacian profile $r^{-\frac{n-1}{p-1}}$, while for $\alpha<\alpha_{\rm meas}$ it follows the weighted $q$-profile $r^{-\frac{n+\alpha-1}{q-1}}$. Example (a) quantifies this observation for data concentrated at distance $d$ from the point where the potential is frozen. The failure of the upper bound in (b) has no counterpart there.

The decay rate also identifies the correct lower bound. Under (A1), i.e. for $\alpha\ge\alpha_{\rm A1}$, and \Aonemx, the solution is bounded from below at regular points by the potential frozen at $x_0$ in which the coefficient $a(x_0)$ is replaced, at scale $r$, by $a(x_0)+r^\alpha$ (Corollary~\ref{coro:dp-lower}). This lower bound is attained in example (ii)(a). Expressing the admissible range through the decay rate of the coefficient is natural also in the existence theory for parabolic double phase problems with measure data, cf.~\cite{BCSS}.

\subsection{The general case: potentials frozen on annuli}\label{ssec:annular-intro}
Without \Aonem\ the natural objects are potentials frozen on annuli, and the comparison of $\vp(x,\cdot)$ at the levels of measure data is needed only away from the point $x_0$:
\begin{itemize}
\item[\Aonemx] for every $\Lambda\ge1$ there exists $c_\Lambda\ge1$ such that for every ball $B(y,r)$ with $r\le1$ and $|y-x_0|\ge8r$
\[
\vp^+_{B(y,4r)}(t)\le c_\Lambda\,\vp^-_{B(y,r)}(t)\qquad\text{for}\quad t\in\big[1,\Lambda\, r^{-\frac{n-1}{p-1}}\big].
\]
\end{itemize}
Clearly, \Aonem\ implies \Aonemx\ for every $x_0$. For $\vp(x,t)=t^p+|x|^\alpha t^q$ and $x_0=0$, condition \Aonemx\ holds for every $\alpha>0$ with $c_\Lambda=(12/7)^\alpha$, while \Aonem\ requires $\alpha\ge\alpha_{\rm meas}$. Indeed, if $|y|\ge8r$, $x\in B(y,4r)$ and $x'\in B(y,r)$, then
$|x|\le\frac32|y|$ and $|x'|\ge\frac78|y|$, so $|x|^\alpha\le(\frac{12}{7})^\alpha|x'|^\alpha$.
Hence $\vp^+_{B(y,4r)}(t)\le(\frac{12}{7})^\alpha\vp^-_{B(y,r)}(t)$ for all $t>0$,
with no restriction on $\Lambda$. For $x_0\in\Omega$ and $r>0$ let
\[
\Ann{x_0}{r}=B(x_0,4r)\setminus\overline{B(x_0,r/12)},\]\[\psi^\pm_E(t)=\frac{\vp^\pm_E(t)}{t},\quad \vp^+_E(t)=\esssup_{x\in E\cap\Omega}\vp(x,t),\ \ \vp^-_E(t)=\essinf_{x\in E\cap\Omega}\vp(x,t),
\]
for a measurable set $E$, and define
\begin{equation}
\label{Wolff-pm}\begin{split}
\Wp(x_0,R)&=\int_0^R \pspi{\Ann{x_0}{r}}\left(\frac{\mu(B(x_0,r))}{r^{n-1}}\right)\,dr\\& \le\ \Wm(x_0,R)=\int_0^R \psmi{\Ann{x_0}{r}}\left(\frac{\mu(B(x_0,r))}{r^{n-1}}\right)\,dr.
\end{split}
\end{equation}
The gap between the two potentials measures the oscillation of $\vp$ in the spatial variable on annuli, at the levels attained by the measure. Note that the center $x_0$ plays no role in the freezing.
\begin{theo}[Wolff potential estimates with potentials frozen on annuli] 
\label{theo:annular}
Suppose $\vp \in \Phiw(\Omega)$ satisfies (A0), (A1), (aInc)$_p$, and (aDec)$_q$ with $1<p\le q\leq n$, $p<n$, and $\opA$ satisfies~\eqref{mon-op}--\eqref{ass-op}. Let $M>0$, $R_\cW:=\frac14$, $B(x_0,2R) \Subset\Omega$ with $R\in(0,R_\cW)$, and suppose that $\vp$ satisfies \Aonemx. There exist $C_L,C_U>0$, depending only on $\data$, $M$, $|\Omega|$, and the function $\Lambda\mapsto c_\Lambda$ in \Aonemx, such that the following holds. Let $u$ and $\mu$ be as in {\rm(a)} or {\rm(b)} of Theorem~\ref{theo:main}, with $u\ge0$ in $B(x_0,2R)$ and $\mu(B(x_0,2R))< M$. Then
\begin{equation}
\label{eq:u-est-low} \tfrac1{C_L}\,\Wp(x_0,R)-C_LR\leq u(x_0 ).
\end{equation}
If, moreover, in case {\rm(a)} the radius $R$ is admissible for $u$ at $x_0$ in the sense of~\eqref{UR}, then (in both cases) for every $\lambda\in[0,\inf_{B(x_0,2R)}u]$
\begin{equation}
\label{eq:u-est} u(x_0 )-\lambda\leq C_U\left( \inf_{B(x_0,R/3)} u-\lambda+\Wm(x_0,2R)+R\right).
\end{equation}
\end{theo}

Theorem~\ref{theo:main} follows from Theorem~\ref{theo:annular} and a comparison of potentials under \Aonem\ (Lemma~\ref{lem:capping}), which we call \emph{level capping}.

\subsection{Applications}
The first application characterizes locally H\"older continuous solutions by the following density condition:
\begin{equation}
    \label{mu-control}
\mu(B(x,r))\leq c\, r^{-\theta}\int_{B(x,r)} \vp(y,r^{\theta-1})\,dy\quad\text{for some }\theta\in(0,1)\text{ and all sufficiently small } r>0.\end{equation}
It is a natural generalized Orlicz version of the Morrey-type condition $\mu(B(x,r))\le cr^{n-p+\theta(p-1)}$, known to be equivalent to H\"older continuity of $p$-superharmonic functions~\cite{kil,RaZi}. It also appears in the study of removable sets~\cite{Car,kizo,ChKa,ChDF,KuMiNy,BESS}. On this scale the levels are $r^{\theta-1}\le r^{-1}$, i.e. they stay in the energy range. Nevertheless, our proof of the potential estimates relies on \Aonem.
\begin{theo}[H\"older criterion]
\label{theo:hold}
Let $\vp$ and $\opA$ be as in Theorem~\ref{theo:main}. Suppose $u$ is a nonnegative $\opA$-superharmonic function in $\Omega$ and either $u$ is locally bounded and $\mu=\mu_u$, or $u\in\cS_M(\Omega)$ for some $M>0$ and $\mu$ is a measure associated with $u$. Then\begin{enumerate}[(i)]
    \item  if $u\in C^{0,\theta}_{loc}(\Omega)$ with certain $\theta\in(0,1)$, then ${\mu}$ satisfies~\eqref{mu-control}, locally uniformly with respect to the center.
\item if $\mu$ satisfies \eqref{mu-control}, locally uniformly with respect to the center, then $u$ is locally H\"older continuous in $\Omega$, with an exponent $\gamma\in(0,\frac\theta2]$ depending only on $\data$, $\theta$, and the constant in~\eqref{mu-control}.
\end{enumerate}
\end{theo}
In particular, every approximable solution generating a measure satisfying~\eqref{mu-control} is H\"older continuous. H\"older continuity of local quasiminimizers of $w\mapsto\int\vp(x,|Dw|)\,dx$, corresponding to $\mu\equiv0$, was established in~\cite{hht,hhl}, see also~\cite{HaOk,kale,wlz} and~\cite{AcMi,bcm-st,Byun3,DF-pot,DF-Oh,GiPaRaTa}. In Table~\ref{tab:examples} we have collected specializations of Theorem~\ref{theo:hold}. The results are sharp in the power, variable exponent, and Orlicz cases, and to our best knowledge they are new in the variety of special cases ranging from double phase, variable exponent double phase, Orlicz double phase, multi-phase, as well as their compositions.

\begin{rem}[On the alternative assumption in (ii)]\label{rem:bdd}
Local boundedness, or membership in $\cS_M(\Omega)$, enters Theorem~\ref{theo:hold}(ii) through the upper bound~\eqref{eq:u-est}: at the largest scale we apply the Harnack inequality to one auxiliary $\opA$-harmonic function, which in the generalized Orlicz setting requires a bound on its level (see Section~\ref{ssec:method}), and through the very definition of the measure. In the Orlicz case no such condition is needed and the assumption can be dropped, cf.~\cite[Corollaries~2.11--2.12]{CGZG-Wolff}.   Uniqueness of $\opA$-superharmonic functions generating a given measure is not known in general, even for the $p$-Laplacian.
\end{rem}

\begin{table}
\resizebox{\textwidth}{!}{%
\begin{tabular}{|c|c|c|}
\hline
\multirow{2}{*}{\bf{Parameters}} & \bf{Problem} & \bf{Refs for problem} \\ \cline{2-3}
& \bf{Density condition on $\mu$} & \bf{Refs for density} \\
\hline
\hline
\multirow{6}{*}{$1<p \leq  n$} &\multirow{4}{*}{$- \dv\left( w(x)|D u|^{p-2} D u\right)=\mu$ } & \multirow{2}{*}{\cite{BG,bbggpv,HaMa2,hara,hekima}}\\
& & \\
& &\multirow{2}{*}{\cite{HedWol,KiMa92,KiMa94,Mik,KoKu,LiMa}} \\
& & \\ \cline{2-3}
& \multirow{2}{*}{$\begin{array}{c@{}} \mu (B(x,R)) \leq c R^{n-p+\theta(p-1)}\end{array}$}& \multirow{2}{*}{\cite{Car,kil,kizo,RaZi}} \\
& & \\
\hline
\hline
\multirow{4}{*}{$\begin{array}{c@{}c@{}}1<p\leq n \\ \alpha \in \R\end{array}$} &\multirow{2}{*}{$-\dv\left( w(x)|D u|^{p-2}\log^\alpha({\rm e}+|D u|)  D u\right) = \mu$ } & \multirow{2}{*}{\cite{Baroni-Riesz,CiMa}}\\
& & \\ \cline{2-3}
& \multirow{2}{*}{$\begin{array}{c@{}}\mu(B(x,R))\leq  c R^{n-p+\theta(p-1)}\log^\alpha({\rm e}+R^{\theta-1}) \end{array}$}& \multirow{2}{*}{\cite{CGZG-Wolff,ChKa}} \\
& & \\
\hline \hline
\multirow{4}{*}{$G\in \Delta_2\cap \nabla_2$} &\multirow{2}{*}{$-\dv\left(w(x)\frac{G(|D u|)}{|D u|^2}  D u\right) = \mu$ } & \multirow{2}{*}{\cite{Baroni-Riesz,Byun1,Byun2,CiMa,CO,DiMa}}\\
& & \\ \cline{2-3}
& \multirow{2}{*}{$\begin{array}{c@{}}\mu(B(x,R))\leq c R^{n-\theta} G(R^{\theta-1}) \end{array}$}& \multirow{2}{*}{\cite{CGZG-Wolff,CYZG-Wolff,ChKa,ChLy,ZFZ}} \\
& & \\
\hline \hline
\multirow{5}{*}{$\begin{array} {c@{}c@{}c@{}} &1<p\leq q\leq n \\ &  a\in \cZ^{\alpha}, \alpha>0 \\&q\leq p+\alpha\tfrac{p-1}{n-1} \end{array}$} &\multirow{2}{*}{$-\dv\left(w(x)\big(|{Du}|^{p-2}+a(x)|{Du}|^{q-2}\big)Du\right) = \mu$} & \multirow{2}{*}{\cite{bcm-cv,BCDFM,comi}}\\
& & \\ \cline{2-3}
& \multirow{3}{*}{$\begin{array} {r@{}l@{}} &\mu(B(x,R))\leq c  R^{n-p+\theta(p-1)}+ R^{-q+\theta(q-1)}\displaystyle \int_{B(x,R)} a(y) \, dy \end{array}$}& \multirow{3}{*}{\cite{ChDF,ChKa}} \\
& & \\
& & \\
\hline \hline
\multirow{5}{*}{$\begin{array} {c@{}c@{}c@{}} &1<p\leq p_1\leq p_2\leq \dots\leq n \\ &  a_k\in \cZ^{\alpha_k}, \alpha_k>0 \\&p_k\leq p+\alpha_k\tfrac{p-1}{n-1} \end{array}$} & \multirow{2}{*}{$-\dv\left(w(x)\big(|{Du}|^{p-2}+\sum_{k=1}^m a_k(x)|{Du}|^{p_k-2}\big)Du\right) = \mu$} & \multirow{2}{*}{\cite{DF-Oh,DF-grad,FaRaZhZh,BC}} \\
& & \\ \cline{2-3}
                  & \multirow{3}{*}{$\begin{array} {r@{}l@{}} &\mu(B(x,R))\leq c  R^{n-p+\theta(p-1)}+ \sum_{k=1}^m\left( R^{-p_k+\theta(p_k-1)}\displaystyle \int_{B(x,R)} a_k(y) \, dy\right) \end{array}$} & \multirow{3}{*}{\cite{ChKa}} \\
                  & & \\
                  & & \\
\hline
\hline
\multirow{5}{*}{$\begin{array} {c@{}c@{}} 1<p\leq n \\ 0\leq a \in \mathcal{P}_\text{log} \end{array}$} &\multirow{2}{*}{$-\dv\left(w(x)|{Du}|^{p-2}(1+a(x)\log(e+|{Du}|))Du\right) = \mu$} & \multirow{2}{*}{\cite{bcm-st,BaCh}}\\
& & \\ \cline{2-3}
& \multirow{3}{*}{$\begin{array} {c@{}c@{}} &\mu(B(x,R))\leq c  R^{-p+\theta(p-1)}  \displaystyle\int_{B(x,R)} 1 + a(y)\log\left({\rm e}+ R^{\theta-1}\right) \, dy \end{array}$}& \multirow{3}{*}{\cite{ChKa}} \\
& & \\
& & \\
\hline \hline
\multirow{5}{*}{$\begin{array} {c@{}c@{}} 1&<p_-\leq p\leq n \\ & p\in \mathcal{P}_\text{log}\\ \end{array}$} &\multirow{2}{*}{$-\dv\left( w(x)|{Du}|^{p(x)-2}Du\right) = \mu$} & \multirow{2}{*}{\cite{AcMi,LuMaMa}}\\
& & \\ \cline{2-3}
& \multirow{3}{*}{$\begin{array} {r@{}l@{}} \mu(B(x,R)) &\leq c  \displaystyle\int_{B(x,R)} R^{-p(y)+\theta(p(y)-1)} \,dy\end{array}$}& \multirow{3}{*}{\cite{ChKa,Lya}} \\
& & \\
& & \\
\hline
\hline
\multirow{7}{*}{Theorem~\ref{theo:hold}} &\multirow{4}{*}{$-\dv\left(w(x)\frac{\vp(x,|D u|)}{|D u|^2}  D u\right) = \mu$} & \multirow{2}{*}{\cite{yags,RnW,bhhk,badi,Byun3,IC-pocket,IC-book,BC}} \\
& & \\
& &\multirow{2}{*}{\cite{GSZG,hhl,hht,hh-zaa,hh_book,HaOk,kar,kale,MR,wlz}} \\
& & \\ \cline{2-3}
& \multirow{3}{*}{$\begin{array}{r@{}} \mu(B(x,R))\leq c R^{-\theta}\displaystyle\int_{B(x,R)}\vp\left(y,R^{\theta-1}\right)\,dy\end{array}$}& \multirow{3}{*}{\cite{ChKa}} \\
& & \\
& & \\
\hline	
\end{tabular}
}
\medskip{}
\caption{Conditions on $\mu$ that by Theorem~\ref{theo:hold} are equivalent to H\"older continuity of (locally bounded or approximable) $\opA$-superharmonic functions. In every example $0<w\in L^\infty(\Omega)$ is separated from zero, $a\in\cZ^\alpha$ means~\eqref{Z-alpha}, and the condition on $\mu$ holds for all sufficiently small $R>0$, some $\theta\in(0,1)$, and an absolute constant $c>0$. In every example, the lower growth exponent is smaller than $n$, and \Aonem\ is satisfied.
}\label{tab:examples}
\end{table}

The second application is a Hedberg--Wolff-type theorem. The theorem of Hedberg and Wolff~\cite{HedWol} states that a nonnegative measure $\mu$ compactly supported in $\Omega$ belongs to $W^{-1,p'}(\Omega)$ if and only if $\int_\Omega\cW^\mu_p(x,R)\,d\mu(x)<\infty$ for some $R>0$, see also~\cite{adams-hedberg}. Its variable exponent version was given in~\cite{LuMaMa} and the Orlicz one in~\cite[Theorem~3]{CGZG-Wolff}. In the general case we use the potential
\[
\Wb(x_0,R)=\int_0^R \psmi{B(x_0,5r)}\left(\frac{\mu(B(x_0,r))}{r^{n-1}}\right)\,dr\ \ge\ \Wm(x_0,R),
\]
which is frozen on balls. This is needed to transfer bounds from the support of $\mu$ to nearby points.
\begin{theo}[Hedberg--Wolff-type theorem]\label{theo:HW}
Let $\vp$ and $\opA$ be as in Theorem~\ref{theo:main} and let $\mu$ be a nonnegative bounded Radon measure compactly supported in $\Omega$. Then
\[
\mu\in(W^{1,\vpx}_0(\Omega))'\quad\iff\quad\int_\Omega\Wb(x,R)\,d\mu(x)<\infty\ \text{ for some (equivalently, every) }R>0.
\]
If $\mu$-a.e. point is regular for $\vp$ (e.g. $\vp$ is continuous in $x$), then the same equivalence holds with $\Wf$ in place of $\Wb$.
\end{theo}
%In the Orlicz case we recover~\cite[Theorem~3]{CGZG-Wolff}.
The two applications are related: compactly supported measures satisfying~\eqref{mu-control} uniformly have bounded potentials $\Wb(\cdot,R)$ (by the argument in the proof of Theorem~\ref{theo:hold}), so by Theorem~\ref{theo:HW} they belong to $(W^{1,\vpx}_0(\Omega))'$.

\subsection{Methods: what is different from the Orlicz case}\label{ssec:method}
Our general scheme follows~\cite{CGZG-Wolff}, which builds on~\cite{KiMa92,KoKu,tru-wa} and on the potential theory for operators with generalized Orlicz growth developed in~\cite{CZG-gOp}. The lack of homogeneity of the operator, common to the Orlicz and generalized Orlicz cases, is handled as there: we never rescale solutions and we keep track of additive terms of order $R$. Let us explain the heuristics and point out the new difficulties, which are all related to the dependence of $\vp$ on the spatial variable.

\medskip

\noindent\textbf{Heuristics.} Let $u\ge0$ solve $-\dv\opA(x,Du)=\mu$, and let $B_k=B(x_0,R_k)$ with $R_k=2^{1-k}R$. The measure of a ball equals the flux of $\opA(x,Du)$ through its boundary, so by~\eqref{ass-op} heuristically
\[
\mu(B_{k})\approx \int_{\partial B_k}\psi(x,|Du|)\,d\sigma,\qquad |Du|\approx\frac{\text{increment of $u$ across the $k$-th annulus}}{R_k}.
\]
Inverting, the increment of $u$ across the annulus is of order $R_k\,\psi^{-1}\big(\,\cdot\,,\mu(B_k)/R_k^{n-1}\big)$, where $\psi$ is evaluated on the annulus, and summation over $k$ gives a Wolff potential. In the Orlicz case $\psi^{-1}=g^{-1}$ does not depend on $x$ and the potential is canonical.

\medskip

\noindent\textbf{Difference 1: where to freeze.} In the generalized Orlicz case the heuristics show that the point at which $\psi$ is evaluated runs through annuli around $x_0$, and not through $x_0$. The potential frozen at $x_0$ is correct exactly when $\vp(x,\cdot)$ on these annuli is comparable to $\vp(x_0,\cdot)$ at the levels actually attained. (A1) guarantees this only in the energy range $t\lesssim r^{-1}$, while measure data solutions attain levels up to $r^{-\frac{n-1}{p-1}}$. Theorem~\ref{theo:sharp} shows that this is not a technical artefact. Our proofs naturally freeze $\vp$ on annuli. In the lower bound we estimate the flux from above by the energy of an auxiliary function, controlled by the Caccioppoli inequality on the support of the gradient of a cut-off function. This is an annulus, and it produces $\sup_x\vp(x,\cdot)$ over it. In the upper bound we estimate the flux from below by the energy of a truncated auxiliary function, whose gradient lives on an annulus. The Jensen inequality produces $\inf_x\vp(x,\cdot)$ over it. The resulting one-step inequalities read
\[
R_k\,\pspi{B_k\setminus\frac23B_k}\Big(\frac{\mu(B_{k+1})}{R_k^{n-1}}\Big)\lesssim \min_{\partial B_{k+1}}u-\min_{\partial B_k}u+R_k,\qquad
\max_{\partial \frac 43 B_{k+2}}v-\max_{\partial \frac 43 B_{k+1}}v\lesssim R_k\,\psmi{E_k}\Big(\frac{\mu(B_k)}{R_k^{n-1}}\Big)+R_k,
\]
see~\eqref{g-est} and~\eqref{Lk-est}, where $E_k=\frac43B_{k+1}\setminus\overline{\frac43B_{k+2}}$ and $v$ is a Poisson modification of $u$, $\opA$-harmonic in annuli $\frac32B_k\setminus\overline{B_k}$~\cite{tru-wa,KoKu}. Under \Aonem\ we pass from annuli to the point by \emph{level capping} (Lemma~\ref{lem:capping}): all levels in question are a priori bounded by $c(M)r^{-\frac{n-1}{p-1}}$ in terms of the mass of the measure, and on this range \Aonem\ makes all frozen functions comparable. Both applications are proven under \Aonem, which is needed at every center.

\medskip

\noindent\textbf{Difference 2: Jensen's inequality.} In the Orlicz case the energy is bounded from below by Jensen's inequality for the convex function $G$, without any loss. In the generalized Orlicz setting the standard Jensen-type inequality~\cite[Theorem~4.3.2]{hh_book} requires (A1), applies only to functions of modular at most one, and produces an additive term. Using it would introduce a dependence on a norm of the auxiliary function, hence of $u$. This is why lower bounds of the form~\eqref{wolff-p-est} were known only for bounded supersolutions and with constants depending on the solution~\cite{BK-Wolff}. We use instead a Jensen inequality for $\vp^-_E$ (Lemma~\ref{lem:Jensen-minus}), which needs neither (A1), nor smallness, nor an additive term. A convex function equivalent to $\vp^-_{B}$ is used in the same spirit in~\cite[Definition~3.1]{bhhk}.

\medskip

\noindent\textbf{Difference 3: the Harnack inequality.} In the Orlicz case the Harnack inequality for nonnegative $\opA$-harmonic functions holds on all balls of radius at most one with a constant depending only on the data~\cite{ArHu},~\cite[Proposition~3.21]{CGZG-Wolff}. In the generalized Orlicz setting the available result~\cite{hhl} has a constant independent of the solution only on balls where the modular of $\vp(\cdot,|Du|)$ is small, i.e. in the energy range of (A1). The auxiliary functions of our proofs, solutions to Dirichlet problems with measure data, are not in this range: their levels are of order $r^{1-\frac{n-1}{p-1}}$ at distance $r$ from the support of the datum. Therefore we prove the Harnack inequality on spheres directly by the De Giorgi method (Section~\ref{ssec:harnack}). The point is that the critical mass lemma and the expansion of positivity (Lemmas~\ref{lem:DG} and~\ref{lem:exp}) require the comparison of $\vp(x,\cdot)$ for different $x$ only up to the level of the function divided by the radius, a principle used for the weak Harnack inequality in~\cite{bhhk}, where the level is controlled by a norm of the supersolution, and such a dependence is shown to be unavoidable. To make them applicable, we prove an a priori bound $w\lesssim{\rm dist}^{\,1-\frac{n-1}{p-1}}$ (this is the size of the fundamental solution of the $p$-Laplacian,
$|x|^{\frac{p-n}{p-1}}=|x|^{1-\frac{n-1}{p-1}}$) for solutions with zero boundary values in the region where they are $\opA$-harmonic (Proposition~\ref{prop:int-sph-harn}(i)), with a constant depending on the mass of the datum (and on $|\Omega|$ and $\Lambda\mapsto c_\Lambda$). This places the levels in the range of \Aonemx, and the resulting constants depend on the solution only through the mass of the measure. The Poisson modification used at the largest scale of the upper bound has no zero boundary values, so there we need either a bound on $u$ on one annulus, i.e. condition~\eqref{UR}, or zero boundary values of $u$ on $\partial\Omega$, i.e. the class $\cS_M(\Omega)$. Nothing of this kind is needed in the Orlicz case.

\medskip

\noindent\textbf{Passage to the limit.} We prove the estimates first for continuous bounded supersolutions increasing to $u$, whose measures converge only weakly-$*$. For the lower bound, lower semicontinuity on open balls and the Fatou lemma suffice. For the upper bound, upper semicontinuity is available only on closed balls, and there is no domination of the integrands allowing for the reverse Fatou lemma. We circumvent it by proving the upper bound in a version involving finitely many annuli, see~\eqref{eq:u-est-K}, where the limit can be passed term by term. This point also clarifies the corresponding step of~\cite[Section~5.1]{CGZG-Wolff}.

\medskip

Let us comment on the related literature. For bounded supersolutions, a lower bound in terms of the potential frozen at $x_0$ was obtained in~\cite{BK-Wolff} with a constant depending on $\|u\|_{L^p(B(x_0,R))}/|B(x_0,R)|$. By Theorem~\ref{theo:sharp}(ii)(a), such an estimate cannot hold with a constant depending only on the data under (A1) alone. The weak Harnack inequality of~\cite{bhhk} also requires a dependence on a norm of the supersolution for unbounded supersolutions. For boundedness of Wolff-type potentials and its consequences for PDEs we refer to~\cite{BCM-Wolff}. Further elements of potential theory for operators with Orlicz or generalized Orlicz growth, such as the Wiener criterion, the Kellogg property, balayage, and Riesz measures, can be found in~\cite{LeLe,HaJu,CZG-gOp,ChKiLiZh}. Our results concern nonnegative measures and $p<n$, and we do not consider gradient estimates. For double phase problems with signed measure data, including the range $p>n$, Baroni~\cite {Baroni} obtained potential bounds for the solution and the flux using Kuusi and Mingione's indirect linearization method, which is completely different from the approach used here. Gradient estimates for such problems are given in~\cite{Song,SYZG}. It would be interesting to develop a counterpart of the present theory for coefficients of higher regularity and for degenerate weights of Muckenhoupt type. Smooth coefficients belong in general to $\cZ^\alpha$ only for $\alpha\le2$ (consider $|x|^2$). Borowski~\cite{Bor-Ck} showed that every $0\le a\in C^{k,\gamma}$ factorizes as $a=\sigma\omega$ with $\sigma\in\cZ^{k+\gamma}$ and $\omega$ in the local Muckenhoupt class $A_{k+\gamma+1}$, and that the Lavrentiev gap is absent for $q\le p+(k+\gamma)\max\{1,\frac pn\}$, which is sharp for $p\le n$. Adamadze, Diening, Kopaliani, and Ok~\cite{ADKO} introduced a Muckenhoupt-type condition for the double phase function as a whole, which admits discontinuous and even unbounded coefficients, and proved for it the boundedness of the maximal operator, Sobolev--Poincar\'e inequalities, the density of smooth functions, and H\"older continuity of weak solutions. It is natural to ask whether, for $a\in C^{k,\gamma}$, the sharp potential estimates hold exactly when $q\le p+(k+\gamma)\frac{p-1}{n-1}$, and how the Muckenhoupt-type condition of~\cite{ADKO} should be extended to the levels attained by measure data.

\subsection*{Organization} In Section~\ref{sec:pot} we discuss the potentials, prove the level capping lemma, and give further consequences. In Section~\ref{sec:prelim} we collect preliminaries, including the properties of approximable solutions. Section~\ref{sec:proofs} contains the proofs of the main results: Theorem~\ref{theo:annular} in Section~\ref{sec:proof-annular}, Theorem~\ref{theo:main} in Section~\ref{sec:proof-main}, Theorem~\ref{theo:sharp} in Section~\ref{sec:sharp}, Theorem~\ref{theo:hold} in Section~\ref{sec:hold}, and Theorem~\ref{theo:HW} in Section~\ref{sec:HW}.

\section{The potentials}\label{sec:pot}
Throughout this section $\vp\in\Phiw(\Omega)$ satisfies (A0), (aInc)$_p$ and (aDec)$_q$, $1<p\le q\le n$. We use the properties of frozen functions collected in Remark~\ref{rem:frozen}.

\begin{defi}\label{def:regular}
Let $L_*=2^qL_q$. A point $x_0\in\Omega$ is a \emph{regular point} of $\vp$ if for all $r>0$ and $t>0$
\[
\vp^-_{B(x_0,r)}(t)\le L_*\,\vp(x_0,t)\qquad\text{and}\qquad \vp(x_0,t)\le L_*\,\vp^+_{B(x_0,r)}(t).
\]
\end{defi}

\begin{lem}\label{lem:regular}
Almost every point of $\Omega$ is a regular point of $\vp$. If $x\mapsto\vp(x,t)$ is continuous for every $t$, then every point is regular.
\end{lem}
\begin{proof}
By (A0) and (aDec), $\vp(\cdot,t)\in L^\infty(\Omega)$ for every $t$. Let $x_0$ be a Lebesgue point of $\vp(\cdot,t)$ for every rational $t>0$. Almost every point has this property. For rational $t$ and every $r>0$, the averages of $\vp(\cdot,t)$ over $B(x_0,\rho)$, $\rho<r$, lie in $[\vp^-_{B(x_0,r)}(t),\vp^+_{B(x_0,r)}(t)]$, so the same holds for their limit $\vp(x_0,t)$. For $t>0$ take rational $t_1\in[t/2,t]$ and $t_2\in[t,2t]$. By monotonicity and (aDec), $\vp^-_{B(x_0,r)}(t)\le L_*\vp^-_{B(x_0,r)}(t_1)\le L_*\vp(x_0,t_1)\le L_*\vp(x_0,t)$, and similarly for the other inequality. The continuous case is obvious.
\end{proof}

\begin{lem}[Level capping]\label{lem:capping}
Suppose that $\vp$ satisfies \Aonem. Let $M>0$, $R\le\frac1{16}$, let $x_0$ be a regular point of $\vp$, and let $\mu$ be a nonnegative Radon measure with $\mu(B(x_0,R))\le M$. There exists $c$ depending only on $\data$, $M$, and $\Lambda\mapsto c_\Lambda$, such that
\[
\Wf(x_0,R)\le c\,\Wp(x_0,R)+cR,\qquad \Wb(x_0,R)\le c\,\Wf(x_0,R)+cR.
\]
In particular, also $\Wm(x_0,R)\le c\,\Wf(x_0,R)+cR$.
\end{lem}
\begin{proof} 
Let $m=\frac{n-1}{p-1}$. For $r\le R$ let $s_r=\mu(B(x_0,r))r^{1-n}\le Mr^{1-n}$. Each of the functions $g\in\{\psi(x_0,\cdot),\psi^+_{\Ann{x_0}{r}},\psi^-_{B(x_0,5r)}\}$ satisfies $g(1)\ge c^{-1}$ by (A0) and regularity of $x_0$, and (aInc)$_{p-1}$, so $g(t)\ge c^{-1}t^{p-1}$ for $t\ge1$. Hence
\begin{equation}\label{a-priori-level}
g^{-1}(s_r)\le c_0\,r^{-m}\qquad\text{with }c_0=c_0(\data,M).
\end{equation}
We use \Aonem\ with $\Lambda:=5^mc_0$.

{\em First inequality.} Let $\tau=\pspi{\Ann{x_0}{r}}(s_r)$. If $\tau\le1$, then by Remark~\ref{rem:frozen}(b), $s_r\le c\,\psi^+_{\Ann{x_0}{r}}(1)\le c$, so $\psi^{-1}(x_0,s_r)\le c$. If $\tau>1$, then $\tau\le c_0r^{-m}$ by~\eqref{a-priori-level}, and since $\Ann{x_0}{r}\subset B(x_0,4r)$, by Remark~\ref{rem:frozen}(b), \Aonem\ and regularity of $x_0$,
\[
s_r\le c\,\psi^+_{\Ann{x_0}{r}}(\tau)\le c\,\psi^+_{B(x_0,4r)}(\tau)\le c\,c_\Lambda\,\psi^-_{B(x_0,r)}(\tau)\le c\,\psi(x_0,\tau).
\]
By Remark~\ref{rem:frozen}(b), $\psi^{-1}(x_0,s_r)\le c\,\tau$. In both cases $\psi^{-1}(x_0,s_r)\le c\,\pspi{\Ann{x_0}{r}}(s_r)+c$, and integration over $r\in(0,R)$ gives the claim.

{\em Second inequality.} Let $\tau=\psmi{B(x_0,5r)}(s_r)$. If $\tau\le1$, the integrand is at most $1$. If $\tau>1$, then $\tau\le c_0r^{-m}=c_05^m(5r)^{-m}\le\Lambda(5r)^{-m}$, and by regularity of $x_0$, \Aonem\ applied to the ball $B(x_0,5r)$ (note that $5r\le1$), and Remark~\ref{rem:frozen}(b),
\[
\psi(x_0,\tau)\le c\,\psi^+_{B(x_0,20r)}(\tau)\le c\,c_\Lambda\,\psi^-_{B(x_0,5r)}(\tau)\le c\,s_r.
\]
By Remark~\ref{rem:frozen}(a),(b), $\tau\le c\,\psi^{-1}(x_0,s_r)$. Integration gives the claim. Finally, $\Wm\le\Wb$ since $\Ann{x_0}{r}\subset B(x_0,5r)$.
\end{proof}

\begin{rem}\label{rem:A1M-ex} Examples of \Aonem.
\begin{itemize}
\item In the Orlicz case $\vp(x,t)=G(t)$, \Aonem\ holds trivially.
\item If $\vp(x,t)=t^{p(x)}$ with $1<p^-\le p(x)\le p^+<\infty$ and $|p(x)-p(y)|\le\frac{L}{\log({\rm e}+1/|x-y|)}$, then for $t\in[1,\Lambda r^{-m}]$ we have $\vp^+_{B_{4r}}(t)/\vp^-_{B_r}(t)\le t^{p^+_{B_{4r}}-p^-_{B_{4r}}}\le(\Lambda r^{-m})^{L/\log({\rm e}+1/(8r))}\le c_\Lambda$, cf.~\cite{LuMaMa}.
\item If $\vp(x,t)=t^p+a(x)t^q$ with $a$ satisfying~\eqref{Z-alpha} for some $\alpha\ge\alpha_{\rm meas}(p,q,n)$, then \Aonem\ holds, see Lemma~\ref{lem:dp-Z}(ii).
\item Since $p\le n$, \Aonem\ implies the comparison $\vp^+_{B_{4r}}\le c\,\vp^-_{B_r}$ on the energy range $[1,r^{-1}]$.
\end{itemize}
\end{rem}

\begin{lem}[Double phase with $\cZ^\alpha$-coefficients]\label{lem:dp-Z}
Let $1<p<q\le n$, $\alpha>0$, and let $a:\Omega\to[0,\infty)$ satisfy~\eqref{Z-alpha}. Then $\vp_a(x,t)=t^p+a(x)t^q$ belongs to $\Phiw(\Omega)$ and satisfies (A0) with $\beta_0=\beta_0(p,q,\|a\|_{L^\infty})$, as well as (aInc)$_p$ and (aDec)$_q$ with $L_p=L_q=1$. Moreover, the following holds.
\begin{enumerate}[(i)]
\item If $\alpha\ge\alpha_{\rm A1}(p,q,n)$, then $\vp_a$ satisfies (A1) with $\beta_1$ depending only on $n,p,q,\alpha,C_a$.
\item If $\alpha\ge\alpha_{\rm meas}(p,q,n)$, then $\vp_a$ satisfies \Aonem\ with $c_\Lambda=\max\{1,C_a\}+C_a5^\alpha\Lambda^{q-p}$.
\end{enumerate}
\end{lem}
\begin{proof}
The first part is elementary. For (A0) note that $a\le C_a(\essinf_\Omega a+({\rm diam}\,\Omega)^\alpha)$.

(i) Let $B$ be a ball of radius $r$ with $|B|\le1$, so that $r\le\omega_n^{-1/n}$. Let $x,y\in B\cap\Omega$ be such that~\eqref{Z-alpha} holds for the pair $(x,y)$, and let $t\in[1,\frac1{|B|}]$. Let $s:=\vp_a^{-1}(y,t)$. As $\vp_a(y,\cdot)$ is continuous and increasing, $\vp_a(y,s)=t$, and hence $s^p\le s^p+a(y)s^q=  t\le(\omega_nr^n)^{-1}$. Since $|x-y|<2r$ and $\alpha-\frac{n(q-p)}p\ge0$,
\[
(2r)^\alpha s^{q-p}=(2r)^\alpha (s^p)^{(q-p)/p}\le (2r)^\alpha (\omega_nr^n)^{-(q-p)/p}= 2^\alpha\omega_n^{-\frac{q-p}p}\,r^{\alpha-\frac{n(q-p)}p}\le c_1(n,p,q,\alpha)\,,
\]
so by~\eqref{Z-alpha}
\[
\vp_a(x,s)\le s^p+C_aa(y)s^q+C_a(2r)^\alpha s^{q-p}s^p\le\big(\max\{1,C_a\}+C_ac_1\big)\vp_a(y,s)=:C_2\,t\,.
\]
Let $\beta_1:=C_2^{-1/p}\le1$. Then $\vp_a(x,\beta_1s)\le\beta_1^p\vp_a(x,s)\le t$. Hence $\vp_a^{-1}(x,t)\ge\beta_1s=\beta_1\vp_a^{-1}(y,t)$. Exchanging the roles of $x$ and $y$, we obtain (A1).

(ii) Let $r\le1$, $m=\frac{n-1}{p-1}$, $\Lambda\ge1$ and $t\in[1,\Lambda r^{-m}]$. For $x\in B_{4r}\cap\Omega$ and $y\in B_r\cap\Omega$ we have $|x-y|<5r$, so~\eqref{Z-alpha} gives $a^+_{B_{4r}}\le C_a\big(a^-_{B_r}+(5r)^\alpha\big)$. Since $\alpha\ge(q-p)m$ and $r\le1$, we have $r^\alpha t^{q-p}\le\Lambda^{q-p}r^{\alpha-(q-p)m}\le\Lambda^{q-p}$. Therefore
\[
\vp^+_{B_{4r}}(t)\le t^p+C_aa^-_{B_r}t^q+C_a5^\alpha r^\alpha t^{q-p}t^p\le\big(\max\{1,C_a\}+C_a5^\alpha\Lambda^{q-p}\big)\vp^-_{B_r}(t)\,.\qedhere
\]
\end{proof}
Both conditions are sharp. For $a(x)=|x|^\alpha$ and $\alpha<\alpha_{\rm A1}$, comparing at the level $t=|B(0,r)|^{-1}$ points of $B(0,\ve r)$ with points of $B(0,r)\setminus B(0,\frac r2)$ shows that (A1) fails. For $\alpha<\alpha_{\rm meas}$, not only does \Aonem\ fail, but so do the estimates of Theorem~\ref{theo:main}, by Theorem~\ref{theo:sharp}(ii). The same computation applies to multi-phase functions $t^p+\sum_ka_k(x)t^{p_k}$ with $a_k$ satisfying~\eqref{Z-alpha} with exponents $\alpha_k$. Then the conditions are imposed for each $k$ separately.

\begin{rem}[(A1) and \Aonem\ for double phase functions]\label{rem:dp-char}
Let $1<p<q\le n$ and $0\le a\in L^\infty(\Omega)$. Then $\vp_a(x,t)=t^p+a(x)t^q$ satisfies (A1) if and only if $a$ satisfies~\eqref{Z-alpha} with $\alpha=\alpha_{\rm A1}$, and it satisfies \Aonem\ if and only if $a$ satisfies~\eqref{Z-alpha} with $\alpha=\alpha_{\rm meas}$. Hence, among double phase functions with bounded coefficients, the classes $\cZ^{\alpha_{\rm A1}}$ and $\cZ^{\alpha_{\rm meas}}$ are exactly those described by (A1) and \Aonem, and the assumption $a\in\cZ^\alpha$ is no restriction.

Sufficiency is Lemma~\ref{lem:dp-Z}. For necessity, let $x,y\in\Omega$ be points of approximate continuity of $a$, which is the case for a.e. $x,y$, and let $\varrho=|x-y|$. At such points $a(x)\le a^+_{E}$ and $a^-_{E}\le a(y)$ for every ball $E$ containing $x$, respectively $y$. If $\varrho$ is not small, then $a(x)\le\|a\|_{L^\infty}\le c\,\varrho^\alpha$, so let $\varrho$ be small.

Suppose \Aonem\ holds. Let $r=\varrho/2$, $m=\frac{n-1}{p-1}$, and $t=r^{-m}\ge1$. As $x\in B(y,4r)$, condition \Aonem\ with $\Lambda=1$ gives $a^+_{B(y,4r)}t^q\le\vp^+_{B(y,4r)}(t)\le c_1\big(t^p+a^-_{B(y,r)}t^q\big)$. Thus
\[
a(x)\le a^+_{B(y,4r)}\le c_1a^-_{B(y,r)}+c_1t^{p-q}\le c_1a(y)+c_1\,r^{m(q-p)}= c_1a(y)+c_1\,2^{-\alpha_{\rm meas}}\varrho^{\alpha_{\rm meas}}.
\]

Suppose (A1) holds. Using balls with rational centers and radii we find a ball $B\ni x,y$ of radius at most $2\varrho$ for which (A1) applies to the pair $(x,y)$. Let $t=|B|^{-1}$ and $s=\vp_a^{-1}(y,t)$. By (A1), $\vp_a^{-1}(x,t)\ge\beta_1s$, so $\vp_a(x,\beta_1s)\le t=\vp_a(y,s)$, and $\beta_1^qa(x)s^q\le s^p+a(y)s^q$. If $a(y)s^q\ge s^p$, then $a(x)\le2\beta_1^{-q}a(y)$. Otherwise $s^p\ge t/2$, hence $s^{p-q}\le(t/2)^{-\frac{q-p}p}\le c\,\varrho^{\frac{n(q-p)}p}$ and $a(x)\le\beta_1^{-q}\big(a(y)+c\,\varrho^{\alpha_{\rm A1}}\big)$.
\end{rem}

\begin{rem}[Double phase potentials]\label{rem:dp}
Let $\vp(x,t)=t^p+a(x)t^q$ with $0\le a\in L^\infty$.
For a set $E$ let $a^\pm_E$ be the essential supremum and infimum of $a$ on $E\cap\Omega$. Then $\psi^\pm_E(t)=t^{p-1}+a^\pm_E t^{q-1}$ and
\[
(\psi^\pm_E)^{-1}(s)\approx\min\Big\{s^{\frac1{p-1}},\ \Big(\frac{s}{a^\pm_E}\Big)^{\frac1{q-1}}\Big\}
\]
with constants depending only on $p$ and $q$ (with $s/0=\infty$). Consequently, with $s_r=\mu(B(x_0,r))r^{1-n}$,
\[
\cW^{\mu,\pm}_{\vpx}(x_0,R)\approx\int_0^R\min\Big\{s_r^{\frac1{p-1}},\Big(\frac{s_r}{a^{\pm}_{\Ann{x_0}{r}}}\Big)^{\frac1{q-1}}\Big\}dr,\qquad \Wf(x_0,R)\approx\int_0^R\min\Big\{s_r^{\frac1{p-1}},\Big(\frac{s_r}{a(x_0)}\Big)^{\frac1{q-1}}\Big\}dr.
\]
\end{rem}

For coefficients satisfying~\eqref{Z-alpha}, the lower bound of Theorem~\ref{theo:annular} can be expressed by the value of $a$ at the point, corrected by the decay rate. For $x_0\in\Omega$ and $r>0$ let
\[
\psi_{x_0,r}(t):=t^{p-1}+\big(a(x_0)+r^\alpha\big)t^{q-1}\qquad\text{and}\qquad \cW^{\mu}_{a,\alpha}(x_0,R):=\int_0^R\psi_{x_0,r}^{-1}\left(\frac{\mu(B(x_0,r))}{r^{n-1}}\right)dr\,.
\]
\begin{coro}[Lower bound for the double phase by a corrected potential]\label{coro:dp-lower}
Let $1<p<q\le n$, let $a$ satisfy~\eqref{Z-alpha} with some $\alpha\ge\alpha_{\rm A1}(p,q,n)$, and let $\opA$ satisfy~\eqref{mon-op}--\eqref{ass-op} with $\vp=\vp_a$. Let $M>0$, and let $R$, $x_0$, $u$, and $\mu$ be as in Theorem~\ref{theo:annular}, with $x_0$ being a regular point of $\vp_a$ at which $\vp_a$ satisfies \Aonemx. Then
\[
\tfrac1C\,\cW^{\mu}_{a,\alpha}(x_0,R)-CR\le u(x_0)\,,
\]
with $C$ depending only on $\data$, $\alpha$, $C_a$, $M$, $|\Omega|$, and $\Lambda\mapsto c_\Lambda$. Moreover, $\cW^{\mu}_{a,\alpha}(x_0,R)\le\Wf(x_0,R)$. If $\alpha\ge\alpha_{\rm meas}(p,q,n)$, $R\le1$, and $\mu(B(x_0,R))\le M$, then $\Wf(x_0,R)\le c\,\cW^{\mu}_{a,\alpha}(x_0,R)+cR$ with $c=c(\data,M,\alpha,C_a)$.
\end{coro}
\begin{proof}
Let $r>0$. For $x\in\Ann{x_0}{r}$ and $y\in B(x_0,r)$ we have $|x-y|<5r$. Hence, by~\eqref{Z-alpha},
\[
a^+_{\Ann{x_0}{r}}\le C_a\big(a^-_{B(x_0,r)}+5^\alpha r^\alpha\big)\,.
\]
At the regular point $x_0$, Definition~\ref{def:regular} gives $a^-_{B(x_0,r)}t^q\le\vp^-_{B(x_0,r)}(t)\le L_*(t^p+a(x_0)t^q)$ for all $t>0$, and letting $t\to\infty$ we get $a^-_{B(x_0,r)}\le L_*a(x_0)$. Consequently, $\psi^+_{\Ann{x_0}{r}}\le C\,\psi_{x_0,r}$ with $C=C_a\max\{L_*,5^\alpha\}+1$. The function $\psi_{x_0,r}$ satisfies (aInc)$_{p-1}$ and (aDec)$_{q-1}$ with constants $1$, so Remark~\ref{rem:frozen}(a),(c) applies to it and gives $\psi_{x_0,r}^{-1}\le c\,\pspi{\Ann{x_0}{r}}$. Integrating in $r$, we get $\cW^{\mu}_{a,\alpha}(x_0,R)\le c\,\Wp(x_0,R)$, and~\eqref{eq:u-est-low} yields the first claim. The inequality $\cW^{\mu}_{a,\alpha}\le\Wf$ follows from $\psi_{x_0,r}\ge\psi(x_0,\cdot)$.

Let now $\alpha\ge\alpha_{\rm meas}$, and let $m=\frac{n-1}{p-1}$ and $s_r=\mu(B(x_0,r))r^{1-n}\le Mr^{1-n}$. Let $\tau:=\psi_{x_0,r}^{-1}(s_r)$. As $\psi_{x_0,r}(t)\ge t^{p-1}$, we have $\tau\le c_0r^{-m}$ with $c_0=c_0(p,M)$. If $\tau\le1$, then $s_r\le c\,\psi_{x_0,r}(1)\le c$, since $a$ is bounded, and hence $\psi^{-1}(x_0,s_r)\le c$. If $\tau>1$, then $r^\alpha\tau^{q-p}\le c_0^{q-p}r^{\alpha-(q-p)m}\le c_0^{q-p}$, so $s_r\le c\,\psi_{x_0,r}(\tau)\le c\,\psi(x_0,\tau)$, and Remark~\ref{rem:frozen}(b) gives $\psi^{-1}(x_0,s_r)\le c\,\tau$. Integrating in $r$, we obtain the last claim.
\end{proof}
In example (a) of Theorem~\ref{theo:sharp}(ii) we have $a(0)=0$, and $\cW^{\mu_d}_{a,\alpha}(0,R)\approx d^{1-\kappa}\approx u_d(0)$ with $\kappa$ from Section~\ref{sec:sharp}, while $\Wf(0,R)\approx d^{-\frac{n-p}{p-1}}$. Thus the corrected potential gives the correct size of the solution there. An upper bound by $\cW^{\mu}_{a,\alpha}$ is not available, since it would imply the upper bound by $\Wf$, which fails in example (b).

\begin{rem}[Measurability]\label{rem:meas}
Let $R>0$, $\Omega_R=\{x\in\Omega:{\rm dist}(x,\partial\Omega)>5R\}$, and let $E(x,r)$ stand for either $\Ann{x}{r}$ or $B(x,5r)$ (the same applies to $B(x,15r)$, used in the proof of Theorem~\ref{theo:HW}, with $15R$ in place of $5R$), so that $E(x,r)\subset\Omega$ for $x\in\Omega_R$ and $r\in(0,R)$. Since $\psi^\pm_{E}$ are only almost increasing, we do not claim that the potentials themselves are Borel functions. We show instead that each of $\Wp(\cdot,R)$, $\Wm(\cdot,R)$, $\Wb(\cdot,R)$ is comparable on $\Omega_R$, up to multiplicative constants depending only on $p,q,L_p,L_q$, to a Borel function. Consequently, integrals of the potentials with respect to $\mu$ may be understood as upper or lower integrals. All statements and proofs involving them, in particular Theorem~\ref{theo:HW} and its proof, are unaffected by replacing the potentials with their Borel versions.

\smallskip

{\em Step 1: semicontinuity in $(x,r)$.} For an open set $U$ and a measurable $f:\Omega\to[0,\infty]$, inner regularity of the Lebesgue measure gives
\[
\esssup_U f=\sup\big\{\esssup_K f:\ K\subset U\ \text{compact}\big\},\qquad \essinf_U f=\inf\big\{\essinf_K f:\ K\subset U\ \text{compact}\big\}.
\]
Indeed, if $\lambda<\esssup_Uf$, then $|U\cap\{f>\lambda\}|>0$, so $|K\cap\{f>\lambda\}|>0$ for some compact $K\subset U$, and $\esssup_Kf\ge\lambda$. The second identity is analogous.

Let $(x_j,r_j)\to(x,r)$ in $\Omega_R\times(0,R)$ and let $K\subset E(x,r)$ be compact. Then $\frac{r}{12}<|y-x|<4r$ (respectively $|y-x|<5r$) for $y\in K$, with the strict inequalities holding uniformly on $K$, so $K\subset E(x_j,r_j)$ for all large $j$. Hence, for every fixed $t>0$,
\[
\liminf_{j\to\infty}\vp^+_{E(x_j,r_j)}(t)\ge\vp^+_{E(x,r)}(t),\qquad \limsup_{j\to\infty}\vp^-_{E(x_j,r_j)}(t)\le\vp^-_{E(x,r)}(t).
\]
That is, $(x,r)\mapsto\psi^+_{E(x,r)}(t)$ is lower semicontinuous and $(x,r)\mapsto\psi^-_{E(x,r)}(t)$ is upper semicontinuous. Similarly, $\mathds{1}_{B(x_j,r_j)}\to1$ pointwise on $B(x,r)$, so by the Fatou lemma $(x,r)\mapsto\mu(B(x,r))$ is lower semicontinuous. In particular, all these maps are Borel.

\smallskip

{\em Step 2: monotone regularization.} Let $g=g_{x,r}$ be either $\psi^+_{E(x,r)}$ or $\psi^-_{E(x,r)}$ and set
\[
\tilde g(t)=\sup\{g(\sigma):\ \sigma\in\mathbb{Q},\ 0<\sigma\le t\}.
\]
Then $\tilde g$ is nondecreasing. Since $g$ satisfies (aInc)$_{p-1}$ and (aDec)$_{q-1}$ (Remark~\ref{rem:frozen}), we have $g(\sigma)\le L_pg(t)$ for $\sigma\le t$ and $g(\sigma)\ge L_q^{-1}2^{1-q}g(t)$ for $\sigma\in[t/2,t]$. Hence
\[
L_q^{-1}2^{1-q}\,g\le\tilde g\le L_p\,g.
\]
For every $t$, the map $(x,r)\mapsto\tilde g_{x,r}(t)$ is a countable supremum of Borel maps by Step~1, hence Borel.

Let $\tilde g^{-1}(s)=\inf\{\tau\ge0:\tilde g(\tau)\ge s\}$. As $\tilde g$ is nondecreasing, for $\lambda>0$ we have $\tilde g^{-1}(s)<\lambda$ if and only if $\tilde g(\sigma)\ge s$ for some $\sigma\in\mathbb{Q}\cap(0,\lambda)$. Therefore
\[
\big\{(x,r,s):\ \tilde g^{-1}_{x,r}(s)<\lambda\big\}=\bigcup_{\sigma\in\mathbb{Q}\cap(0,\lambda)}\big\{(x,r,s):\ \tilde g_{x,r}(\sigma)\ge s\big\}
\]
is a Borel subset of $\Omega_R\times(0,R)\times[0,\infty)$, i.e. $(x,r,s)\mapsto\tilde g^{-1}_{x,r}(s)$ is Borel.

Moreover, the inequalities between $g$ and $\tilde g$ and Remark~\ref{rem:frozen}(a) give
\[
\tilde g^{-1}(s)\le g^{-1}\big(L_q2^{q-1}s\big)\le c\,g^{-1}(s),\qquad g^{-1}(s)\le c\,g^{-1}(s/L_p)\le c\,\tilde g^{-1}(s),
\]
so $c^{-1}g^{-1}\le\tilde g^{-1}\le c\,g^{-1}$ with $c=c(p,q,L_p,L_q)$.

\smallskip

{\em Step 3: conclusion.} By Step~1, $(x,r)\mapsto s(x,r)=\mu(B(x,r))r^{1-n}$ is Borel. By Step~2, $I(x,r):=\tilde g^{-1}_{x,r}(s(x,r))$ is a nonnegative Borel function on $\Omega_R\times(0,R)$, so by the Tonelli theorem
\[
x\mapsto\widetilde{\cW}(x,R):=\int_0^RI(x,r)\,dr
\]
is Borel on $\Omega_R$ (with values in $[0,\infty]$). By Step~2, $c^{-1}\widetilde{\cW}\le\cW\le c\,\widetilde{\cW}$, where $\cW$ is $\Wp$, $\Wm$, or $\Wb$, according to the choice of $g$ and $E$.

\smallskip

{\em The potential frozen at the point.} In the second part of Theorem~\ref{theo:HW}, Lemma~\ref{lem:capping} and $\Wp\le\Wm\le\Wb$ give, at $\mu$-a.e. $x$ and for small $R$ (namely $R\le\frac1{16}$, with $M=\mu(\Omega)$ in Lemma~\ref{lem:capping}),
\[
c^{-1}\widetilde{\cW}_{\rm b}(x,R)-cR\le\Wf(x,R)\le c\,\widetilde{\cW}_{\rm b}(x,R)+cR,
\]
where $\widetilde{\cW}_{\rm b}$ is the Borel version of $\Wb$. Hence the finiteness of the upper integral of $\Wf(\cdot,R)$ with respect to $\mu$, the finiteness of its lower integral, and $\int\widetilde{\cW}_{\rm b}\,d\mu<\infty$ are equivalent.
\end{rem}

In the remaining part of this section we assume that $p<n$ and that $\vp$ satisfies (A1) and \Aonem. We call a nonnegative $\opA$-superharmonic function $u$ in $\Omega$ \emph{regular} if it is locally bounded (then $\mu=\mu_u$) or $u\in\cS_M(\Omega)$ for some $M>0$ (then $\mu$ is a measure associated with $u$). By Theorem~\ref{theo:annular}, regular functions satisfy the upper bound~\eqref{eq:u-est} on all sufficiently small balls, also after subtracting constants not exceeding their infimum. By Lemma~\ref{lem:capping}, all the consequences below hold with $\Wm$ replaced by $\Wf$ at regular points.

\begin{coro}[Boundedness]\label{coro:bound}
Let $u\in\cS_M(\Omega)$  and let $\mu$ be a measure associated with $u$. If $\Wm(\cdot,R)$ is locally bounded for some $R>0$, then $u$ is locally bounded.
\end{coro}
\begin{proof}
For $\Omega'\Subset\Omega$ and $R$ small, the upper bound~\eqref{eq:u-est} with $\lambda=0$ holds on $B(x,2R)$ for $x\in\Omega'$. By Lemma~\ref{lem:superlevel} there is $t_0$ with $|\{u>t_0\}|<|B(x,R/3)|$, so $\inf_{B(x,R/3)}u\le t_0$ and $u(x)\le C_U(t_0+\sup_{\Omega'}\Wm(\cdot,2R)+R)$.
\end{proof}

By the same lines as the proof of \cite[Corollary~2.2]{CGZG-Wolff}, using~\eqref{eq:u-est} with $\lambda=u(x_0)-\ve$ and the lower semicontinuity of $u$, we infer the following.
\begin{coro}[Continuity] \label{coro:cont}
Let $u$ be a regular $\opA$-superharmonic function in $\Omega$ generating $\mu$. If for every $\ve>0$ there exists $R>0$, such that $\Wm(x,R)<\ve$ whenever $x\in B(x_0,R),$  then $u$ is continuous in $x_0$.
\end{coro}

{\em Data of Lorentz and Marcinkiewicz type.} For a measurable $f$ we denote by $f^{**}(t)=\frac1t\int_0^tf^*(s)\,ds$ its maximal rearrangement, cf. \cite[Theorem 3.21]{stein-w}. By the same lines as \cite[Corollaries~2.8 and~2.15]{CGZG-Wolff}, using that $\psmi{\Ann{x}{r}}\le\psmi{B_{3R}}$ for $\Ann{x}{r}\subset B_{3R}$, we get the following. Let $u$ be a regular $\opA$-superharmonic function in $\Omega$, $B_{3R}\Subset\Omega$, and $F=-\dv \opA(x,Du)$ in $B_{3R}$ in the sense of distributions.
\begin{itemize}
\item If $\int_0^\infty  t^\frac{1}{n}\psmi{B_{3R}}{\left(t^\frac{1}{n}F^{\ast \ast}(t)\right)}\,\tfrac{dt}{t}  <\infty$, then $u$ is continuous inside $B_{R/2}$. For $-\Delta_p u =F$ this recovers continuity for $F\in L(\tfrac{n}{p},\tfrac{1}{p-1})$.
\item If $\sup_{s\in(0,|B_{3R}|)}F^{**}(s)/\vt^{-1}(1/s)<\infty$ with $\vt^{-1}(1/\lambda)=\lambda^{-\frac{1}{n}}\psi^-_{B_{3R}}\big(\lambda^{\frac{\theta-1}{n}}\big)$ for some $\theta\in(0,1)$ (cf.~\cite{oneil}), then $u$ is H\"older continuous inside $B_{R/2}$. For $-\Delta_p u=F$ this recovers H\"older continuity for $F\in L\left(\frac{n}{p+\theta(p-1)},\infty\right)$.
\end{itemize}

\section{Preliminaries}\label{sec:prelim}

\subsection{Notation}
For $\vp:\Omega \times\rp \to \rp$ we write $\vp^{-1}(x,t) = \inf \{s \geq 0: \vp(x,s)\geq t\}$. By $c$ we denote a generic constant that may vary from line to line. We write $a \lesssim b$ if $a \leq cb$, and $a \approx b$ if $a\lesssim b\lesssim a$. A function $f$ is $L$-almost increasing if $f(t) \leq L f(s)$ for $t<s$. Almost decreasing is defined analogously. By $cB_R=B_{cR}$ we denote the concentric ball of radius $cR$. We use the truncation $T_k(s)=\max\{-k,\min\{s,k\}\}$ and write $\barint_{U}f \, dx =\frac{1}{|U|}\int_{U}f \,dx$.

\subsection{Basic facts and definitions}\label{ssec:basics}The main reference for this section is~\cite{hh_book}.
We call $\vp:\Omega \times\rp \to \rp$ a weak $\Phi$-function, $\vp \in \Phiw(\Omega)$, if $x\mapsto \vp(x,f(x))$ is measurable for every measurable $f\ge0$, $t\mapsto \vp(x,t)$ is nondecreasing, $\lim_{t \to 0^+} \vp(x,t) = \vp(x,0) = 0$, $\lim_{t \to \infty}\vp(x,t)=\infty$, and $t \mapsto \vp(x,t)/t$ is almost increasing with a constant independent of $x$. If $t \mapsto \vp(x,t)$ is additionally convex and left-continuous, we write $\vp \in \Phic(\Omega)$. We consider the following conditions:
\begin{itemize}
    \item[(A0)] there exists $\beta_0 \in (0,1]$ such that $\beta_0 \leq \vp^{-1} (x,1) \leq 1/\beta_0$ for a.e. $x \in \Omega$.
    \item[(A1)] there exists $\beta_1 \in (0,1]$ such that, for every ball $B$ with $|B|\leq 1$ and a.e. $x,y \in B\cap \Omega$,
    $
        \beta_1 \vp^{-1}(x,t) \leq \vp^{-1}(y,t)$ for $t \in \left[1, \tfrac{1}{|B|}\right]$.
    \item[(aInc)$_p$] $t \mapsto \vp(x,t)/t^p$ is $L_p$-almost increasing in $(0,\infty)$ for a.e. $x \in \Omega$.
    \item[(aDec)$_q$] $t \mapsto \vp(x,t)/t^q$ is $L_q$-almost decreasing in $(0,\infty)$ for a.e. $x \in \Omega$.
\end{itemize}
Condition (A0) excludes degenerate functions. It is equivalent to $\vp(x,\beta_0)\leq 1 \leq \vp(x,1/\beta_0)$ for a.e. $x$. Condition (A1) balances the variation of $\vp$ in $x$ with its growth. It is equivalent to the sharp assumptions in special cases, such as $\log$-H\"older continuity of the variable exponent or $\tfrac{q}{p}\leq 1 + \tfrac{\alpha}{n}$ in the double phase case. Since $\vp$ satisfies (A0), (A1) and (aDec)$_q$ with $q \leq n$, by \cite[Lemma 2.7]{hht} it satisfies the (A1-$n$) condition: there exists $c=c(\data)$ such that for every ball $B_r$ with $r\le 1$
\begin{equation}\label{(A1-n)}
    \vp^+_{B_{r}}(t) \le c\, \vp^-_{B_{r}}(t)\quad \text{ for all }\ t \in \left[1, \tfrac{1}{r}\right].
\end{equation}
Weak $\Phi$-functions $\vp$, $\psi$ are equivalent if $\vp(x,t/L) \leq \psi(x,t) \leq \vp(x,Lt)$ for some $L\ge1$. For every $\vp_1 \in \Phiw(\Omega)$ there exists an equivalent $\vp_2 \in \Phic(\Omega)$ \cite[Lemma 2.2.1]{hh_book}. Since (aDec) is equivalent to the doubling property \cite[Lemma 2.2.6]{hh_book}, equivalent functions satisfying (aDec) are comparable. By \cite[Lemma 2.3.9]{hh_book}, under (aDec) we have $\vp(x,\vp^{-1}(x,t)) \approx t$.

\begin{rem}[Frozen functions and their inverses]\label{rem:frozen}
Let $E$ be a measurable set of positive measure and $\vp\in\Phiw(\Omega)$ satisfy (A0), (aInc)$_p$, (aDec)$_q$. Taking infima or suprema over $x$ preserves almost monotonicity, so $\vp^\pm_E$ satisfy (aInc)$_p$ and (aDec)$_q$ with the same constants, $\psi^\pm_E$ satisfy (aInc)$_{p-1}$ and (aDec)$_{q-1}$, and $(\psi^\pm_E)^{-1}$ satisfy (aInc)$_{1/(q-1)}$ and (aDec)$_{1/(p-1)}$. Moreover, $\vp^\pm_E(1)\approx 1$ by (A0). In particular, with $c=c(p,q,L_p,L_q)$ and $g$ standing for any of $\psi^\pm_E$ (or for $\psi(x_0,\cdot)$ at a regular point $x_0$),
\begin{enumerate}[(a)]
\item $g^{-1}(\lambda s)\le c\,\lambda^{\frac{1}{p-1}}g^{-1}(s)$ for $\lambda\ge1$, and $g^{-1}(\ve s)\le c\,\ve^{\frac1{q-1}}g^{-1}(s)$ for $\ve\in(0,1]$.
\item if $s\le \lambda\,g(t)$ for some $\lambda\ge 1$, then $g^{-1}(s)\le c\,\lambda^{\frac1{p-1}}t$. If $g(t)\le s$, then $t\le c\,g^{-1}(s)$. If $g^{-1}(s)\le t$, then $s\le c\,g(t)$.
\item if $E\subset E'$, then $\psi^-_{E'}\le\psi^-_{E}$ and $\psi^+_{E}\le\psi^+_{E'}$, so $\psmi{E}\le\psmi{E'}$ and $\pspi{E'}\le\pspi{E}$. If $g\le h$, then $h^{-1}\le g^{-1}$.
\item $g^{-1}$ is nondecreasing and left-continuous, hence lower semicontinuous.
\end{enumerate}
For instance, for the first claim in (b), by (aInc)$_{p-1}$ for $\tau=(L_p\lambda)^{\frac1{p-1}}t$ we have $g(\tau)\ge L_p^{-1}(\tau/t)^{p-1}g(t)=\lambda g(t)\ge s$, so $g^{-1}(s)\le\tau$. For the second one, if $\tau<(2L_p)^{-\frac1{p-1}}t$, then $g(\tau)\le L_p(\tau/t)^{p-1}g(t)<s$, so $g^{-1}(s)\ge (2L_p)^{-\frac1{p-1}}t$. The remaining claims are proved similarly, cf. \cite[Section~2.3]{hh_book}.
\end{rem}

The conjugate function is $\wt{\vp}(x,s):=\sup_{t>0}(s t-\vp(x,t))$ and Young's inequality reads \begin{equation}
\label{in:Young} ts\leq \vp(x,t)+\wt{\vp}(x,s)\quad\text{for all }\ s,t\geq 0.
\end{equation}
The function $\wt \vp$ satisfies (aDec) (resp. (aInc)) if and only if $\vp$ satisfies (aInc) (resp. (aDec)). In the Orlicz setting these are the conditions $\nabla_2$ and $\Delta_2$~\cite{rao-ren}. The following lemma is proven for $\vp \in \Phic$ in \cite[p. 34]{hh_book}. It extends to $\vp \in \Phiw$ by (aInc) and (aDec).
 \begin{lem}\label{lem:equivalences}
 If $\vp \in \Phiw(\Omega)$ satisfies (aInc) and (aDec), then $
 \wt \vp\left(x,\tfrac{\vp(x,t)}{t}\right) \approx \vp(x,t)
 $
 with constants depending only on $p,q,L_p,L_q$.
 \end{lem}

\begin{lem}[Jensen-type inequality for $\vp^-_E$]\label{lem:Jensen-minus}
Let $\vp \in \Phiw(\Omega)$ satisfy (A0), (aInc) and (aDec). There exists $c=c(p,q,L_p,L_q)$ such that for every measurable set $E\subset\Omega$ of positive and finite measure and every $f\in L^1(E)$
\begin{align*}
\vp^-_E\left (\barint_{E} |f(y)| \, dy \right ) \leq c\, \barint_{E} \vp(y,|f(y)|) \, dy.
\end{align*}
\end{lem}
\begin{proof}
By Remark~\ref{rem:frozen}, $\vp^-_E$ is a weak $\Phi$-function of one variable satisfying (aDec)$_q$. By \cite[Lemma 2.2.1]{hh_book} there exists a convex $\Phi$-function $\Phi_E$ equivalent to $\vp^-_E$, and by (aDec), $\Phi_E\approx\vp^-_E$ with constants depending only on $p,q,L_p,L_q$. Jensen's inequality for $\Phi_E$ gives
$
\vp^-_E(\barint_E|f|)\le c\,\Phi_E(\barint_E|f|)\le c\barint_E \Phi_E(|f|)\le c\barint_E\vp^-_E(|f|).
$
Finally, $\vp^-_E(t)\le c\,\vp(y,t)$ for a.e.\ $y\in E$ and \emph{all} $t\ge 0$: for rational $t'\in[t/2,t]$ we have $\vp^-_E(t)\le c\,\vp^-_E(t')\le c\,\vp(y,t')\le c\,\vp(y,t)$ outside a countable union of null sets.
\end{proof}
Unlike \cite[Theorem 4.3.2]{hh_book}, Lemma~\ref{lem:Jensen-minus} requires neither (A1), nor a smallness condition on the modular of $f$, and it produces no additive term.

\begin{lem}[Radial Poincar\'e inequality]\label{lem:radial}
Let $0<\rho_1<\rho_2$, $E=B_{\rho_2}\setminus\overline{B_{\rho_1}}$, and let $m\in W^{1,1}_0(B_{\rho_2})$ satisfy $m=L$ a.e. in $B_{\rho_1}$. Then $\int_E|Dm|\,dx\ge n\omega_n\,\rho_1^{n-1}L$, where $\omega_n=|B_1|$.
\end{lem}
\begin{proof}
In polar coordinates, $m(\rho\omega)$ is absolutely continuous in $\rho\in[\rho_1,\rho_2]$ for a.e. $\omega\in\partial B_1$, with boundary values $L$ at $\rho_1$ and $0$ at $\rho_2$ in the sense of traces. Hence $\int_{\rho_1}^{\rho_2}|\partial_\rho m(\rho\omega)|\,d\rho\ge L$ for a.e. $\omega$, and $\int_E|Dm|\,dx\ge\int_{\partial B_1}\int_{\rho_1}^{\rho_2}|\partial_\rho m(\rho\omega)|\rho^{n-1}\,d\rho\,d\omega\ge n\omega_n\rho_1^{n-1}L$.
\end{proof}

\subsection{Function spaces}
We define the modular
$
\vr_{\vpx,U}(f)=\int_U \vp(x,|f|)\,dx
$ and the generalized Orlicz space ${L}^\vpx(\Omega)$ with the Luxemburg norm
$\|f\|_{L^{\vpx}(\Omega)}=\inf\{\lambda>0:\ \vr_{\vpx,\Omega}( |f|/\lambda)\leq 1\}.$
The generalized Orlicz--Sobolev space is
$
W^{1,\vpx}(\Omega)=\{f\in W^{1,1}_{loc}(\Omega):\ |f|,\,|D f|\in L^{\vpx}(\Omega)\}$ with the norm $\|f\|_{W^{1,\vpx}(\Omega)}=\inf\{\lambda>0 :\ \vr_{\vpx,\Omega}( |f|/\lambda)+ \vr_{\vpx,\Omega}(|Df|/\lambda)\leq 1\}$, and $W_0^{1,\vpx}(\Omega)$ is the closure of $C_0^\infty(\Omega)$. Under (aInc) and (aDec), $\vr_{\vpx,\Omega}(|f|)<\infty$ if and only if $f\in {L^{\vpx}(\Omega)}$, and $\|f\|_{L^\vpx}\le\vr_{\vpx}(|f|)+1$. The H\"older inequality reads $\|fg\|_{L^1(\Omega)}\leq 2\|f\|_{L^\vpx(\Omega)}\|g\|_{L^{\vpcx}(\Omega)}$. Under (A0), (aInc) and (aDec), $W^{1,\vpx}(\Omega)$ is separable and reflexive, and under (A1) and (aDec) smooth functions are dense in the natural sense. In general, the lack of density is related to the Lavrentiev phenomenon~\cite{badi,comi,eslemi,eslev,zh}, see also~\cite{yags,BBCLM,BC,BCDFM,BCM-aniso,IC-book}.

\begin{rem}[Generalized gradient]\label{rem:gen-grad}
By \cite[Lemma 2.1]{bbggpv}, if $T_ku \in W^{1,\vpx}_{loc}(\Omega)$ for every $k>0$, there exists a unique measurable $Z_u : \Omega \to \rn$ with $D(T_k u) = \mathds{1}_{\{|u|<{{k}}\}}Z_u$ a.e. for every $k>0$. We call it the generalized gradient and denote it by $Du$.
\end{rem}

\begin{prop}[Poincar\'e inequality, \cite{adams-hedberg}]  \label{prop:Poincare}
For every $f\in W^{1,1}_0(B_R)$ it holds
$\barint_{B_R} |f|\,dx\leq c R \,\barint_{B_R}  |Df|\,dx$ with $c=c(n)$.
\end{prop}

\subsection{Solutions and $\opA$-superharmonic functions}
\label{ssec:sols}
All the problems are considered under \eqref{mon-op}, \eqref{ass-op}, (A0), (A1), (aInc)$_p$, (aDec)$_q$, $1<p\le q\le n$. By (aInc) and~\eqref{ass-op}, $\opA(x,0)=0$. By~\eqref{ass-op}, Lemma~\ref{lem:equivalences} and the H\"older inequality, for $u\in W^{1,\vpx}(\Omega)$ the map $\eta\mapsto\int_\Omega\opA(x,Du)\cdot D\eta\,dx$ belongs to $(W^{1,\vpx}_0(\Omega))'$.
A function $u\in W^{1,\vpx}_{loc}(\Omega)$ is \emph{$\opA$-harmonic} if it is continuous and $\int_\Omega \opA(x,Du)\cdot D\eta\,dx=0$ for every $ \eta\in C^\infty_0(\Omega).$
\begin{prop}[Existence of $\opA$-harmonic functions, {\cite[Theorem~2]{ChKa}}, {\cite[Corollary 1.4]{hht}}] \label{prop:ex-Ahf} Suppose $w\in W^{1,\vpx}(\Omega)\cap C(\Omega)$. Then there exists a unique $u\in W^{1,\vpx}(\Omega)\cap C(\Omega)$ such that
$
-\dv\, \opA(x,Du)= 0$ in $\Omega$ and $u-w\in W_0^{1,\vpx}(\Omega).$
Moreover, for every $E\Subset\Omega$, $\ \|u\|_{L^\infty(E)}\leq c(\data, \|Du\|_{L^{\vpx}(\Omega)})$ and $u\in C^{0,\gamma}(E)$ for some $\gamma\in(0,1)$.
\end{prop}
A function $u\in W^{1,\vpx}_{loc}(\Omega)$ is an {\em $\opA$-supersolution} (resp. {\em $\opA$-subsolution}) if~$\int_\Omega \opA(x,Du)\cdot D\eta\,dx\geq 0$ (resp. $\le0$) for all $ 0\leq\eta\in C^\infty_0(\Omega)$.
For the measure data problem
\begin{equation}
    \label{eq:mu}-\dv \opA(x,Du)=\mu\quad\text{in }\ \Omega,\qquad
    u=0\quad\text{on }\ \partial\Omega,
\end{equation}
a function $u\in W^{1,\vpx}_{0}(\Omega)$ is a {\em weak solution} if
$
\int_\Omega \opA(x,Du)\cdot D\eta\,dx=\int_\Omega\eta\,d\mu$ for every $\eta\in C^\infty_0(\Omega).
$
\begin{rem}[Weak solutions]\label{rem:weak-sol}  For $\mu\in (W^{1,\vpx}_{0}(\Omega))'$ there exists a~unique weak solution to~\eqref{eq:mu} by the strict monotonicity of the operator~\cite{KiSt}. By density, the equation holds with the duality pairing $\langle\mu,\eta\rangle$ for every $\eta\in W^{1,\vpx}_0(\Omega)$.
\end{rem}

\begin{rem}[Pairing with nonnegative measures]\label{rem:pairing}
Let $D$ be a bounded open set and $\mu\in(W^{1,\vpx}_0(D))'$ a nonnegative Radon measure. If $g\in W^{1,\vpx}_0(D)$ and $0\le g\le L$ a.e., then $0\le\langle\mu,g\rangle\le L\,\mu(D)$. If $g\in W^{1,\vpx}_0(D)$ is nonnegative a.e.\ in an open set $U\supset\supp\mu$, then $\langle\mu,g\rangle\ge0$. Indeed, take $g_j\in C_0^\infty(D)$ converging to $g$ in $W^{1,\vpx}(D)$. Then $\min\{(g_j)_+,L\}$ are continuous, compactly supported, belong to $W_0^{1,\vpx}(D)$, converge to $g$, and for them the pairing is the integral with respect to $\mu$. For the second claim write $g=\zeta g+(1-\zeta)g$ with $\zeta\in C_0^\infty(U)$ equal to $1$ near $\supp\mu$ and note that $\langle\mu,(1-\zeta)g\rangle=0$.
\end{rem}

\begin{defi} 
A lower semicontinuous function $u:\Omega\to(-\infty,\infty]$ is $\opA$-superharmonic if for any open $K\Subset\Omega$ and any $h\in C(\overline {K})$ $\opA$-harmonic in $K$, $u\geq h$ on $\partial K$ implies $u\geq h$ in $K$. An upper semicontinuous function $u:\Omega\to[-\infty,\infty)$ is $\opA$-subharmonic if for any open $K\Subset\Omega$ and any $h\in C(\overline {K})$ $\opA$-harmonic in $K$, $u\leq h$ on $\partial K$ implies $u\leq h$ in $K$. Equivalently, $-u$ is $\widehat\opA$-superharmonic, where $\widehat\opA(x,\xi):=-\opA(x,-\xi)$ satisfies~\eqref{mon-op}--\eqref{ass-op} with the same constants. We do not assume that $\opA$ is odd in $\xi$.
\end{defi}
Directly from the definition, $\min\{u,v\}$ and $u+a$, $a\in\R$, are $\opA$-superharmonic provided $u$ and $v$ are. 
Indeed, let $h\in C(\overline K)$ be $\opA$-harmonic in $K$. If $h\le\min\{u,v\}$ on $\partial K$, then $h\le u$ and $h\le v$ on $\partial K$, hence in $K$. If $h\le u+a$ on $\partial K$, then $h-a$ is $\opA$-harmonic in $K$, as $D(h-a)=Dh$, and $h-a\le u$ on $\partial K$, so $h\le u+a$ in $K$. Constant functions are $\opA$-superharmonic by Proposition~\ref{prop:mini-princ}(ii) below.
\begin{lem}[Lemmas 4.4 and 4.6, \cite{CZG-gOp}]\label{lem:cont-supersol-are-superharm} A continuous $\opA$-supersolution is $\opA$-superharmonic. An $\opA$-superharmonic function locally bounded from above belongs to $W^{1,\vpx}_{loc}(\Omega)$ and is an $\opA$-supersolution.
\end{lem}
Since nonnegative distributions are measures \cite[Th\'eor\`eme V]{s-book}, we have the following facts, cf.~\cite[Remark~4.13]{CZG-gOp}.
\begin{lem}\label{lem:mu-great}
If $u\in W^{1,\vpx}_{loc}(\Omega)$ is an $\opA$-supersolution, then there exists a nonnegative Radon measure $ \mu_u$ such that $\mu_u\in (W^{1,\vpx}_0(D))'$ for every $D\Subset\Omega$ and
$
\int_\Omega \opA(x,Du)\cdot D\eta\,dx= \int_\Omega \eta\,d\mu_u$ for all $ \eta\in C^\infty_0(\Omega).$
\end{lem}
\begin{rem}[Measures of $\opA$-superharmonic functions]\label{prop:A-sh-gen-meas}
A locally bounded $\opA$-superharmonic function $u$ is an $\opA$-supersolution by Lemma~\ref{lem:cont-supersol-are-superharm}, so it generates the measure $\mu_u$ of Lemma~\ref{lem:mu-great}. For an unbounded $\opA$-superharmonic function which is finite a.e., the identity $\int_\Omega\opA(x,Du)\cdot D\eta\,dx=\int_\Omega\eta\,d\mu_u$ with the generalized gradient requires the local uniform integrability of $\psi(\cdot,|DT_ku|)$, $k>0$, cf.~\cite[Lemma~4.12 and Remark~4.13]{CZG-gOp}. In the present paper this property is needed only for solutions with zero boundary values. For them we give a self-contained proof with explicit dependence of the constants in Lemma~\ref{lem:unif-small}, under the restriction~\eqref{R}  (for bounded solutions this is not needed, see Proposition~\ref{prop:S-basic}(v)). For this reason our results are formulated for locally bounded $\opA$-superharmonic functions and for approximable solutions with their associated measures.
\end{rem}

\subsection{Generalized Orlicz potential theory}\label{ssec:aux}
\begin{lem}[Comparison Principle, Lemma 3.5, \cite{CZG-gOp}]\label{lem:cp}
Let $u\in W_{loc}^{1,\vpx}(\Omega)$ be an $\opA$-supersolution, and $v\in W^{1,\vpx}_{loc}(\Omega)$ be an $\opA$-subsolution. If $\min\{u- {v},0\} \in W^{1,\vpx}_0(\Omega)$, then $u \geq  {v}$  a.e. in $\Omega$. In particular, $\opA$-supersolutions in $W_{0}^{1,\vpx}(\Omega)$ are nonnegative.
\end{lem}
\begin{prop}[Harnack's Principle, Theorem 2,~\cite{CZG-gOp}]
\label{prop:har-princ}
If $\{u_i\}$ is a nondecreasing sequence of $\opA$-superharmonic functions finite a.e. in $\Omega$, then $u=\lim_{i \to \infty} u_i$ is $\opA$-superharmonic or infinite in~$\Omega$. If $u_i\ge0$, then up to a subsequence $Du_i\to Du$ a.e. in $\{u<\infty\}$.
\end{prop}
\begin{prop}[Minimum and maximum principles]\label{prop:mini-princ}
\begin{enumerate}[(i)]
\item If $u$ is $\opA$-superharmonic in $\Omega$ and $E\Subset\Omega$ is open, then $\min_{\overline E}u=\min_{\partial E}u$.
\item Let $U\subset\Omega$ be a bounded open set and let $w\in W^{1,\vpx}_{loc}(U)\cap C(\overline U)$ be an $\opA$-subsolution in $U$ (e.g. $\opA$-harmonic in $U$). If $w\le L$ on $\partial U$ for a constant $L$, then $w\le L$ in $U$. Similarly, if $w\in W^{1,\vpx}_{loc}(U)\cap C(\overline U)$ is an $\opA$-supersolution in $U$ and $w\ge L$ on $\partial U$, then $w\ge L$ in $U$.
\end{enumerate}
\end{prop}
\begin{proof}
(i) As $u$ is lower semicontinuous with values in $(-\infty,\infty]$, both minima are attained. If $\min_{\partial E}u=\infty$, there is nothing to prove. The constant function $h\equiv\min_{\partial E}u$ is continuous on $\overline E$ and $\opA$-harmonic in $E$, since $\opA(x,0)=0$, and $u\ge h$ on $\partial E$. By the definition, $u\ge h$ in $E$, so $\min_{\overline E}u\ge\min_{\partial E}u$. The reverse inequality is obvious.

(ii) Let $\ve>0$ and $g=(w-L-\ve)_+$. Since $w$ is continuous on the compact set $\overline U$ and $w\le L$ on $\partial U$, the set $\{w\ge L+\ve\}\cap\overline U$ is a compact subset of $U$. Take an open set $U'$ with $\{w\ge L+\ve\}\cap\overline U\subset U'\Subset U$. Then $g\in W^{1,\vpx}(U')$ has compact support in $U'$, so $g\in W^{1,\vpx}_0(U')$ by mollification, cf.~\cite[Section~6.4]{hh_book}. The constant $L+\ve$ is an $\opA$-supersolution and $w$ is an $\opA$-subsolution in $U'$, and $\min\{(L+\ve)-w,0\}=-g\in W^{1,\vpx}_0(U')$. By Lemma~\ref{lem:cp}, $w\le L+\ve$ a.e. in $U'$, hence everywhere in $U$ by continuity and the choice of $U'$. Letting $\ve\to0$ we get the first claim. The second one is proven in the same way with $g=(L-\ve-w)_+$.
\end{proof}
The proof of Proposition~\ref{prop:mini-princ} uses only the definition and Lemma~\ref{lem:cp}. We include it for the convenience of the reader, as the strong minimum principle of~\cite[Theorem~4]{CZG-gOp} is not needed here.

For $u$ $\opA$-superharmonic and finite a.e. in $\Omega$ and an open $E\Subset\Omega$ with regular $\overline{E}$ (e.g. balls, annuli, and their disjoint unions, cf.~\cite{hh-zaa}) let
$u_E=\inf\{v:\ v \ \text{is $\opA$-superharmonic in $E$ and }\liminf_{y\to x}v(y)\geq u(x)\ \text{for } x\in\partial {E}\}$
and define the {\em Poisson modification}
\begin{equation}
    \label{PuD}
P(u,E)=u\ \text{ in }\ \Omega\setminus E,\qquad P(u,E)=u_E \ \text{ in }\  E.
\end{equation}
\begin{prop}[Theorem 3,~\cite{CZG-gOp}]\label{prop:Pois}
If $u$ is $\opA$-superharmonic and finite a.e. in $\Omega$, then $P(u,E)$ is $\opA$-superharmonic in~$\Omega$, $\opA$-harmonic in $E$, and $P(u,E)\leq u$ in~$\Omega.$ If $u$ is continuous, so is $P(u,E)$.
\end{prop}

\subsection{Superlevel sets and uniform integrability}
\begin{lem}[Superlevel sets]\label{lem:superlevel}
Let $M>0$. There exists a function $\ve_M:(0,\infty)\to(0,\infty)$ depending only on $\data$, $M$ and $|\Omega|$, with $\ve_M(t)\to0$ as $t\to\infty$, such that $|\{u>t\}|\le\ve_M(t)$ for every $u\in\cS_M(\Omega)$ and $t>0$. Moreover, $T_ku\in W^{1,\vpx}_0(\Omega)$ and $\int_\Omega\vp(x,|DT_ku|)\,dx\le c\,kM$ for every $k>0$.
\end{lem}
\begin{proof}
Let $u_m$, $f_m$ be as in Definition~\ref{def:S}. Testing the equation with $T_ku_m$ and using~\eqref{ass-op} we get $\int_\Omega\vp(x,|DT_ku_m|)\,dx\le c\int_\Omega T_ku_m\,f_m\,dx\le c\,kM$. By (A0) and (aInc)$_p$, $s^{p}\le c(\vp(x,s)+1)$, so $\|DT_ku_m\|^{p}_{L^{p}}\le c(kM+|\Omega|)$. As $p<n$, the Sobolev inequality for $T_ku_m\in W^{1,p}_0(\Omega)$ with $p^*=\frac{np}{n-p}$ gives
\[
k\,|\{u_m>k\}|^{1/p^*}\le\|T_ku_m\|_{L^{p^*}}\le c\,(kM+|\Omega|)^{1/p},\] so $|\{u_m>k\}|\le c\,k^{-p^*}(kM+|\Omega|)^{p^*/p}=:\ve_M(k)$, which tends to zero as $k\to\infty$ since $p>1$. As $\{u>t\}=\bigcup_m\{u_m>t\}$ is an increasing union, the first claim follows. The second one follows from the uniform bound for $T_ku_m$, reflexivity, and $T_ku_m\to T_ku$ a.e.
\end{proof}

The following restriction on the growth is used only to identify the measure associated with an unbounded approximable solution (Proposition~\ref{prop:S-basic}(iv)):
\begin{equation}\label{R}
q<\frac{p(n-1)}{n-p}\,,\qquad\text{i.e.}\qquad q-1<s_0:=\frac{n(p-1)}{n-p}\,.
\end{equation}
As $q\le n$, it is satisfied whenever $p>\frac{n^2}{2n-1}$, and it is always satisfied if $q=p$. In the double phase case with $\alpha\in(0,1]$ and $\alpha\ge\alpha_{\rm meas}$, i.e. under \Aonem, condition~\eqref{R} holds automatically, since then $q-1\le(p-1)\big(1+\frac{\alpha}{n-1}\big)\le(p-1)\frac n{n-1}<(p-1)\frac n{n-p}$. The same restriction appears in the existence result for double phase problems with measure data~\cite[Theorem~1.4]{Baroni}.
\begin{lem}[Uniform $\psi$-integrability] 
\label{lem:unif-small}
Let $p<n$, $M>0$, and suppose that~\eqref{R} holds. There exists a nondecreasing function $\zeta=\zeta_{\data,M,|\Omega|}:(0,\infty)\to(0,\infty)$ with $\zeta(s)\to0$ as $s\to0^+$ such that the following holds. If $D\subset\Omega$ is open, $\nu\in(W^{1,\vpx}_0(D))'$ is a nonnegative Radon measure with $\nu(D)\le M$, and $w\in W^{1,\vpx}_0(D)$ is the weak solution to $-\dv\opA(x,Dw)=\nu$ in $D$, extended by zero outside $D$, then $\vr_{\psi,E}(|Dw|)\le\zeta(|E|)$ for every measurable set $E\subset\rn$.
\end{lem}
\begin{proof}
By (A0), (aInc)$_{p}$ and (aDec)$_q$, for every $\tau\ge1$, $t\ge0$ and a.e. $x$
\begin{equation}\label{psi-split}
\psi(x,t)\le c\,\tau^{q-1}+\frac{\vp(x,t)}\tau\,,\qquad c=c(\data).
\end{equation}
Indeed, if $t\le\tau$, then $\psi(x,t)\le L_p\psi(x,\tau)\le L_pL_q\tau^{q-1}\vp(x,1)\le c\,\tau^{q-1}$, and if $t>\tau$, then $\psi(x,t)=\vp(x,t)/t\le\vp(x,t)/\tau$. We use Lemma~\ref{lem:level-sets} below, whose proof is independent of the present one. Let $k\ge1$. By~\eqref{psi-split} and~\eqref{eq:slab}, for every $\tau\ge1$
\[
\int_{E\cap\{w<k\}}\psi(x,|Dw|)\,dx\le c\,\tau^{q-1}|E|+\frac{c\,kM}{\tau}\,.
\]
For $j\ge0$ let $E_j=\{2^jk\le w<2^{j+1}k\}$ and $\tau_j=(2^jk)^{\frac{1+s_0}q}\ge1$. By~\eqref{eq:level-sets}, $|E_j|\le c_M(2^jk)^{-s_0}$ with $c_M=c(\data,M,|\Omega|)$, since $p^*>s_0$. By~\eqref{psi-split} and~\eqref{eq:slab},
\[
\int_{E_j}\psi(x,|Dw|)\,dx\le c\,\tau_j^{q-1}|E_j|+\frac{c\,2^jkM}{\tau_j}\le c_M(2^jk)^{-\gamma},\qquad\gamma:=\frac{s_0-(q-1)}q>0
\]
by~\eqref{R}. Summing over $j$ we get $\int_{\{w\ge k\}}\psi(x,|Dw|)\,dx\le c_Mk^{-\gamma}$. Therefore the claim holds with
\[
\zeta(s):=\inf_{k\ge1,\ \tau\ge1}\Big(c\,\tau^{q-1}s+\frac{c\,kM}\tau+c_Mk^{-\gamma}\Big).\qedhere
\]
\end{proof}

Lemma~\ref{lem:unif-small} is used only in Proposition~\ref{prop:S-basic}(iv), to identify the measure of an
unbounded approximable solution. The potential estimates do not use it.

\subsection{Auxiliary results}
\begin{lem} \label{lem:cont-supersol}
Let $u$ be a weak solution to $-\dv \opA(x,Du)=f$ in $\Omega$, $u=0$ on $\partial\Omega,$ where $f \in C^\infty_c(\Omega)$. Then $u$ is locally H\"older continuous in $\Omega$.
\end{lem}
\begin{proof} Let $\Omega' \Subset \Omega$ be open. We cover $\Omega'$ with finitely many balls $B_j$ with $\varrho_{\vpx,B_j}(|Du|)\leq~1$ and ${\rm diam}(B_j)\leq 1$. We show that $u$ is a local quasiminimizer of
$
    \mathcal{F}(u,B_j) = \int_{B_j} \vp(x,|Du|) + \Lambda \, dx
$
for a constant $\Lambda\ge0$. Then the claim follows from \cite[Theorem~4.1]{hhl}. Fix $B' \Subset B_j$ and $v$ with $u-v \in W^{1,\vpx}_0(B')$. Testing the equation with $u-v$, using \eqref{ass-op}, Young's inequality, Lemma~\ref{lem:equivalences}, and the modular Sobolev inequality \cite[Proposition~6.2.10~(a)]{hh_book}, we get
$
    \int_{B'\cap \{u \not =v\}} \vp(x,|Du|) +\Lambda \, dx \lesssim \int_{B'\cap \{u \not =v\}} \vp(x,|Dv|) + \Lambda \, dx
$
with $\Lambda = \|\wt \vp(\cdot,|f|)\|_{L^\infty(\Omega)} +1$.
\end{proof}

\begin{lem}\label{lem:monotone-f}
If $f_j \in C_c^\infty(\Omega)$ and $f_j\le f_{j+1}$, then the weak solutions to
$-\dv \opA(x,Du_j)=f_j$ in $\Omega$, $u_j=0$ on $\partial\Omega,$ satisfy $u_j\le u_{j+1}$.
\end{lem}
\begin{proof}
Testing both equations with $\eta =(u_j-u_{j+1})_+\in W^{1,\vpx}_0(\Omega)$ gives
$
    0 \leq \int_\Omega (f_{j+1}-f_j)\eta \, dx = -\int_{\{u_j>u_{j+1}\}} (\opA(x,Du_{j+1}) - \opA(x,Du_j)) \cdot (Du_{j+1} - Du_{j})\, dx \leq 0,
$
so $D\eta=0$ a.e. by~\eqref{mon-op}, and $\eta=0$.
\end{proof}

\begin{prop}[Caccioppoli-type estimate]\label{prop:caccI}
Let $B\Subset\Omega$ be a ball, $v \in W^{1,\vpx}_{loc} (\Omega)$ a nonnegative $\opA$-subsolution, and $\eta\in C_0^\infty(B)$, $0\le\eta\le1$, such that $\eta^qv\in W^{1,\vpx}_0(B)$. Then
\begin{equation}
\label{inq:caccI}
\int_{B}\vp(x,|Dv|)\eta^{q}\,dx\leq c \int_{B}\vp\left(x,{v}|D\eta|\right)
\,dx,\qquad c=c(\data).
\end{equation}
\end{prop}
\begin{proof} Testing with $\eta^{q} v$ and using~\eqref{ass-op} we get
$\int_{B}\vp(x,|Dv|)\eta^{q}\,dx\leq c\int_{B}\psi(x,|Dv|)|D\eta|\eta^{{q}-1}{v}\,dx.$
Since $\wt\vp$ satisfies (aInc)$_{q'}$, by Lemma~\ref{lem:equivalences}, $\wt{\vp}\left(x,\eta^{{q}-1}\psi(x,t)\right)\leq c\, \eta^{q} \vp(x,t).$
Young's inequality~\eqref{in:Young} and absorption give~\eqref{inq:caccI}.
\end{proof}

\subsection{Harnack's inequality at the levels of measure data}\label{ssec:harnack}

In this subsection $p<n$, $m:=\frac{n-1}{p-1}>1$, and $s_0:=\frac{n(p-1)}{n-p}$, so that $(m-1)s_0=n$. A Carath\'eodory function $\mathcal B:\Omega\times\rn\to\rn$ is called \emph{admissible} if it satisfies~\eqref{mon-op}--\eqref{ass-op} with the same $\vp$, $c_1^\opA$ and $c_2^\opA$, and $\mathcal B$-supersolutions are defined as for $\opA$. Both $\opA$ and $\widehat\opA(x,\xi)=-\opA(x,-\xi)$ are admissible, and if $u$ is $\opA$-harmonic, then $S-u$ is $\widehat\opA$-harmonic for every constant $S$. The Harnack inequality of~\cite[Theorem~4.1]{hhl} requires smallness of the modular of $\vp(\cdot,|Du|)$ and does not apply to the auxiliary functions of Section~\ref{sec:proofs}. 

We prove the Harnack inequality on spheres directly. The comparison of $\vp(x,\cdot)$ for different $x$ is needed only up to the level of the function divided by the radius.

\begin{lem}[Level sets]\label{lem:level-sets}
Let $M>0$, let $D\subset\Omega$ be open, let $\nu\in(W^{1,\vpx}_0(D))'$ be a nonnegative Radon measure with $\nu(D)\le M$, and let $w\in W^{1,\vpx}_0(D)$ be the weak solution to $-\dv\opA(x,Dw)=\nu$ in $D$, extended by zero outside $D$. Then $w\ge0$ a.e., and for every $k>0$
\begin{equation}\label{eq:slab}
c_1^\opA\int_{\{w<k\}}\vp(x,|Dw|)\,dx\le kM,\qquad c_1^\opA\int_{\{k\le w<2k\}}\vp(x,|Dw|)\,dx\le kM,
\end{equation}
\begin{equation}\label{eq:level-sets}
|\{w\ge k\}|\le c_\flat\Big(M^{\frac n{n-p}}k^{-s_0}+|\Omega|^{\frac n{n-p}}k^{-p^*}\Big),\qquad p^*=\tfrac{np}{n-p},
\end{equation}
with $c_\flat=c_\flat(\data)$.
\end{lem}
\begin{proof}
By Lemma~\ref{lem:cp}, $w\ge0$. The functions $T_kw$ and $T_{2k}w-T_kw$ belong to $W^{1,\vpx}_0(D)$, take values in $[0,k]$, and their gradients are $\mathds{1}_{\{w<k\}}Dw$ and $\mathds{1}_{\{k\le w<2k\}}Dw$ a.e. Testing the equation with them (Remark~\ref{rem:weak-sol}) and using~\eqref{ass-op} and Remark~\ref{rem:pairing} we get~\eqref{eq:slab}. By (A0), (aInc)$_p$ and (aDec)$_q$ we have $\vp(x,t)\ge c^{-1}t^p$ for $t\ge1$, hence $t^p\le c\,\vp(x,t)+1$ for all $t\ge0$, and $\int_D|DT_kw|^p\,dx\le c(kM+|\Omega|)$. Since $T_kw\in W^{1,p}_0(D)$, the Sobolev inequality gives
$
k\,|\{w\ge k\}|^{1/p^*}\le\|T_kw\|_{L^{p^*}(D)}\le c\,(kM+|\Omega|)^{1/p},
$
which is~\eqref{eq:level-sets}, as $p^*/p=\frac n{n-p}$ and $p^*-p^*/p=s_0$.
\end{proof}

\begin{lem}[Critical mass]\label{lem:DG}
Let $\mathcal B$ be admissible, $B_{2r}=B(z,2r)\subset\Omega$, and let $v\in W^{1,\vpx}_{loc}(B_{2r})$ be a nonnegative $\mathcal B$-supersolution in $B_{2r}$. Let $0<h\le k$ with $k/h\le N$, and let $L\ge1$ be such that $\vp^+_{B_{2r}}(k/r)\le L\,\vp^-_{B_{2r}}(k/r)$. There exists $\ve_0=\ve_0(\data,L,N)\in(0,1)$, nonincreasing in $L$ and $N$, such that
\[
|\{v<k\}\cap B_{2r}|\le\ve_0|B_{2r}|\qquad\Longrightarrow\qquad v\ge k-h\ \text{ a.e. in }B_r=B(z,r).
\]
\end{lem}
\begin{proof}
For $j\ge0$ let $r_j=r(1+2^{-j})$, $B_j=B(z,r_j)$, $k_j=k-h+2^{-j}h$, $g_j=(k_j-v)_+\le k$, $A_j=\{v<k_j\}\cap B_j$, and $Y_j=|A_j|/|B_j|$. Take $\eta_j\in C_0^\infty(B_j)$ with $\mathds{1}_{B_{j+1}}\le\eta_j\le1$ and $|D\eta_j|\le2^{j+2}/r$. Testing the inequality for $v$ with $\eta_j^qg_j\ge0$ and arguing as in the proof of Proposition~\ref{prop:caccI}, by (aDec) and the assumption we obtain
\[
\int_{B_j}\vp(x,|Dg_j|)\eta_j^q\,dx\le c\int_{B_j}\vp(x,g_j|D\eta_j|)\,dx\le c\,2^{jq}\vp^+_{B_{2r}}(k/r)\,|A_j|\le c\,2^{jq}L\,\vp^-_{B_{2r}}(k/r)\,|A_j|.
\]
Let $f_j=|Dg_j|\eta_j^{q/p}$, which vanishes outside $A_j$. By (aInc)$_p$, $\vp(x,f_j)\le L_p\eta_j^q\vp(x,|Dg_j|)$. If $|A_j|>0$, Lemma~\ref{lem:Jensen-minus} on $A_j$ and $\vp^-_{B_{2r}}\le\vp^-_{A_j}$ give
$
\vp^-_{B_{2r}}\big(\barint_{A_j}f_j\,dx\big)\le c\,2^{jq}L\,\vp^-_{B_{2r}}(k/r).
$
Since $\vp^-_{B_{2r}}$ satisfies (aInc)$_p$, an inequality $\vp^-_{B_{2r}}(a)\le\Theta\,\vp^-_{B_{2r}}(b)$ with $\Theta\ge1$ implies $a\le(L_p\Theta)^{1/p}b$. Hence
\[
\int_{B_j}|Dg_j|\eta_j^{q/p}\,dx\le c\,2^{jq/p}L^{1/p}\,\frac kr\,|A_j|.
\]
On $A_{j+1}$ we have $\eta_j=1$ and $g_j\ge k_j-k_{j+1}=2^{-j-1}h$. By the H\"older and the Sobolev inequalities for $g_j\eta_j^{q/p}\in W^{1,1}_0(B_j)$,
\[
2^{-j-1}h\,|A_{j+1}|\le\int_{A_j}g_j\eta_j^{q/p}\,dx\le c\,|A_j|^{\frac1n}\int_{B_j}\Big(|Dg_j|\eta_j^{q/p}+\tfrac qp\,g_j|D\eta_j|\Big)dx\le c\,2^{jq}L^{1/p}\,\frac kr\,|A_j|^{1+\frac1n}.
\]
Dividing by $|B_{j+1}|\approx r^n$ we get $Y_{j+1}\le c\,N L^{1/p}\,2^{j(q+1)}\,Y_j^{1+\frac1n}$ with $c=c(\data)$. By the lemma on fast geometric convergence, see e.g.~\cite[Chapter~I, Lemma~4.1]{DiB}, $Y_j\to0$ provided $Y_0\le\ve_0:=(cNL^{1/p})^{-n}2^{-(q+1)n^2}$. Then $|\{v\le k-h\}\cap B_r|=0$.
\end{proof}

\begin{lem}[Expansion of positivity]\label{lem:exp}
Let $\mathcal B$ be admissible, $B_{4r}=B(z,4r)\subset\Omega$, and let $v\in W^{1,\vpx}_{loc}(B_{4r})$ be a nonnegative $\mathcal B$-supersolution in $B_{4r}$. Let $\delta\in(0,1)$, $k>0$, and let $L\ge1$ be such that $\vp^+_{B_{4r}}(t)\le L\,\vp^-_{B_{4r}}(t)$ for all $t\in[1,k/r]$. There exists $c_*=c_*(\data,L,\delta)\in(0,1)$ such that
\[
|\{v\ge k\}\cap B_{2r}|\ge\delta|B_{2r}|\qquad\Longrightarrow\qquad v\ge c_*k-r\ \text{ a.e. in }B_r.
\]
\end{lem}
\begin{proof}
Let $J\ge2$ be an integer to be fixed, depending only on $\data$, $L$ and $\delta$, and let $c_*=2^{-J-1}$. If $2^{-J}k<r$, then $c_*k-r<0\le v$ and there is nothing to prove. Let $2^{-J}k\ge r$ and $k_j=2^{-j}k$ for $j=1,\dots,J$. Then $k_j/r\in[1,k/r]$. Let $A_j=\{v<k_j\}\cap B_{2r}$ and $\Delta_j=A_j\setminus A_{j+1}$. Testing the inequality for $v$ with $\eta^q(k_j-v)_+$, where $\eta\in C_0^\infty(B_{4r})$, $\mathds{1}_{B_{2r}}\le\eta\le1$, $|D\eta|\le1/r$, as in the proof of Lemma~\ref{lem:DG} we get
\[
\int_{A_j}\vp(x,|Dv|)\,dx\le c\,r^n\vp^+_{B_{4r}}(k_j/r)\le c\,L\,r^n\vp^-_{B_{4r}}(k_j/r).
\]
If $|\Delta_j|>0$, Lemma~\ref{lem:Jensen-minus} on $\Delta_j\subset A_j$ and the argument from the proof of Lemma~\ref{lem:DG} (with $\Theta=cLr^n/|\Delta_j|\ge1$) give
\[
\int_{\Delta_j}|Dv|\,dx\le c\,L^{1/p}\,r^{\frac np}\,|\Delta_j|^{1-\frac1p}\,\frac{k_j}r.
\]
By the isoperimetric inequality of De Giorgi, see e.g.~\cite[Chapter~I, Lemma~2.2]{DiB}, applied to $v\in W^{1,1}(B_{2r})$ and the levels $k_{j+1}<k_j$, and since $\{v>k_j\}\supset\{v\ge k\}$,
\[
\tfrac{k_j}2\,|A_{j+1}|\,\delta|B_{2r}|\le(k_j-k_{j+1})\,|A_{j+1}|\,|\{v>k_j\}\cap B_{2r}|\le c\,r^{n+1}\int_{\Delta_j}|Dv|\,dx.
\]
Combining the last two displays, $\big(|A_{j+1}|/r^n\big)^{\frac p{p-1}}\le c\,(L^{1/p}/\delta)^{\frac p{p-1}}|\Delta_j|/r^n$ for $j=1,\dots,J-1$. As $A_J\subset A_{j+1}$ and the sets $\Delta_j$ are disjoint subsets of $B_{2r}$, summation gives
\[
(J-1)\Big(\frac{|A_J|}{r^n}\Big)^{\frac p{p-1}}\le c\,(L^{1/p}/\delta)^{\frac p{p-1}}.
\]
We fix $J$ so large that this implies $|A_J|\le\ve_0(\data,L,2)|B_{2r}|$. Since $k_J/r\ge1$, we have $\vp^+_{B_{2r}}(k_J/r)\le L\vp^-_{B_{2r}}(k_J/r)$, and Lemma~\ref{lem:DG} with $k_J$ and $h=k_J/2$ gives $v\ge k_J/2=c_*k$ a.e. in $B_r$.
\end{proof}

In the following proposition $1<\lambda<\Lambda\le2$, $\rho\in(0,1]$, $\Sigma=\partial B(x_0,\lambda\rho)$,
\[
\delta:=\tfrac1{100}\min\{\lambda-1,\Lambda-\lambda\},\qquad d:=\delta\rho,\qquad U_\Sigma:=\{x:\ {\rm dist}(x,\Sigma)<50d\}\subset B(x_0,\Lambda\rho)\setminus\overline{B(x_0,\rho)}.
\]
The level bound~\eqref{level-bound} is available for solutions with zero boundary values. It plays a role similar to the decay $\barint_{B_R}h(x,Du)\,dx\lesssim R^{1-n}$ of the averaged flux established for double phase energy solutions in~\cite[Corollary~7.10]{Baroni}: both bound the levels attained by measure data solutions by those of the fundamental solution.
\begin{prop}[Harnack's inequality on spheres at the levels of measure data]\label{prop:int-sph-harn}
Suppose that $\vp$ satisfies \Aonemx\ and let $M>0$.
\begin{enumerate}[(i)]
\item {\rm(Level bound.)} Let $L_0\ge1$, $r_0\in(0,\frac12]$, and let $D$, $\nu$, $w$ be as in Lemma~\ref{lem:level-sets}. Let $U\subset D$ be an open set such that $w$ is $\opA$-harmonic in $U$, and suppose that
\begin{equation}\label{comp-level}
\vp^+_{B(z,2r)}\big((2r)^{-m}\big)\le L_0\,\vp^-_{B(z,2r)}\big((2r)^{-m}\big)\qquad\text{for every ball }B(z,2r)\subset U\text{ with }r\le r_0.
\end{equation}
Then there exists $C_0=C_0(\data,M,|\Omega|,L_0)$ such that
\[
w(x)\le C_0\,{\rm dist}(x,\partial U)^{1-m}\qquad\text{for every }x\in U\text{ with }{\rm dist}(x,\partial U)\le4r_0.
\]
\item {\rm(Harnack's inequality under a level bound.)} Let $B(x_0,\Lambda\rho)\subset\Omega$ and $\Lambda_0\ge1$. There exists $C$, depending only on $\data$, $\lambda$, $\Lambda$, $\Lambda_0$, and the function $\Lambda'\mapsto c_{\Lambda'}$ in \Aonemx, such that if $u$ is a nonnegative $\opA$-harmonic function in $U_\Sigma$ with
\begin{equation}\label{level-bound}
\sup_{U_\Sigma}u\le\Lambda_0\,\rho^{1-m},
\end{equation}
then
\[
\max_{\Sigma}u\le C\Big(\min_{\Sigma}u+\rho\Big).
\]
\item {\rm(Harnack's inequality for solutions with zero boundary values.)} Let $D$, $\nu$, $w$ be as in Lemma~\ref{lem:level-sets}, and suppose that $B(x_0,\Lambda\rho)\subset\Omega$, $U:=B(x_0,\Lambda\rho)\setminus\overline{B(x_0,\rho)}\subset D$, and $w$ is $\opA$-harmonic in $U$. Then
\[
\max_{\partial B(x_0,\lambda\rho)}w\le C\Big(\min_{\partial B(x_0,\lambda\rho)}w+\rho\Big)
\]
with $C$ depending only on $\data$, $M$, $|\Omega|$, $\lambda$, $\Lambda$, and the function $\Lambda'\mapsto c_{\Lambda'}$ in \Aonemx.
\end{enumerate}
\end{prop}
\begin{proof}
{\em Proof of (i).} For $d>0$ let $U_d=\{x\in U:{\rm dist}(x,\partial U)\ge d\}$, which is a compact subset of $U$, and $\sigma(d):=\sup_{U_d}w<\infty$ (with $\sup\emptyset=-\infty$), and $\sigma$ is nonincreasing. Let $\ve_0=\ve_0(\data,L_0,2)$ be given by Lemma~\ref{lem:DG}, and let $K_1\ge1$ be so large that
\begin{equation}\label{K1}
c_\flat\Big(M^{\frac n{n-p}}(K_1/2)^{-s_0}+|\Omega|^{\frac n{n-p}}(K_1/2)^{-p^*}\Big)\le\ve_0\,\omega_n2^n,
\end{equation}
with $c_\flat$ from~\eqref{eq:level-sets}. Let $\theta:=1-2^{-m-1}/K_1\in(0,1)$.

{\em Step i.1.} We claim that if $0<2r<d$, $r\le r_0$, and $\sigma(d-2r)\le K_1r^{1-m}$, then $\sigma(d)\le\theta K_1r^{1-m}$. Let $x\in U_d$. Then $B(x,2r)\subset U_{d-2r}$, so $w\le S':=K_1r^{1-m}$ in $B(x,2r)$, and $v:=S'-w$ is nonnegative and $\widehat\opA$-harmonic in $B(x,2r)$. Let $k:=2^{-m}r^{1-m}\le S'/2$ and $h:=k/2$. Then $k/r=(2r)^{-m}$, and by~\eqref{eq:level-sets}, \eqref{K1}, $(m-1)s_0=n$, $(m-1)p^*\ge n$ and $r\le1$,
\[
|\{v<k\}\cap B(x,2r)|\le|\{w\ge S'/2\}|\le c_\flat\Big(M^{\frac n{n-p}}(K_1/2)^{-s_0}+|\Omega|^{\frac n{n-p}}(K_1/2)^{-p^*}\Big)r^n\le\ve_0|B(x,2r)|.
\]
By~\eqref{comp-level} and Lemma~\ref{lem:DG}, $v\ge k/2$ in $B(x,r)$. In particular $w(x)\le S'-k/2=\theta K_1r^{1-m}$.

{\em Step i.2.} Let $\vt:=\theta^{\frac1{m-1}}\in(0,1)$ and $C_0:=K_1\big(\frac{1-\vt}4\big)^{1-m}$. Suppose that $\sigma(d_0)>C_0d_0^{1-m}$ for some $d_0\in(0,4r_0]$, and let $\varrho_0:=\frac{1-\vt}4d_0$, so that $\sigma(d_0)>K_1\varrho_0^{1-m}$. Define $\varrho_j:=\vt^j\varrho_0$ and $d_{j+1}:=d_j-2\varrho_{j+1}$. Then $d_j\ge d_0-\frac{2\varrho_0}{1-\vt}=\frac{d_0}2$ and $\varrho_{j+1}<\varrho_0\le\min\{r_0,\frac{d_j}2\}$. We show by induction that $\sigma(d_j)>K_1\varrho_j^{1-m}$. Indeed, if this holds for $j$, then $\sigma(d_j)>K_1\varrho_j^{1-m}=\theta K_1\varrho_{j+1}^{1-m}$, and Step~i.1 with $d=d_j$ and $r=\varrho_{j+1}$ yields $\sigma(d_{j+1})=\sigma(d_j-2\varrho_{j+1})>K_1\varrho_{j+1}^{1-m}$. Consequently, $\sigma(\frac{d_0}2)\ge\sigma(d_j)>K_1\varrho_j^{1-m}\to\infty$ as $j\to\infty$, which contradicts $\sigma(\frac{d_0}2)<\infty$. Hence $\sigma(d)\le C_0d^{1-m}$ for all $d\in(0,4r_0]$.

{\em Proof of (ii).} {\em Step ii.0: comparison.} Let $y\in U_\Sigma$ and $r\le4d$. Then $4r\le1$ and $|y-x_0|\ge\rho\ge32r$ (note that $\delta\le\frac1{200}$, as $\Lambda\le2$), so \Aonemx\ applied to the ball $B(y,4r)$ gives, for every $\Lambda'\ge1$,
\begin{equation}\label{comp-ball}
\vp^+_{B(y,4r)}(t)\le\vp^+_{B(y,16r)}(t)\le c_{\Lambda'}\,\vp^-_{B(y,4r)}(t)\qquad\text{for }t\in\big[1,\Lambda'(4r)^{-m}\big].
\end{equation}
Let $\Lambda_1:=4\cdot16^m\Lambda_0$, $L_1:=c_{\Lambda_1}$, $c_1:=\min\{c_*(\data,L_1,4^{-n}),2^{-m}\}$ with $c_*$ from Lemma~\ref{lem:exp}, and $\beta:=\log_2(1/c_1)$. Further, let $\Lambda_2:=2^{\beta+m}\Lambda_0$, $L_2:=c_{\Lambda_2}$, $\ve_1:=\ve_0(\data,L_2,2^{\beta+2})$ with $\ve_0$ from Lemma~\ref{lem:DG}, and $c_2:=c_*(\data,L_1,\ve_1)$.

We shall repeatedly use the following consequence of Lemma~\ref{lem:exp} with $r=2\varrho$ and $\delta=4^{-n}$: if $y\in U_\Sigma$, $\varrho\le2d$, $B(y,8\varrho)\subset U_\Sigma$, and $u\ge\kappa$ in $B(y,\varrho)$ for some $\kappa\le2\Lambda_1(8\varrho)^{-m}\varrho$, then
\begin{equation}\label{doubling}
u\ge c_1\kappa-2\varrho\qquad\text{in }B(y,2\varrho).
\end{equation}
Indeed, for $\kappa\le0$ this is trivial, and for $\kappa>0$ the set $\{u\ge\kappa\}$ has density at least $4^{-n}$ in $B(y,4\varrho)$, while~\eqref{comp-ball} holds on $B(y,8\varrho)$ for $t\le\kappa/(2\varrho)$.

{\em Step ii.1: a point with a large value.} Let $x^*\in\Sigma$ be such that $S^*:=u(x^*)=\max_\Sigma u$. We may assume that $S^*>\rho$. The function $N(\tau):=\max_{\overline{B(x^*,\tau d)}}u$ is continuous and nondecreasing on $[0,1]$, and $N(0)=S^*$. Since $\tau\mapsto(1-\tau)^\beta N(\tau)$ is continuous, equals $S^*$ at $\tau=0$ and vanishes at $\tau=1$, there exists the largest $\tau_0\in[0,1)$ such that $(1-\tau_0)^\beta N(\tau_0)=S^*$. Let $\bar x\in\overline{B(x^*,\tau_0d)}$ be such that
\[
\bar S:=u(\bar x)=N(\tau_0)=S^*(1-\tau_0)^{-\beta},\qquad\text{and let}\quad\bar r:=\tfrac14(1-\tau_0)d.
\]
As $B(\bar x,2\bar r)\subset B(x^*,\frac{1+\tau_0}2d)$, the choice of $\tau_0$ gives
\begin{equation}\label{local-sup}
\sup_{B(\bar x,2\bar r)}u\le N\big(\tfrac{1+\tau_0}2\big)\le S^*\big(\tfrac{1-\tau_0}2\big)^{-\beta}=2^\beta\bar S.
\end{equation}
Moreover, by~\eqref{level-bound} and $\bar r\le\rho$, we have $\bar S\le\Lambda_0\rho^{1-m}\le\Lambda_0\bar r^{\,1-m}$.

{\em Step ii.2: positive density.} We claim that
\begin{equation}\label{pos-dens}
|\{u>\bar S/2\}\cap B(\bar x,2\bar r)|>\ve_1|B(\bar x,2\bar r)|.
\end{equation}
Suppose not. The function $v:=2^\beta\bar S-u$ is nonnegative in $B(\bar x,2\bar r)$ by~\eqref{local-sup} and $\widehat\opA$-harmonic. Let $k:=2^\beta\bar S-\bar S/2$ and $h:=\bar S/4$, so that $k/h\le2^{\beta+2}$ and $\{v<k\}=\{u>\bar S/2\}$. Since $1\le k/\bar r\le2^\beta\Lambda_0\bar r^{-m}=\Lambda_2(2\bar r)^{-m}$ (recall that $k\ge S^*/2>\rho/2$ and $\bar r\le d/4$), by~\eqref{comp-ball} (with $4r=2\bar r$) we have $\vp^+_{B(\bar x,2\bar r)}(k/\bar r)\le L_2\vp^-_{B(\bar x,2\bar r)}(k/\bar r)$. Lemma~\ref{lem:DG} gives $v\ge k-h$, i.e. $u\le\frac34\bar S$, in $B(\bar x,\bar r)$, which contradicts $u(\bar x)=\bar S$ and the continuity of $u$.

{\em Step ii.3: expansion to the scale $d$.} Since $\frac{\bar S}{2\bar r}\le\Lambda_0\bar r^{-m}\le\Lambda_1(4\bar r)^{-m}$, by~\eqref{pos-dens}, \eqref{comp-ball} and Lemma~\ref{lem:exp} (with $r=\bar r$, $k=\bar S/2$, $\delta=\ve_1$) we get $u\ge\kappa_0:=\frac{c_2}2\bar S-\bar r$ in $B(\bar x,\bar r)$. Let $\rho_j=2^j\bar r$ and let $J\ge0$ be the integer with $\frac12<2^J(1-\tau_0)\le1$, so that $\rho_J\in(\frac d8,\frac d4]$. Let $\kappa_{j+1}=c_1\kappa_j-2\rho_j$. Since $\kappa_j\le c_1^j\bar S\le2^{-j(m-1)}\Lambda_0\bar r^{\,1-m}\le2\Lambda_1(8\rho_j)^{-m}\rho_j$, we may apply~\eqref{doubling} for $j=0,\dots,J-1$ and obtain $u\ge\kappa_J$ in $B(\bar x,\rho_J)$. As $c_1^J=2^{-\beta J}\ge(1-\tau_0)^\beta$ and $\bar r+2\sum_{j<J}\rho_j\le3\rho_J\le d$,
\[
u\ge\kappa_J\ge c_1^J\,\tfrac{c_2}2\bar S-d\ge\tfrac{c_2}2S^*-d\qquad\text{in }B(\bar x,\tfrac d8).
\]

{\em Step ii.4: chain around the sphere.} In this step all levels are at most $S^*\le\Lambda_0\rho^{1-m}$ and all radii $\varrho$ belong to $[\frac d8,2d]$, so the condition on the level in~\eqref{doubling} holds, because $2\Lambda_1(8\varrho)^{-m}\varrho\ge\frac d4\Lambda_1(16d)^{-m}\ge\Lambda_0\rho^{1-m}$. Applying~\eqref{doubling} five times with center $\bar x$ and radii $\frac d8,\frac d4,\frac d2,d,2d$ we get
\[
u\ge\kappa^{(0)}:=c_1^5\big(\tfrac{c_2}2S^*-d\big)-8d\qquad\text{in }B(\bar x,4d)\supset B(x^*,3d).
\]
Let $\{z_1,\dots,z_K\}\subset\Sigma$ be a maximal set with $|z_i-z_j|\ge d$ for $i\ne j$. The balls $B(z_i,\frac d2)$ are disjoint and contained in $B(x_0,(\lambda+\delta)\rho)\setminus B(x_0,(\lambda-\delta)\rho)$, so $K\le K(n,\lambda,\Lambda)$, and the balls $B^i:=B(z_i,d)$ cover $\Sigma$. Write $i\sim j$ if $B^i\cap B^j\ne\emptyset$. The graph defined by $\sim$ is connected: otherwise, for a nontrivial set of indices $I$ closed under $\sim$, the sets $\Sigma\cap\bigcup_{i\in I}B^i$ and $\Sigma\cap\bigcup_{i\notin I}B^i$ would be disjoint, nonempty, relatively open, and cover $\Sigma$, which is impossible since $\Sigma$ is connected  (here $n\ge2$). If $u\ge\kappa$ in $B^i$ and $i\sim j$, then two applications of~\eqref{doubling} with center $z_i$ and radii $d,2d$ give $u\ge c_1^2\kappa-6d$ in $B(z_i,4d)\supset B^j$. Let $x^*\in B^{i_0}$. Then $B^{i_0}\subset B(x^*,3d)$ and $u\ge\kappa^{(0)}$ in $B^{i_0}$. Every index is joined with $i_0$ by a chain of length at most $K-1$, so by induction $u\ge c_1^{2K}\kappa^{(0)}-6Kd$ in every $B^j$. All the balls $B(y,8\varrho)$ used above have centers at distance at most $d$ from $\Sigma$ and radii at most $16d$, so they are contained in $U_\Sigma$. Consequently,
\[
\min_\Sigma u\ge c_1^{2K+5}\big(\tfrac{c_2}2S^*-d\big)-(6K+8)d,
\]
which gives the claim, as $d\le\rho$.

{\em Proof of (iii).} If $B(z,2r)\subset U$ and $r\le r_0:=\frac\rho{16}$, then $2r\le1$ and $|z-x_0|\ge\rho\ge16r$, so \Aonemx\ with $\Lambda'=1$, applied to the ball $B(z,2r)$, gives~\eqref{comp-level} with $L_0=c_{\Lambda'}$, $\Lambda'=1$. Since ${\rm dist}(U_\Sigma,\partial U)\ge d_\Sigma:=\frac12\min\{\lambda-1,\Lambda-\lambda\}\rho\le4r_0$, part (i) yields $\sup_{U_\Sigma}w\le C_0d_\Sigma^{1-m}=:\Lambda_0\rho^{1-m}$ with $\Lambda_0$ depending only on $\data$, $M$, $|\Omega|$, $L_0$, $\lambda$ and $\Lambda$. The claim follows from part (ii).
\end{proof}

\subsection{Approximable solutions}\label{ssec:approx}
Throughout this subsection $M>0$, $u\in\cS_M(\Omega)$, and $u_m$, $f_m$ are as in Definition~\ref{def:S}, and $\mu$ denotes a measure associated with $u$. Recall that $s_0=\frac{n(p-1)}{n-p}$, see~\eqref{R}.

\begin{prop}[Basic properties of approximable solutions]\label{prop:S-basic}
\begin{enumerate}[(i)]
\item For every $k>0$ we have $T_ku\in W^{1,\vpx}_0(\Omega)$ and $\int_\Omega\vp(x,|DT_ku|)\,dx\le c\,kM$ with $c=c(\data)$.
\item $\sup_{t>0}t^{s_0}|\{u>t\}|\le c$ with $c=c(\data,M,|\Omega|)$. In particular, $u\in L^\sigma(\Omega)$ for every $\sigma<s_0$. Moreover, for every ball $B\subset\Omega$ we have $\inf_Bu\le t_0$, where $t_0$ depends only on $\data$, $M$, $|\Omega|$ and $|B|$.
\item $u$ is nonnegative, $\opA$-superharmonic and finite a.e. in $\Omega$, and, up to a subsequence, $Du_m\to Du$ a.e., where $Du$ is the generalized gradient.
\item Suppose that $p<n$ and~\eqref{R} holds. Then the family $\{\psi(\cdot,|Du_m|)\}_m$ is uniformly integrable in $\Omega$, $\psi(\cdot,|Du|)\in L^1(\Omega)$, $\opA(\cdot,Du_m)\to\opA(\cdot,Du)$ in $L^1(\Omega)$ along the subsequence from (iii), and
\[
\int_\Omega\opA(x,Du)\cdot D\phi\,dx=\int_\Omega\phi\,d\mu\qquad\text{for every }\phi\in C_0^\infty(\Omega).
\]
In particular, the measure associated with $u$ is unique.
\item If $u$ is bounded, then $u\in W^{1,\vpx}_0(\Omega)$, the associated measure is unique, $\mu=\mu_u$, and $\mu\in(W^{1,\vpx}_0(\Omega))'$. Moreover, $u$ is the weak solution to~\eqref{eq:mu}, and $\langle\mu,u\rangle=\int_\Omega\opA(x,Du)\cdot Du\,dx$.
\end{enumerate}
\end{prop}
\begin{proof}
(i) This is the second part of Lemma~\ref{lem:superlevel}.

(ii) The proof of Lemma~\ref{lem:superlevel} gives $|\{u_m>t\}|\le c\,t^{-p^*}(tM+|\Omega|)^{p^*/p}$. Since $p^*(1-\frac1{p})=s_0$, for $t\ge|\Omega|/M$ the right-hand side is at most $c\,M^{p^*/p}t^{-s_0}$. For $t<|\Omega|/M$ we simply have $t^{s_0}|\{u_m>t\}|\le(|\Omega|/M)^{s_0}|\Omega|$. As $\{u>t\}=\bigcup_m\{u_m>t\}$ is an increasing union, the first claim follows, and the second one follows by the Cavalieri principle. Finally, choose $t_0$ with $c\,t_0^{-s_0}<|B|$. Then $|B\cap\{u\le t_0\}|>0$, so $\inf_Bu\le t_0$.

(iii) By Lemmas~\ref{lem:cont-supersol}, \ref{lem:cont-supersol-are-superharm} and~\ref{lem:cp}, the functions $u_m$ are continuous, nonnegative and $\opA$-superharmonic. By Proposition~\ref{prop:har-princ}, their limit $u$ is $\opA$-superharmonic or infinite, and $Du_m\to Du$ a.e. along a subsequence. By (ii), $u$ is finite a.e.

(iv) Let $\mu$ be associated with $u$ through the sequence $\{(u_m,f_m)\}_m$. By Lemma~\ref{lem:unif-small} with $D=\Omega$ and $\nu=f_m\,dx$, the family $\{\psi(\cdot,|Du_m|)\}_m$ is uniformly integrable. Passing to the subsequence from (iii), by the continuity of $\opA(x,\cdot)$, \eqref{ass-op}, and the Vitali convergence theorem, $\opA(\cdot,Du_m)\to\opA(\cdot,Du)$ in $L^1(\Omega)$, and the Fatou lemma gives $\psi(\cdot,|Du|)\in L^1(\Omega)$. For $\phi\in C_0^\infty(\Omega)$ we therefore have
\[
\int_\Omega\phi\,d\mu=\lim_{m}\int_\Omega\phi\,f_m\,dx=\lim_m\int_\Omega\opA(x,Du_m)\cdot D\phi\,dx=\int_\Omega\opA(x,Du)\cdot D\phi\,dx.
\]
The right-hand side does not depend on the approximating sequence, so $\mu$ is unique.

(v) Let $u\le k_0$ and let $\mu$ be associated with $u$ through $\{(u_m,f_m)\}_m$. For $k\ge k_0$ we have $u=T_ku$, so $u\in W^{1,\vpx}_0(\Omega)$ by (i). Testing the equation of $u_m$ with $u_m\le k_0$ we get $c_1^\opA\int_\Omega\vp(x,|Du_m|)\,dx\le k_0M$. By~\eqref{psi-split}, $\int_E\psi(x,|Du_m|)\,dx\le c\,\tau^{q-1}|E|+c\,k_0M/\tau$ for every measurable $E$ and $\tau\ge1$, so $\{\psi(\cdot,|Du_m|)\}_m$ is uniformly integrable. As in (iv), we obtain $\int_\Omega\opA(x,Du)\cdot D\phi\,dx=\int_\Omega\phi\,d\mu$ for $\phi\in C_0^\infty(\Omega)$. Hence $\mu$ is unique and coincides with the measure $\mu_u$ of Lemma~\ref{lem:mu-great}. The left-hand side is a bounded functional on $W^{1,\vpx}_0(\Omega)$ (Section~\ref{ssec:sols}). Hence $\mu\in(W^{1,\vpx}_0(\Omega))'$ and $u$ is the weak solution. Testing with $\eta=u$ (Remark~\ref{rem:weak-sol}) gives the last identity.
\end{proof}

The next result relies on the upper bound of Theorem~\ref{theo:annular} for approximable solutions. The proof of that theorem does not use Proposition~\ref{prop:S-away}.

\begin{prop}[Approximable solutions away from the measure]\label{prop:S-away}
Let $p<n$, let $\vp$ satisfy \Aonem, and let $\mu$ be associated with $u$ through $\{(u_m,f_m)\}_m$.
\begin{enumerate}[(i)]
\item $u$ is $\opA$-harmonic in $\Omega\setminus\supp\mu$.
\item Suppose that $\supp\mu$ is compact, $\int_\Omega f_m\,dx\to\mu(\Omega)$, and $u\le S$ in an open set $U\supset\supp\mu$. Then $u\le S$ in $\Omega$. Consequently, $u$ has the properties listed in Proposition~\ref{prop:S-basic}(v).
\end{enumerate}
\end{prop}
\begin{proof}
(i) Let $y\in\Omega\setminus\supp\mu$, and let $R\in(0,\frac14)$ be such that $B(y,4R)\Subset\Omega\setminus\supp\mu$. For $z\in B(y,R)$, the ball $B(z,2R)\subset B(y,3R)$ is not charged by $\mu$, so $\cW^{\mu,-}_{\vpx}(z,2R)=0$. By~\eqref{eq:u-est} with $\lambda=0$ and Proposition~\ref{prop:S-basic}(ii),
\[
u(z)\le C_U\Big(\inf_{B(z,R/3)}u+R\Big)\le C_U(t_0+R).
\]
Thus $u$ is bounded in $B(y,R)$. By Lemma~\ref{lem:cont-supersol-are-superharm}, $u\in W^{1,\vpx}_{loc}(B(y,R))$ is an $\opA$-supersolution there. Let $S:=\sup_{B(y,R)}u$. Since $0\le u_m\le S$ in $B(y,R)$, the functions $S-u_m$ are nonnegative $\widehat\opA$-subsolutions there, and Proposition~\ref{prop:caccI} (applied to $\widehat\opA$) gives $\int_{B(y,R/2)}\vp(x,|Du_m|)\,dx\le c\,R^n\vp^+_{B(y,R)}(S/R)$. By~\eqref{psi-split}, the family $\{\psi(\cdot,|Du_m|)\}_m$ is uniformly integrable in $B(y,R/2)$. By Proposition~\ref{prop:S-basic}(iii) and the Vitali convergence theorem, for every $\phi\in C_0^\infty(B(y,R/2))$
\[
\int\opA(x,Du)\cdot D\phi\,dx=\lim_m\int\opA(x,Du_m)\cdot D\phi\,dx=\lim_m\int\phi f_m\,dx=\int\phi\,d\mu=0,
\]
i.e. $u$ is a weak solution of $-\dv\opA(x,Du)=0$ in $B(y,R/2)$. For $B'\Subset B(y,R/2)$ and $v\in W^{1,\vpx}(B')$ with $u-v\in W^{1,\vpx}_0(B')$, testing the equation with $u-v$ and using~\eqref{ass-op}, the Young inequality~\eqref{in:Young} and Lemma~\ref{lem:equivalences}, we get
\begin{align*}
    c_1^\opA\int_{B'\cap\{u\neq v\}}\vp(x,|Du|)\,dx&\le c_2^\opA\int_{B'\cap\{u\neq v\}}\psi(x,|Du|)\,|Dv|\,dx\\&\le\frac{c_1^\opA}2\int_{B'\cap\{u\neq v\}}\vp(x,|Du|)\,dx+c\int_{B'\cap\{u\neq v\}}\vp(x,|Dv|)\,dx,
\end{align*}
i.e. $u$ is a local quasiminimizer of $w\mapsto\int\vp(x,|Dw|)\,dx$ in $B(y,R/2)$. By~\cite[Theorem~4.1]{hhl} (see also~\cite{hht}), $u$ has a H\"older continuous representative. Since $u(x)=\operatorname{ess\,lim\,inf}_{y\to x}u(y)$ for every $x\in\Omega$ by~\cite[Lemma~4.11]{CZG-gOp}, $u$ itself is continuous, hence $\opA$-harmonic in $B(y,R/2)$.

(ii) Let $k>S$ and $g_m=(T_ku_m-S)_+$. Then $g_m\in W^{1,\vpx}_0(\Omega)$ and $0\le g_m\le k-S$. Since $u_m\le u\le S$ in $U$, we have $g_m=0$ in $U$. Testing the equation of $u_m$ with $g_m$ and using~\eqref{ass-op},
\[
c_1^\opA\int_\Omega\vp(x,|Dg_m|)\,dx\le\int_\Omega\opA(x,Du_m)\cdot Dg_m\,dx=\int_\Omega g_mf_m\,dx\le(k-S)\int_{\Omega\setminus U}f_m\,dx.
\]
Let $\zeta\in C_c(U)$ satisfy $0\le\zeta\le1$ and $\zeta=1$ on $\supp\mu$. Since $\mu$ is associated with $u$ through $\{f_m\}_m$, by the assumption,
\[
\int_{\Omega\setminus U}f_m\,dx\le\int_\Omega f_m\,dx-\int_\Omega\zeta f_m\,dx\to\mu(\Omega)-\int_\Omega\zeta\,d\mu=0.
\]
Hence $\int_\Omega\vp(x,|Dg_m|)\,dx\to0$. For $\delta\in(0,1)$ and $|\xi|>\delta$, (A0) and (aInc) give $\vp(x,|\xi|)\ge c(\delta)|\xi|$. Therefore $\int_\Omega|Dg_m|\,dx\le\delta|\Omega|+c(\delta)\int_\Omega\vp(x,|Dg_m|)\,dx$, so $\|Dg_m\|_{L^1(\Omega)}\to0$. By the Poincar\'e inequality in $W^{1,1}_0(\Omega)$, also $\|g_m\|_{L^1(\Omega)}\to0$. Since $u_m\nearrow u$, we have $g_m\nearrow(T_ku-S)_+$, and thus $(T_ku-S)_+=0$ a.e. As $k>S$ is arbitrary, $u\le S$ a.e. in $\Omega$. By (i), $u$ is continuous in $\Omega\setminus\supp\mu$, so $u\le S$ everywhere there, and $u\le S$ in $U$ by assumption.
\end{proof}

\begin{rem}
Proposition~\ref{prop:S-away}(ii) is a maximum principle for approximable solutions, in the spirit of the boundedness principle for Wolff potentials~\cite{adams-hedberg}. The assumption $\int_\Omega f_m\,dx\to\mu_u(\Omega)$ excludes approximations whose mass escapes to $\partial\Omega$. It holds, for instance, if the supports of all $f_m$ lie in a fixed compact subset of $\Omega$.
\end{rem}

\section{Proofs of the main results}\label{sec:proofs}
In this section we prove Theorems~\ref{theo:main}--\ref{theo:HW}. The core of the paper is the general estimate of Theorem~\ref{theo:annular}, proven in Section~\ref{sec:proof-annular}. Theorem~\ref{theo:main} follows from it by level capping (Section~\ref{sec:proof-main}), and Theorem~\ref{theo:sharp} is obtained by testing it on explicit examples (Section~\ref{sec:sharp}). The two applications, Theorems~\ref{theo:hold} and~\ref{theo:HW}, are proven in Sections~\ref{sec:hold} and~\ref{sec:HW}.

\subsection{Proof of Theorem~\ref{theo:annular}} \label{sec:proof-annular}
The proof consists of four parts. First, for continuous and bounded supersolutions we prove the lower bound (Proposition~\ref{prop:lower}): we compare $u$ on dyadic balls with solutions to Dirichlet problems with localized data, and we estimate their energy from above on annuli by the Caccioppoli and the spherical Harnack inequalities. Second, for continuous and bounded supersolutions we prove the upper bound (Proposition~\ref{prop:upper}): we replace $u$ by its Poisson modification on a family of disjoint annuli, compare it on consecutive scales with solutions to Dirichlet problems, and estimate their energy from below on annuli by the Jensen inequality of Lemma~\ref{lem:Jensen-minus}. The upper bound is proven in a version involving finitely many annuli. Third, we pass to the limit along nondecreasing approximations (Step~1 of the proof of Theorem~\ref{theo:annular} in Section~\ref{ssec:reduction}). Finally, we treat the three cases in the statement: the lower bound, the upper bound under~\eqref{UR}, and the upper bound for approximable solutions.

Throughout this subsection $p<n$, $m=\frac{n-1}{p-1}$, we fix $M>0$ and $R\in(0,\frac14)$ with $B(x_0,2R)\Subset\Omega$, we assume that $\vp$ satisfies \Aonemx, and set
\begin{equation}
    \label{RkBk}
 R_k=2^{1-k}R\quad\text{and}\quad B_k=B(x_0,R_k),\ \ k=0,1,\dots\,.
\end{equation}
All the auxiliary functions $w_k$ below are weak solutions with zero boundary data in balls, with data of mass smaller than $M$. By Proposition~\ref{prop:int-sph-harn}(iii), the Harnack inequality on spheres holds for them with a constant depending only on $\data$, $M$, $|\Omega|$, and the function $\Lambda\mapsto c_\Lambda$ in \Aonemx. In this subsection constants denoted by $c$ and $C$ may depend on these quantities. We shall use the following inclusions for the annuli $\Ann{x_0}{r}=B(x_0,4r)\setminus\overline{B(x_0,r/12)}$:
\begin{equation}\label{annuli-incl}
B_k\setminus\tfrac23B_k\subset\Ann{x_0}{r}\ \text{ for }r\in[R_{k+2},R_{k+1}],\qquad
E_k:=\tfrac43B_{k+1}\setminus\overline{\tfrac43B_{k+2}}\subset\Ann{x_0}{r}\ \text{ for }r\in[R_{k},4R_{k}].
\end{equation}

\subsubsection{Lower bound}\label{ssec:lower-bound}
\begin{prop}\label{prop:lower}
Let $u$ be a continuous and bounded $\opA$-supersolution in an open set containing $\overline{B(x_0,2R)}$, nonnegative in $\overline{B(x_0,2R)}$, such that $\mu=\mu_u$ satisfies $\mu(B(x_0,\frac32R))<M$. Then
\begin{equation}
\label{eq:u-est-below}
\Wp(x_0,R)\le c\,\big(u(x_0)+R\big).
\end{equation}
\end{prop}

\begin{proof}  By Lemma~\ref{lem:mu-great}, $\mu\in (W^{1,{\vpx}}_0(D))'$ for every ball $D\subset B(x_0,2R)$. For $k=0,1,\dots$ we take $\theta_k\in C_0^\infty(\tfrac{5}{4}B_{k+1})$ with $\mathds{1}_{B_{k+1}}\leq \theta_k\leq \mathds{1}_{\frac{5}{4}B_{k+1}}$ and set
$\mu_{w_k}:=\theta_k\mu$. Then $\mu_{w_k}\in (W^{1,{\vpx}}_0(B_k))'$, $\mu_{w_k}(B_k)<M$, and\begin{equation}
    \label{muu=muwk}\mu_{w_k}(B_{k+1})=\mu(B_{k+1}).
\end{equation} Let $w_k\in W^{1,{\vpx}}_0(B_k)$ be the weak solution to \begin{equation}
\label{eq:muwk'}-\dv \opA(x,Dw_k)=\mu_{w_k}\quad\text{in }\ B_k.
\end{equation}
\begin{figure}[ht!]
\includegraphics[width=0.4\textwidth]{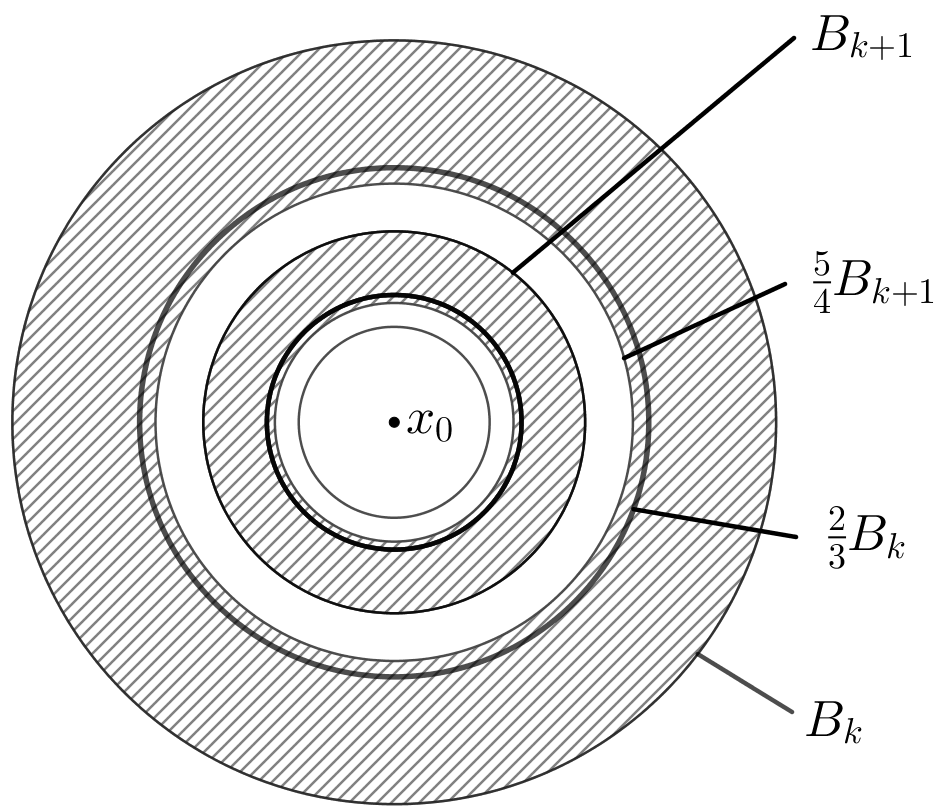}
\caption{The function $w_k$ is $\mathcal{A}$-harmonic in the outer hatched annulus $B_k\setminus\overline{\frac54B_{k+1}}$ and $w_{k+1}$ in the inner one $B_{k+1}\setminus\overline{\frac54B_{k+2}}$. The thicker spheres are $\partial\frac23B_k$ and $\partial\frac23B_{k+1}$, on which the Harnack inequality is applied. The test function $\eta_k$ equals $1$ inside $\partial\frac23B_k$.}\label{fig:lower-bound}
\end{figure}
See Fig.~\ref{fig:lower-bound}. By Lemma~\ref{lem:cp}, $w_k\geq 0$. The function $w_k$ is $\opA$-harmonic in $B_k\setminus\overline{\tfrac{5}{4}B_{k+1}}$. As balls are regular, it is continuous in $\overline{B_k}\setminus\tfrac54 B_{k+1}$ and vanishes on $\partial B_k$.

{\em Step 1. Comparison with $u$.} Since $u$ is continuous, $(w_k-u+\min_{\partial B_k}u)_+\in W^{1,{\vpx}}_0(B_k)$ is an admissible test function in the equations for $u$ and $w_k$. As $\mu_{w_k}\le\mu$, by Remark~\ref{rem:pairing}
\[
0\leq \big\langle\mu-\mu_{w_k},(w_k-u+\min_{\partial B_k}u)_+\big\rangle
=-\int_{\{w_k-u+\min_{\partial B_k}u> 0\}}\Big( \opA(x,Du)-\opA(x,Dw_k)\Big)\cdot\big(Du-Dw_k\big)\,dx\leq 0,
\]
so by~\eqref{mon-op}
\begin{equation}
    \label{wk-mniejsze}
w_k\leq u-\min_{\partial B_k}u\quad\text{in }\ B_k.
\end{equation}

{\em Step 2. Energy estimate on an annulus.} Let
$m_k=\min_{\partial \frac23B_k}w_k$, $M_k=\max_{\partial \frac23B_k}w_k$, $\bar w_k=\min\{w_k,M_k\},$
and $\eta_k\in C_0^\infty(B_k)$ with $\mathds{1}_{\frac 23 B_k}\leq \eta_k\leq \mathds{1}_{B_{k}}$ and $|D\eta_k|\leq c/R_k$. Let $A_k=B_k\setminus\frac23B_k\supset\supp D\eta_k$. Since $w_k$ is $\opA$-harmonic in $B_k\setminus\overline{\frac23B_k}$, continuous up to the boundary and vanishes on $\partial B_k$, Proposition~\ref{prop:mini-princ}(ii) gives \begin{equation}
    \label{wk-in-2/3Bk}
w_k\le M_k\quad\text{in }\ A_k.
\end{equation}
Since $w_k$ is an $\opA$-supersolution in $\frac23B_k$, continuous near $\partial\frac23B_k$ and $w_k\ge m_k$ there, the Comparison Principle gives \begin{equation}\label{i-IV-1}\bar w_k\ge m_k\quad\text{a.e. in }\ \tfrac 23 B_k.\end{equation}
The measure $\mu_{w_k}$ is supported in $\overline{\frac54B_{k+1}}\subset\frac23B_k$, where $\eta_k=1$. By~\eqref{muu=muwk}, \eqref{i-IV-1} and Remark~\ref{rem:pairing},
\[
\mathcal{I}_0:=\big(m_k+R_k\big)\mu(B_{k+1}) \le\big\langle\mu_{w_k},(m_k+R_k)\eta_k^q\big\rangle
\leq \big\langle\mu_{w_k}, (\bar w_k+R_k)\eta_k^{q}\big\rangle=:\mathcal{I}_1.\]
As $(\bar w_k+R_k) \eta_k^{q}\in W^{1,{\vpx}}_0(B_k)$, by~\eqref{eq:muwk'}, \eqref{wk-in-2/3Bk}, and $D\bar w_k=\mathds{1}_{\{w_k<M_k\}}Dw_k$,
\begin{flalign*}
\mathcal{I}_1&=\int_{ \{w_k< M_k\}} \opA(x,Dw_k)\cdot D w_k\, \eta_k^{q}\,dx +q\int_{ B_k} \opA(x,D\bar w_k)\cdot D\eta_k \, \eta_k^{{q}-1}\, (\bar w_k+R_k)\,dx\\
&\leq c \int_{ B_k} {\vp}(x,|D\bar w_k|) \eta_k^{q}\,dx
 + c\int_{ B_k } \psi(x,|D\bar w_k|)\eta_k^{{q}-1}\, \big(M_k +R_k\big)|D\eta_k| \,dx
=: \mathcal{I}_2^1+\mathcal{I}_2^2.
\end{flalign*}
The function $M_k-\bar w_k$ is a nonnegative $\widehat\opA$-subsolution, where $\widehat\opA(x,\xi)=-\opA(x,-\xi)$ satisfies~\eqref{mon-op}--\eqref{ass-op} with the same constants, bounded by $M_k$ with $\eta_k^q(M_k-\bar w_k)\in W_0^{1,\vpx}(B_k)$. By the Caccioppoli inequality (Proposition~\ref{prop:caccI} applied to $\widehat\opA$, and note that $|D(M_k-\bar w_k)|=|D\bar w_k|$) and (aDec), since the integrand below vanishes outside $\supp D\eta_k\subset A_k$,
\[
\mathcal{I}_2^1\leq c \int_{ A_k} \vp\big(x,(M_k-\bar w_k)|D\eta_k|\big)\,dx
 \leq c R_k^n\, \vp^+_{A_k}\left(\frac{M_k}{R_k}\right).
\]
For $\mathcal{I}_2^2$ we use the Young inequality as in the proof of Proposition~\ref{prop:caccI} and the Caccioppoli inequality again:
\[\mathcal{I}_2^2
\leq c \int_{ B_k }  \vp\left(x,|D\bar w_k|\right)\eta_k^{{q}}\,dx +c \int_{ A_k } \vp\big(x,(M_k+R_k)\, |D\eta_k|\big) \,dx\le c R_k^n\, \vp^+_{A_k}\left(\frac{M_k+R_k}{R_k}\right).\]

{\em Step 3. Harnack's inequality.} The function $w_k$ is nonnegative and $\opA$-harmonic in $B_k\setminus\overline{\tfrac54B_{k+1}}=B_{\Lambda\rho}\setminus\overline{B_\rho}$ with $\rho=\frac58R_k$, $\Lambda=\frac85$, and $\partial\frac23B_k=\partial B_{\lambda\rho}$ with $\lambda=\frac{16}{15}$. By Proposition~\ref{prop:int-sph-harn}(iii) with $D=B_k$ and $\nu=\mu_{w_k}$, $M_k\le C(m_k+R_k)$. By (aDec),
\[
\big(m_k+R_k\big)\mu(B_{k+1})=\mathcal{I}_0\le c\,R_k^n\,\vp^+_{A_k}\left(\frac{m_k+R_k}{R_k}\right),\quad\text{i.e.}\quad \frac{\mu(B_{k+1})}{R_k^{n-1}}\le c\,\psi^+_{A_k}\left(\frac{m_k+R_k}{R_k}\right).
\]
By Remark~\ref{rem:frozen}(b), $R_k \pspi{A_k}\big(\mu(B_{k+1})R_k^{1-n}\big)\leq c\,(m_k+R_k )$. By~\eqref{wk-mniejsze}, continuity of $u$ and $w_k$ on $\partial\frac23B_k$, and Proposition~\ref{prop:mini-princ}(i), $m_k\le \min_{\partial\frac23 B_k}u-\min_{\partial B_k}u=\min_{\overline{\frac23B_k}}u-\min_{\partial B_k}u\le \min_{\partial B_{k+1}}u-\min_{\partial B_k}u$. Hence
\begin{equation}
\label{g-est}
R_k \pspi{A_k}\left(\frac{\mu(B_{k+1})}{R_k^{n-1}}\right)\leq c\left({\min_{\partial B_{k+1}}u-\min_{\partial B_k}u+R_k} \right).
\end{equation}

{\em Step 4. Summation.} For $r\in[R_{k+2},R_{k+1}]$ we have $\mu(B(x_0,r))\le\mu(B_{k+1})$, $r^{n-1}\ge 4^{1-n}R_k^{n-1}$, and $A_k\subset\Ann{x_0}{r}$ by~\eqref{annuli-incl}, so by Remark~\ref{rem:frozen}(a),(c)
\[
\pspi{\Ann{x_0}{r}}\left(\frac{\mu(B(x_0,r))}{r^{n-1}}\right)\le \pspi{A_k}\left(\frac{4^{n-1}\mu(B_{k+1})}{R_k^{n-1}}\right)\le c\,\pspi{A_k}\left(\frac{\mu(B_{k+1})}{R_k^{n-1}}\right).
\]
Integrating over $[R_{k+2},R_{k+1}]$, using~\eqref{g-est}, and summing over $k\ge0$ we obtain
\begin{align*}
    \Wp(x_0,R)&=\sum_{k=0}^\infty\int_{R_{k+2}}^{R_{k+1}} \pspi{\Ann{x_0}{r}}\left(\frac{\mu(B(x_0,r))}{r^{n-1}}\right) dr\\
    &\leq c\sum_{k=0}^{\infty}  \left(\min_{\partial B_{k+1}}u-\min_{\partial B_{k}}u+R_{k}\right)
\le c \left(\lim_{k\to\infty}\min_{\partial B_{k}}u+4R\right).
\end{align*}
Here we used $\min_{\partial B_0}u\ge0$. By Proposition~\ref{prop:mini-princ}(i), $\min_{\partial B_{k}}u=\min_{\overline{B_{k}}}u\leq  u(x_0)$, which gives~\eqref{eq:u-est-below}.
\end{proof}

\subsubsection{Upper bound}\label{ssec:upper-bound}
Let \[\omega=\bigcup_{k=1}^\infty \left((\tfrac{3}{2}B_k)\setminus\overline{B_k}\right)\Subset B(x_0,2R).\]
For a function $u$ as below we consider its Poisson modification $v=P(u,\omega)$ and the level condition
\begin{equation}\label{top-small}
v\le\Lambda_0\,R^{1-m}\quad\text{in }\ U_3:=\big\{x:\ {\rm dist}\big(x,\partial B(x_0,\tfrac R3)\big)<\tfrac R{48}\big\}\subset\tfrac32B_3\setminus\overline{B_3},
\end{equation}
where $\Lambda_0\ge1$ is a constant.
\begin{prop}\label{prop:upper}
Let $u$ be a continuous and bounded $\opA$-supersolution in $B(x_0,2R)$, nonnegative in $\overline{B(x_0,\frac32R)}$, such that $\mu=\mu_u$ satisfies $\mu(B(x_0,\frac32R))<M$, and suppose that $v=P(u,\omega)$ satisfies~\eqref{top-small}. Then for every $K\ge2$
\begin{equation}
\label{eq:u-est-K}
\inf_{\overline{A_K}}u\leq C\left(\inf_{B(x_0,R/3)} u+R+\sum_{k=2}^{K}R_k\psmi{E_k}\left(\frac{\mu(B_k)}{R_k^{n-1}}\right)\right),\qquad A_K:=B_K\setminus\overline{\tfrac32B_{K+1}},
\end{equation}
with $E_k$ from~\eqref{annuli-incl} and $C$ depending additionally on $\Lambda_0$. Consequently,
\[
u(x_0)\leq C\left(\inf_{B(x_0,R/3)} u+R+\Wm(x_0,R)\right).
\]
\end{prop}

\begin{proof} {\em Step 1. Poisson modification.} By Proposition~\ref{prop:Pois},
\begin{equation}
    \label{P-u-omega}
v\ \text{is $\opA$-harmonic in }\ \omega,\qquad v=u\ \text{ otherwise,}\qquad v\le u,\qquad v\ge0\ \text{ in }\ \overline{B(x_0,\tfrac32R)},
\end{equation}
and $v$ is continuous.
%Indeed, $\omega\subset B(x_0,\frac32R)$, $v=u\ge0$ in $\overline{B(x_0,\frac32R)}\setminus\omega$, and on each component $O$ of $\omega$ we have $\min_{\overline O}v=\min_{\partial O}u\ge0$ by Proposition~\ref{prop:mini-princ}(i).
Let us check that $v\ge0$ in $\overline{B(x_0,\frac32R)}$. Outside $\omega$ this is clear, as $v=u$. Let $O$ be a component of $\omega$. Since $v$ is $\mathcal A$-superharmonic, Proposition~\ref{prop:mini-princ}(i) gives $\min_{\overline O}v=\min_{\partial O}v$. As $\partial O\cap\omega=\emptyset$ and $\partial O\subset\overline{B(x_0,\frac32R)}$, we get $\min_{\partial O}v=\min_{\partial O}u\ge0$.
Moreover, $v$ is continuous. Away from $x_0$ this follows from Proposition~\ref{prop:Pois} applied to finitely many components at a time. At $x_0$, if $x\in O_k=\frac32B_k\setminus\overline{B_k}$, then $\min_{\partial O_k}u\le v(x)\le u(x)$, and both bounds tend to $u(x_0)$ as $k\to\infty$.
\begin{figure}[ht!]
\includegraphics[width=0.4\textwidth]{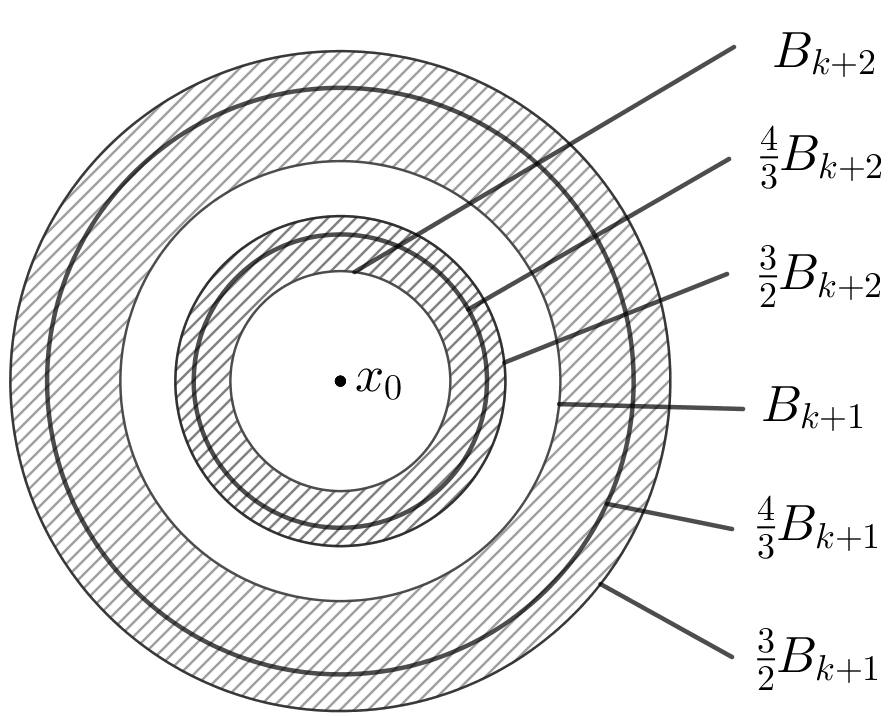}
\caption{The Poisson modification $v$ is $\mathcal{A}$-harmonic in the hatched annuli $\frac32B_j\setminus\overline{B_j}$. The functions $w_k$ and $w_{k+1}$ from Step~2 vanish on the thicker spheres $\partial\frac43B_{k+1}$ and $\partial\frac43B_{k+2}$, respectively.}\label{fig:upper-bound}
\end{figure}
See Fig.~\ref{fig:upper-bound}. As $v$ is bounded, it is an $\opA$-supersolution in $B(x_0,2R)$ (Lemma~\ref{lem:cont-supersol-are-superharm}) generating $\mu_v\in(W^{1,\vpx}_0(D))'$ for every ball $D\Subset B(x_0,2R)$. We have\begin{equation}
\label{muv=muu}\mu_v(B_k)=\mu(B_k)\quad\text{ for }\quad  k=0,1,\dots\,.
\end{equation}
Indeed, 
the set $\Gamma_k:=B_k\setminus\overline{\frac32B_{k+1}}=\{\frac34R_k<|x-x_0|<R_k\}$ does not intersect $\omega$, so $u=v$ in $\Gamma_k$ and $Du=Dv$ a.e. in $\Gamma_k$. Take radii $\frac34R_k<r_1<r_2<\dots$ with $r_j\to R_k$, and $\eta_j\in C_0^\infty(B_k)$ with $\mathds{1}_{B(x_0,r_j)}\le\eta_j\le\mathds{1}_{B(x_0,r_{j+1})}$. Then $\supp D\eta_j\subset \Gamma_k$, so
\[
\int\eta_j\,d\mu-\int\eta_j\,d\mu_v=\int_{\Gamma_k}\big(\opA(x,Du)-\opA(x,Dv)\big)\cdot D\eta_j\,dx=0.
\]
Since $\eta_j$ is nondecreasing in $j$ and converges pointwise to $\mathds{1}_{B_k}$, the monotone convergence theorem gives~\eqref{muv=muu}.

{\em Step 2. Comparison.} For $k\ge1$ let $D_k=\frac 43 B_{k+1}$ and let $w_k\in W^{1,\vpx}_0(D_k)$ be the weak solution to
$
-\dv\opA(x,D w_k)=\mu_v$ in $D_k.$
It is nonnegative and $\mu_v(D_k)\le\mu_v(B_k)=\mu(B_k)<M$. Since $\mu_v$ vanishes on $\omega$, $w_k$ is $\opA$-harmonic in $D_k\cap\omega$. In particular, it is $\opA$-harmonic near $\partial D_k\subset\frac32B_{k+1}\setminus\overline{B_{k+1}}$, continuous there, it vanishes continuously on $\partial D_k$, and it is $\opA$-harmonic in $\frac32B_{k+2}\setminus\overline{B_{k+2}}$. Testing the equations for $v$ and $w_k$ with $\big(v-\max_{\partial D_k}v-w_k\big)_+\in W^{1,\vpx}_0(D_k)$ and using~\eqref{mon-op} we get
\begin{equation}
v-\max_{\partial D_k}v\leq  w_k\quad\text{in }\ D_k\,.\label{wk>v}
\end{equation}

{\em Step 3. The key estimate on an annulus.} Let $L_k:=\min_{\partial \frac 43 B_{k+2}}w_k$. We claim that
\begin{equation}\label{Lk-est}
L_k\le c\,R_k\,\psmi{E_k}\left(\frac{\mu(B_k)}{R_k^{n-1}}\right).
\end{equation}
Let $L_k>0$ and $m:=\min\{w_k,L_k\}\in W^{1,\vpx}_0(D_k)$. Since $Dm=\mathds{1}_{\{w_k<L_k\}}Dw_k$ and $\opA(x,0)=0$, we have $\opA(x,Dm)\cdot Dm=\opA(x,Dw_k)\cdot Dm$. By the equation for $w_k$ tested with $m$ (Remark~\ref{rem:weak-sol}), Remark~\ref{rem:pairing}, and~\eqref{ass-op},
\[
L_k\,\mu_v(D_k)\ge\langle\mu_v,m\rangle=\int_{D_k}\opA(x,Dw_k)\cdot Dm\,dx=\int_{D_k}\opA(x,Dm)\cdot Dm\,dx\ge c_1^\opA\int_{D_k}\vp(x,|Dm|)\,dx.
\]
As $w_k$ is an $\opA$-supersolution in $\frac43B_{k+2}$, continuous near $\partial\frac43B_{k+2}$, and $w_k\ge L_k$ there, by the Comparison Principle $m=L_k$ a.e. in $\frac43B_{k+2}$. Hence $Dm=0$ a.e. outside $E_k$, and by Lemma~\ref{lem:radial} with $\rho_1=\frac13R_k$, $\rho_2=\frac23R_k$ we have $\barint_{E_k}|Dm|\,dy\ge c\,L_k/R_k$. By Lemma~\ref{lem:Jensen-minus} on $E_k$ and (aDec),
\[
\int_{D_k}\vp(x,|Dm|)\,dx=\int_{E_k}\vp(x,|Dm|)\,dx\ge c\,|E_k|\,\vp^-_{E_k}\Big(\barint_{E_k}|Dm|\,dy\Big)\ge c\,R_k^n\,\vp^-_{E_k}\Big(\frac{L_k}{R_k}\Big).
\]
Thus $\psi^-_{E_k}(L_k/R_k)\le c\,\mu_v(D_k)/R_k^{n-1}\le c\,\mu(B_k)/R_k^{n-1}$, and Remark~\ref{rem:frozen}(a),(b) gives~\eqref{Lk-est}. Note that no smallness of the modular of $Dm$ and no additive term appear here.

{\em Step 4. Harnack's inequality and summation.} By Proposition~\ref{prop:int-sph-harn}(iii) with $D=D_k$, $\nu=\mu_v$, $\rho=R_{k+2}$, $\lambda=\frac43$, $\Lambda=\frac32$, and~\eqref{Lk-est},
$\max_{\partial \frac 43 B_{k+2}}w_k\leq C(L_k+R_{k+2})\le c\, R_k\,\psmi{E_k}\big({\mu( B_{k})}{R_k^{1-n}}\big) + cR_k.$
By~\eqref{wk>v} we get
\[\max_{\partial \frac 43 B_{k+2}}v-\max_{\partial \frac 43 B_{k+1}}v\leq  c\, R_k\,\psmi{E_k}\left(\frac{\mu( B_{k})}{R_k^{n-1}}\right) + cR_k.\]
Summing from $k=2$ to $K$,
\begin{equation}
\label{v-sup}\max_{\partial \frac 43 B_{K+2}}v\leq \max_{\partial \frac 43 B_{3}}v+c\sum_{k=2}^K  R_k\,\psmi{E_k}\left(\frac{\mu(B_{k})}{R_k^{n-1}}\right) + c R.
\end{equation}
The function $v$ is $\opA$-harmonic and nonnegative in $\tfrac 32 B_3\setminus \overline{B_3}$. For $\rho=R_3=\frac R4$, $\lambda=\frac43$, $\Lambda=\frac32$ the set $U_\Sigma$ of Proposition~\ref{prop:int-sph-harn}(ii) equals $U_3$, and by~\eqref{top-small} we have $\sup_{U_3}v\le\Lambda_0(4\rho)^{1-m}\le\Lambda_0\rho^{1-m}$. Hence Proposition~\ref{prop:int-sph-harn}(ii) is applicable to $v$, and together with~\eqref{P-u-omega} and Proposition~\ref{prop:mini-princ}(i),
\begin{equation}
    \label{J5<J6}\max_{\partial \frac 43 B_{3}}v\leq C\Big(\min_{\partial \frac 43 B_{3}}v+R\Big)\leq C\Big(\min_{\partial \frac 43 B_{3}}u+R\Big)=C\Big(\min_{\overline{B(x_0,R/3)}}u+R\Big).
\end{equation}

{\em Step 5. Conclusion.} The closed annulus $\overline{A_K}=\{\frac34R_K\le|x-x_0|\le R_K\}$ does not intersect $\omega$, so $u=v$ there. By Proposition~\ref{prop:mini-princ}(i) for $v$,
\[
\inf_{\overline{A_K}}u=\inf_{\overline{A_K}}v\le\min_{\partial\frac34B_K}v=\min_{\overline{\frac34B_K}}v\le\min_{\partial\frac43B_{K+2}}v\le\max_{\partial\frac43B_{K+2}}v,
\]
since $\partial\frac43B_{K+2}\subset\frac34B_K$. Together with~\eqref{v-sup} and~\eqref{J5<J6} this gives~\eqref{eq:u-est-K}. For $k\ge2$ and $r\in[R_{k},R_{k-1}]$ we have $\mu(B(x_0,r))\ge\mu(B_k)$, $r^{n-1}\le 2^{n-1}R_k^{n-1}$, and $E_k\subset\Ann{x_0}{r}$ by~\eqref{annuli-incl}, so by Remark~\ref{rem:frozen}(a),(c)
\begin{equation}\label{sum-to-int}
R_k\psmi{E_k}\left(\frac{\mu(B_k)}{R_k^{n-1}}\right)\le c\int_{R_k}^{R_{k-1}}\psmi{\Ann{x_0}{r}}\left(\frac{\mu(B(x_0,r))}{r^{n-1}}\right)dr.
\end{equation}
Hence the sum in~\eqref{eq:u-est-K} is bounded by $c\,\Wm(x_0,R)$ uniformly in $K$. By the lower semicontinuity of $u$, $u(x_0)\le\liminf_{K\to\infty}\inf_{\overline{A_K}}u$.
\end{proof}

\subsubsection{Passage to the limit and conclusion}\label{ssec:reduction}
\begin{proof}[Proof of Theorem~\ref{theo:annular}] 
{\em Step 1: passage to the limit in the upper bound.} We first show the following claim. Let $u^i$ be continuous bounded $\opA$-supersolutions in $B(x_0,2R)$, nondecreasing in $i$ and converging pointwise to $u$, with $\mu_i:=\mu_{u^i}$ converging to $\mu$ locally weakly-$*$ in $B(x_0,2R)$. Let $\lambda_i\to\lambda$ with $0\le u^i-\lambda_i$ in $\overline{B(x_0,\frac32R)}$, and suppose that the assumptions of Proposition~\ref{prop:upper} hold for $u^i-\lambda_i$ for all large $i$ with the same $\Lambda_0$. Then
\begin{equation}\label{eq:limit-upper}
u(x_0)-\lambda\le C\Big(\inf_{B(x_0,R/3)} u-\lambda+R+\Wm(x_0,2R)\Big).
\end{equation}
To prove the claim, fix $K\ge2$. By~\eqref{eq:u-est-K} applied to $u^i-\lambda_i$ and $u^i\le u$,
\begin{equation}\label{eq:K-i}
\inf_{\overline{A_K}}u^i-\lambda_i\leq C\left(\inf_{B(x_0,R/3)} u-\lambda_i+R+\sum_{k=2}^{K}R_k\psmi{E_k}\left(\frac{\mu_i(B_k)}{R_k^{n-1}}\right)\right).
\end{equation}
The left-hand side converges to $\inf_{\overline{A_K}}u-\lambda$. Indeed, let $y_i\in\overline{A_K}$ realize $\min_{\overline{A_K}}u^i$ and, for a subsequence, $y_i\to y$. For fixed $j$ and $i\ge j$, $u^i(y_i)\ge u^j(y_i)$, so $\lim_i\min_{\overline{A_K}}u^i\ge u^j(y)$. Letting $j\to\infty$ gives $\lim_i\min_{\overline{A_K}}u^i\ge u(y)\ge\inf_{\overline{A_K}}u$, and the reverse inequality is obvious. On the right-hand side the sum is finite and $\limsup_i\mu_i(B_k)\le\mu(\overline{B_k})\le\mu(B_{k-1})$. Let $g=\psmi{E_k}$ and $s_k=\mu(B_{k-1})R_k^{1-n}$. If $s_k>0$, then eventually $\mu_i(B_k)R_k^{1-n}\le 2s_k$ and $\limsup_i g(\mu_i(B_k)R_k^{1-n})\le g(2s_k)$. If $s_k=0$, then $g(\mu_i(B_k)R_k^{1-n})\to0$ by Remark~\ref{rem:frozen}(a). For $r\in[R_{k-1},R_{k-2}]=[2R_k,4R_k]$ we have $\mu(B(x_0,r))\ge\mu(B_{k-1})$, $r^{n-1}\le 4^{n-1}R_k^{n-1}$, and $E_k\subset\Ann{x_0}{r}$ by~\eqref{annuli-incl}, so
\[
R_k\,g(2s_k)\le c\int_{R_{k-1}}^{R_{k-2}}\psmi{\Ann{x_0}{r}}\left(\frac{\mu(B(x_0,r))}{r^{n-1}}\right)dr.
\]
Passing to the limit in~\eqref{eq:K-i} and summing over $k=2,\dots,K$ we arrive at
$
\inf_{\overline{A_K}}u-\lambda\leq c\big(\inf_{B(x_0,R/3)} u-\lambda+R+\Wm(x_0,2R)\big).
$
Letting $K\to\infty$ and using the lower semicontinuity of $u$ we obtain~\eqref{eq:limit-upper}.

{\em Case {\rm(a)}: approximation.} Let $u$ be locally bounded and let $G$ be an open set with $\overline{B(x_0,2R)}\subset G\Subset\Omega$. Then $u\le S_G<\infty$ in $G$. By~\cite[Proposition~4.5]{CZG-gOp} there is a nondecreasing sequence $\{u^i\}_i$ of continuous $\opA$-supersolutions in $G$ converging pointwise to $u$ in $G$. Each $u^i$ solves an obstacle problem for the operator $-\dv\opA(x,\cdot)$ with a Lipschitz obstacle, see~\cite[Section~4]{ChKa} and~\cite[Propositions~3.9--3.10]{CZG-gOp}, so no variational structure is needed. We show that $\mu_i:=\mu_{u^i}\to\mu=\mu_u$ locally weakly-$*$ in $G$. Let $\eta\in C_0^\infty(G)$, $0\le\eta\le1$. As $u^1$ is continuous, $s:=\inf_{\supp\eta}u^1>-\infty$, and $s\le u^i\le S_G$ on $\supp\eta$. The functions $S_G-u^i$ are nonnegative $\widehat\opA$-subsolutions, so by the proof of Proposition~\ref{prop:caccI}
\[
\int_G\vp(x,|Du^i|)\eta^q\,dx\le c\int_G\vp\big(x,(S_G-s)|D\eta|\big)\,dx=:C_\eta.
\]
Hence $\{Du^i\}_i$ is bounded in $L^{\vpx}$ on compact subsets of $G$, and, by~\eqref{psi-split}, $\{\psi(\cdot,|Du^i|)\}_i$ is uniformly integrable there. Since $u^i\to u$ in $L^1_{loc}(G)$ and $u\in W^{1,\vpx}_{loc}(G)$ (Lemma~\ref{lem:cont-supersol-are-superharm}), we have $Du^i\rightharpoonup Du$ weakly in $L^{\vpx}$ on compact subsets of $G$. Testing the inequality for $u^i$ with $\eta(u-u^i)\ge0$ we get
\[
\int_G\eta\,\opA(x,Du^i)\cdot(Du^i-Du)\,dx\le\int_G(u-u^i)\,\opA(x,Du^i)\cdot D\eta\,dx\to0,
\]
since $\opA(\cdot,Du^i)$ is bounded in $L^{\vpcx}(\supp\eta)$ by Lemma~\ref{lem:equivalences}, and $(u-u^i)|D\eta|\to0$ in $L^{\vpx}$ by the dominated convergence theorem. Moreover, $\int_G\eta\,\opA(x,Du)\cdot(Du^i-Du)\,dx\to0$ by the weak convergence. Therefore
\[
\limsup_{i\to\infty}\int_G\eta\,\big(\opA(x,Du^i)-\opA(x,Du)\big)\cdot(Du^i-Du)\,dx\le0.
\]
The integrand is nonnegative by~\eqref{mon-op}, so it converges to zero in $L^1$ and, for a subsequence, a.e. in $\{\eta>0\}$. By the strict monotonicity~\eqref{mon-op} and the continuity of $\opA(x,\cdot)$ this implies $Du^i\to Du$ a.e. in $\{\eta>0\}$, cf.~\cite{BG}. By the Vitali convergence theorem, $\opA(\cdot,Du^i)\to\opA(\cdot,Du)$ in $L^1_{loc}(G)$ along a subsequence, and hence $\mu_i\to\mu$ locally weakly-$*$ in $G$ (for the whole sequence, as the limit is unique). Finally, for every compact set $K\subset B(x_0,2R)$, the argument used in Step~1 gives $\lim_i\min_Ku^i\ge\min_Ku\ge0$. Since $\limsup_i\mu_i(\overline{B(x_0,\frac32R)})\le\mu(\overline{B(x_0,\frac32R)})<M$, the assumptions on the mass in Propositions~\ref{prop:lower} and~\ref{prop:upper} hold for large $i$.

{\em Case {\rm(a)}: lower bound.} Let $\tilde R\in(0,R)$ and $\lambda_i:=\min\{0,\min_{\overline{B(x_0,2\tilde R)}}u^i\}$, so that $\lambda_i\le0$ and $\lambda_i\to0$. For large $i$, Proposition~\ref{prop:lower} with $\tilde R$ in place of $R$ applies to $u^i-\lambda_i$, which is nonnegative in $\overline{B(x_0,2\tilde R)}\subset G$ and generates $\mu_i$. For open balls $\mu(B(x_0,r))\le\liminf_{i}\mu_i(B(x_0,r))$. By Remark~\ref{rem:frozen}(d) and the Fatou lemma, $\Wp(x_0,\tilde R)\le\liminf_i\cW^{\mu_i,+}_{\vpx}(x_0,\tilde R)$. Since $u^i\le u$, Proposition~\ref{prop:lower} gives
$
\Wp(x_0,\tilde R)\le c\,\limsup_{i}\big(u^i(x_0)-\lambda_i+\tilde R\big)\le c\,\big(u(x_0)+R\big).
$
Letting $\tilde R\to R$ and using the monotone convergence theorem, we obtain~\eqref{eq:u-est-low}.

{\em Case {\rm(a)}: upper bound under~\eqref{UR}.} Let $\lambda\in[0,\inf_{B(x_0,2R)}u]$ and $\lambda_i=\min\{\lambda,\min_{\overline{B(x_0,\frac32R)}}u^i\}$. By the last property in the approximation step, $\lambda_i\to\lambda$. The Poisson modification of $u^i-\lambda_i$ is $v^i-\lambda_i$ with $v^i=P(u^i,\omega)$, and for large $i$ we have $-\lambda_i\le R\le S_R$, so by~\eqref{UR}
\[
0\le v^i-\lambda_i\le u-\lambda_i\le2S_R\le2R^{1-m}\qquad\text{in }\ \tfrac32B_3\setminus\overline{B_3}\supset U_3.
\]
Thus~\eqref{top-small} holds with $\Lambda_0=2$, and Step~1 gives~\eqref{eq:u-est}.

{\em Case {\rm(b)}.} Let $u\in\cS_M(\Omega)$ and let $\mu$ be associated with $u$ through $\{(u_m,f_m)\}_m$. By Lemmas~\ref{lem:cont-supersol} and~\ref{lem:cp}, the functions $u_m$ are continuous and nonnegative in $\Omega$, hence bounded on $\overline{B(x_0,2R)}$. They are $\opA$-supersolutions generating $\mu_{u_m}=f_m\,dx\to\mu$ weakly-$*$, and $\limsup_m\int_{\overline{B(x_0,\frac32R)}}f_m\,dx\le\mu(B(x_0,2R))<M$. For the lower bound we apply Proposition~\ref{prop:lower} to $u_m$ and pass to the limit by the Fatou lemma as in case~(a) (here no shift and no change of the radius are needed). For the upper bound let $\lambda_m=\min\{\lambda,\min_{\overline{B(x_0,\frac32R)}}u_m\}\to\lambda$. The Poisson modification $v_m=P(u_m,\omega)$ coincides with $u_m$ outside $\omega\Subset B(x_0,2R)$, so $v_m-u_m\in W^{1,\vpx}_0(\Omega)$ has compact support and $v_m\in W^{1,\vpx}_0(\Omega)$. Hence $v_m$ is the weak solution in $\Omega$ with datum $\mu_{v_m}\in(W^{1,\vpx}_0(\Omega))'$, and, exhausting $\Omega$ as in the proof of~\eqref{muv=muu}, $\mu_{v_m}(\Omega)=\mu_{u_m}(\Omega)\le M$. The function $v_m$ is $\opA$-harmonic in $U:=\frac32B_3\setminus\overline{B_3}=\{\frac R4<|x-x_0|<\frac38R\}$. As in the proof of Proposition~\ref{prop:int-sph-harn}(iii), condition~\eqref{comp-level} holds in $U$ with $r_0=\frac R{64}$ and $L_0=c_{\Lambda'}$, $\Lambda'=1$. Since ${\rm dist}(U_3,\partial U)\ge\frac R{48}\le4r_0$, Proposition~\ref{prop:int-sph-harn}(i) with $D=\Omega$ gives
\[
0\le v_m-\lambda_m\le v_m\le C_0\big(\tfrac R{48}\big)^{1-m}=:\Lambda_0R^{1-m}\qquad\text{in }U_3,
\]
with $\Lambda_0$ depending only on $\data$, $M$, $|\Omega|$ and $L_0$. Thus~\eqref{top-small} holds for $v_m-\lambda_m$, and Step~1 gives~\eqref{eq:u-est}.
\end{proof}

\subsection{Proof of Theorem~\ref{theo:main}}\label{sec:proof-main}
Theorem~\ref{theo:main} is a direct consequence of Theorem~\ref{theo:annular} and the level capping Lemma~\ref{lem:capping}: the latter compares the annular potentials with the potential frozen at a regular point, using that all levels attained by a measure of mass at most $M$ are bounded by $c(M)r^{-\frac{n-1}{p-1}}$, where \Aonem\ applies. It remains to choose the radii small enough for the lemma.

\begin{proof}[Proof of Theorem~\ref{theo:main}]
Since \Aonem\ implies \Aonemx, Theorem~\ref{theo:annular} applies. Let $C_L'$, $C_U'$ be its constants, and recall that $R<\frac1{32}$. Let $x_0$ be a regular point of $\vp$. By Lemma~\ref{lem:capping} with $R\le\frac1{16}$ and~\eqref{eq:u-est-low},
\[
\Wf(x_0,R)\le c\,\Wp(x_0,R)+cR\le c\,C_L'\big(u(x_0)+C_L'R\big)+cR,
\]
which is~\eqref{eq:main-low}. Similarly, by~\eqref{eq:u-est} and Lemma~\ref{lem:capping} with $2R\le\frac1{16}$,
\[
u(x_0)-\lambda\le C_U'\Big(\inf_{B(x_0,R/3)}u-\lambda+\Wm(x_0,2R)+R\Big)\le C_U\Big(\inf_{B(x_0,R/3)}u-\lambda+\Wf(x_0,2R)+R\Big).
\]
The constants depend on $\data$, $M$, $|\Omega|$, and the function $\Lambda\mapsto c_\Lambda$.
\end{proof}

\subsection{Proof of Theorem~\ref{theo:sharp}}\label{sec:sharp}
Part (i) is Lemma~\ref{lem:dp-Z}(ii). For part (ii) we construct explicit counterexamples: solutions with smooth data concentrated near a point $y_d$ close to the origin. On the one hand, we compute the potential frozen at $0$ explicitly using Remark~\ref{rem:dp}. On the other hand, we estimate the solutions from above or from below by Theorem~\ref{theo:annular}, where the annular potentials do not see the special behaviour of the coefficient at the origin. Comparing the resulting powers of $d$ shows that the frozen estimates fail exactly when $\alpha<\alpha_{\rm meas}(p,q,n)$.

\begin{proof}[Proof of Theorem~\ref{theo:sharp}]
Let $\Omega=B(0,1)$ and $a\in\cZ_a^{C_0}$. Then $\vp_a$ satisfies (A0) with $\beta_0=2^{-1/p}$, since $0\le a\le1$, and (aInc)$_p$ and (aDec)$_q$ with $L_p=L_q=1$. As $\alpha\ge\alpha_{\rm A1}(p,q,n)$, Lemma~\ref{lem:dp-Z}(i) gives (A1) with $\beta_1$ depending only on $n,p,q,\alpha,C_0$. Hence the structural constants and the function $\ve_2$ of Lemma~\ref{lem:superlevel} are uniform for such $a$. Both coefficients considered in (ii) satisfy \Aonemx\ at $x_0=0$ with $c_\Lambda$ independent of $\Lambda$ and $d$ (see below), so the constants of Theorem~\ref{theo:annular} with $x_0=0$ and $M=2$ are uniform as well.

{\em Proof of (i).} This is Lemma~\ref{lem:dp-Z}(ii).

{\em Proof of (ii).} Let $m=\frac{n-1}{p-1}$, $\gamma=m-1=\frac{n-p}{p-1}$, $\kappa=\frac{n-1+\alpha}{q-1}$, and $\beta=(q-p)m$. Note that $p<q\le n$ implies $p<n$, so $\gamma>0$. Moreover $\kappa>1$ as $q\le n<n+\alpha$. The assumption $\alpha<\alpha_{\rm meas}(p,q,n)=\beta$ is equivalent to $\kappa<m$:
\[
\kappa<m\iff(n-1+\alpha)(p-1)<(n-1)(q-1)\iff\alpha(p-1)<(n-1)(q-p).
\]
Fix $R<\frac1{32}$, and let $t_0$ be such that $\ve_2(t_0)<|B(0,R/3)|$, where $\ve_2$ is from Lemma~\ref{lem:superlevel}. For every $u\in\cS_2(\Omega)$ we then have $\inf_{B(0,R/3)}u\le t_0$.

Let $j_\ve$ be a standard radial mollifier supported in $B(0,\ve)$. For $d\in(0,R/24)$ and a point $y_d$ (with $|y_d|$ specified below) let $f_d=j_{d/4}(\cdot-y_d)\in C_c^\infty(\Omega)$, so that $\int_\Omega f_d\,dx=1$, and let $u_d\in W^{1,\vpx}_0(\Omega)$ be the weak solution to $-\dv\opA(x,Du_d)=f_d$ with the respective operator. By Lemma~\ref{lem:cont-supersol} and Lemma~\ref{lem:cont-supersol-are-superharm}, $u_d$ is continuous, nonnegative, and $\opA$-superharmonic, and $u_d\in\cS_2(\Omega)$ (constant sequence). The measure $\mu_d=f_d\,dx$ satisfies
\begin{equation}\label{sharp-mass}
\mu_d(B(0,r))=0\ \text{ for }r\le|y_d|-\tfrac d4,\qquad \mu_d(B(0,r))=1\ \text{ for }r\ge|y_d|+\tfrac d4,\qquad 0\le\mu_d(B(0,r))\le1.
\end{equation}

{\em Case (a): $a(x)=|x|^\alpha$ and $|y_d|=d$.} (Compare with the radial fundamental solution in~\cite[Section~2.5]{Baroni}.) The function $a$ satisfies~\eqref{Z-alpha} with $C_a=2^{(\alpha-1)_+}$. If $|y|\ge8r$, $x\in B(y,4r)$ and $x'\in B(y,r)$, then $|x|\le\frac32|y|$ and $|x'|\ge\frac78|y|$, so $a(x)\le(\frac{12}7)^\alpha a(x')$. Hence \Aonemx\ holds at $x_0=0$ with $c_\Lambda=(\frac{12}7)^\alpha$. The measure $\mu_d$ is associated with $u_d\in\cS_2(\Omega)$. As $a(0)=0$, we have $\psi(0,t)=t^{p-1}$, so by~\eqref{sharp-mass}
\[
\cW^{\mu_d}_{\vp_a(\cdot)}(0,R)\ge\int_{5d/4}^R r^{-m}\,dr\ge c\,d^{-\gamma}.
\]
On the other hand, $a\ge(r/12)^\alpha$ on $\Ann{0}{r}$, so $\psi^-_{\Ann{0}{r}}(t)\ge 12^{-\alpha}r^\alpha t^{q-1}$ and, by Remark~\ref{rem:frozen}(c), $\psmi{\Ann{0}{r}}(r^{1-n})\le c\,r^{-\kappa}$. By~\eqref{eq:u-est} with $\lambda=0$ and~\eqref{sharp-mass},
\[
u_d(0)\le C_U\Big(t_0+\int_{3d/4}^{2R}c\,r^{-\kappa}\,dr+R\Big)\le c\,\big(1+d^{1-\kappa}\big).
\]
Since $1-\kappa>1-m=-\gamma$, we get $u_d(0)/\cW^{\mu_d}_{\vp_a(\cdot)}(0,R)\le c\,(d^\gamma+d^{\gamma+1-\kappa})\to0$.

{\em Case (b): $a_d(x)=d^\alpha\min\{1,(d/|x|)^\vartheta\}$ and $|y_d|=d/2$.} We fix $\vartheta>0$ so large that
\[
\sigma:=\gamma\,\frac{\alpha+\vartheta}{\beta+\vartheta}>\kappa-1,
\]
which is possible since $\sigma\to\gamma=m-1>\kappa-1$ as $\vartheta\to\infty$. Note that also $\sigma>\gamma\frac\alpha\beta$, as $\alpha<\beta$. We have $0\le a_d\le d^\alpha\le1$, $a_d(0)=d^\alpha$, and $a_d$ is radially nonincreasing. It satisfies~\eqref{Z-alpha} with $C_a=2^\vartheta$: if $|x-y|\ge d$, then $a_d(x)\le d^\alpha\le|x-y|^\alpha$. If $|x-y|<d$ and $|y|\le2d$, then $a_d(y)\ge2^{-\vartheta}d^\alpha\ge2^{-\vartheta}a_d(x)$. If $|x-y|<d$ and $|y|>2d$, then $|x|\ge\frac12|y|$ and $a_d(x)\le2^\vartheta a_d(y)$. Thus $a_d\in\cZ_a^{C_0}$ provided $C_0\ge2^\vartheta$. If $|y|\ge8r$, $x\in B(y,4r)$ and $x'\in B(y,r)$, then $|x|\ge\frac12|y|$ and $|x'|\le\frac98|y|$, so $a_d(x)\le(\frac94)^\vartheta a_d(x')$. Hence \Aonemx\ holds at $x_0=0$ with $c_\Lambda=(\frac94)^\vartheta$.

For $r\ge12d$ and $x\in\Ann{0}{r}$ we have $|x|\ge\frac r{12}\ge d$, so $a_d(x)\le12^\vartheta d^{\alpha+\vartheta}r^{-\vartheta}$ and $\psi^+_{\Ann{0}{r}}(t)\le t^{p-1}+12^\vartheta d^{\alpha+\vartheta}r^{-\vartheta}t^{q-1}$. Let $r_1:=d^{\frac{\alpha+\vartheta}{\beta+\vartheta}}$. For small $d$ we have $12d\le r_1\le\frac R2$. If $r\ge r_1$, then $d^{\alpha+\vartheta}r^{-\vartheta}(r^{-m})^{q-p}=d^{\alpha+\vartheta}r^{-\vartheta-\beta}\le1$, so $\psi^+_{\Ann{0}{r}}(r^{-m})\le c\,r^{-m(p-1)}=c\,r^{1-n}$, and Remark~\ref{rem:frozen}(a),(b) gives $\pspi{\Ann{0}{r}}(r^{1-n})\ge c^{-1}r^{-m}$. By~\eqref{eq:u-est-low} and~\eqref{sharp-mass},
\[
u_d(0)\ge\frac1{C_L}\int_{r_1}^Rc^{-1}r^{-m}\,dr-C_LR\ge c^{-1}r_1^{-\gamma}-c=c^{-1}d^{-\sigma}-c.
\]
On the other hand, $\psi_{a_d}(0,t)=t^{p-1}+d^\alpha t^{q-1}$, so by Remark~\ref{rem:dp} and~\eqref{sharp-mass}
\[
\cW^{\mu_d}_{\vp_{a_d}(\cdot)}(0,2R)\le c\int_{d/4}^{2R}\min\Big\{r^{-m},\big(d^{-\alpha}r^{1-n}\big)^{\frac1{q-1}}\Big\}\,dr.
\]
The two terms in the minimum are equal at $r_*=d^{\alpha/\beta}$, and $d/4<r_*<2R$ for small $d$ since $\alpha<\beta$. Using the second term on $(d/4,r_*)$ and the first one on $(r_*,2R)$, we get
\[
\cW^{\mu_d}_{\vp_{a_d}(\cdot)}(0,2R)\le c\,d^{-\frac{\alpha}{q-1}}\int_{d/4}^{r_*}r^{-\frac{n-1}{q-1}}\,dr+c\int_{r_*}^{2R}r^{-m}\,dr\le c\,d^{1-\kappa}\big(1+|\log d|\big)+c\,d^{-\gamma\frac\alpha\beta},
\]
where the logarithm is needed only if $q=n$. Since $\sigma>\kappa-1$ and $\sigma>\gamma\frac\alpha\beta$, we conclude that
\[
\frac{u_d(0)}{\inf_{B(0,R/3)}u_d+\cW^{\mu_d}_{\vp_{a_d}(\cdot)}(0,2R)+R}\ge\frac{c^{-1}d^{-\sigma}-c}{t_0+c\,d^{1-\kappa}(1+|\log d|)+c\,d^{-\gamma\alpha/\beta}+R}\to\infty.
\]
\end{proof}

\begin{rem}
In case (a), the annular potentials are comparable: $\psi^+_{\Ann{0}{r}}(t)\le t^{p-1}+(4r)^\alpha t^{q-1}$, so $\pspi{\Ann{0}{r}}(r^{1-n})\ge c\,\min\{r^{-m},r^{-\kappa}\}=c\,r^{-\kappa}$, and Theorem~\ref{theo:annular} identifies $u_d(0)\approx d^{1-\kappa}$. Thus the annular potentials give the correct size of the solution, while the potential frozen at the point overestimates it by the factor  $d^{-(1-\kappa+\gamma)}=d^{-(m-\kappa)}$$\to\infty$. The same size is given by the corrected potential of Corollary~\ref{coro:dp-lower}: since $\mu_d(B(0,r))=1$ for $r\ge\frac54d$ and $\kappa<m$, we have $\cW^{\mu_d}_{a,\alpha}(0,R)\approx\int_{5d/4}^R\min\{r^{-m},r^{-\kappa}\}\,dr\approx d^{1-\kappa}$.
\end{rem}

\subsection{Proof of Theorem~\ref{theo:hold}}\label{sec:hold}
Both directions of the H\"older criterion rely on the fact that on the Morrey scale~\eqref{mu-control} all relevant levels $r^{\theta-1}$ stay in the energy range $[1,r^{-1}]$, where (A1-$n$) makes the frozen functions on balls and annuli comparable. For (i), the lower bound~\eqref{eq:u-est-low}, evaluated between two consecutive scales, converts the H\"older modulus of $u$ into an upper bound on the measure of balls. For (ii), the upper bound~\eqref{eq:u-est}, applied to $u$ shifted by its infimum on a larger ball, yields $\sup_{B_r}u\le c(\inf_{B_r}u+r^\theta)$ on all small balls. This gives a decay of the oscillation from the ball $B_{14r}$ to the ball $B_r$, which we iterate explicitly along the radii $14^{-j}r_0$. The H\"older exponent is computed in terms of the decay factor and $\theta$.

\begin{proof}[Proof of Theorem~\ref{theo:hold}]
Fix $\Omega'\Subset\Omega$, set $M:=\mu(\Omega')+1$ (if $u\in\cS_{M'}(\Omega)$, we take $M:=\max\{M',\mu(\Omega')+1\}$), and let $R_\cW=\frac14$ be as in Theorem~\ref{theo:annular}. Recall that \Aonem\ implies \Aonemx\ at every point.

{\em Proof of (i).} Let $x\in\Omega'$ and $r>0$ be so small that $B(x,4r)\Subset\Omega'$, $2r<R_\cW$, and $8r^\theta\le1$. The function $\hat u:=u-\inf_{B(x,4r)} u$ is $\opA$-superharmonic and finite a.e. in $\Omega$, nonnegative in $B(x,4r)$, and it generates $\mu$. Indeed, $u$ is locally bounded. If $u\in\cS_M(\Omega)$, then on every ball $B\Subset\Omega$ the argument from the proof of Proposition~\ref{prop:S-away}(i) (the Caccioppoli inequality for $\sup_Bu-u_m$, \eqref{psi-split} and the Vitali convergence theorem) shows that the associated measure coincides with $\mu_u$ in $\frac12B$. Thus case~(a) of Theorem~\ref{theo:annular} applies to $\hat u$. By~\eqref{eq:u-est-low} with $R=2r$ and the H\"older continuity of $u$,
$
\Wp(x,2r)\le C_L\big(\hat u(x)+C_L 2r\big)\le c\,r^\theta.
$
For $s\in[r,2r]$ we have $\mu(B(x,s))\ge\mu(B(x,r))$, $s^{n-1}\le 2^{n-1}r^{n-1}$, and $\Ann{x}{s}\subset B(x,8r)$, so by Remark~\ref{rem:frozen}(a),(c)
\[
r\,\pspi{B(x,8r)}\left(\frac{\mu(B(x,r))}{r^{n-1}}\right)\le c\int_r^{2r}\pspi{\Ann{x}{s}}\left(\frac{\mu(B(x,s))}{s^{n-1}}\right)ds\le c\,\Wp(x,2r)\le c\,r^{\theta}.
\]
By Remark~\ref{rem:frozen}(b) and (aDec), $\mu(B(x,r))\le c\,r^{n-1}\psi^+_{B(x,8r)}(r^{\theta-1})= c \,r^{n-\theta}\vp_{B(x,8r)}^{+}(r^{\theta-1})$. Since $1\le r^{\theta-1}\le (8r)^{-1}$, condition~\eqref{(A1-n)} on $B(x,8r)$ yields
\begin{equation*}
\mu (B(x,r)) \leq c\, r^{n-\theta} \vp^{-}_{B(x,8r)} \left (r^{\theta-1}\right )  \leq c\, r^{-\theta} \int_{B(x,r)} \vp \left (y,r^{\theta-1}\right ) \, dy.
\end{equation*}

{\em Proof of (ii).} Fix an open set $\Omega''\Subset\Omega'$, let $d={\rm dist}(\Omega'',\partial\Omega')>0$, and let $c_\mu$ and $\rho_\mu>0$ be such that~\eqref{mu-control} holds with the constant $c_\mu$ for all balls centered in $\{y:{\rm dist}(y,\Omega'')<d\}$ with radii at most $\rho_\mu$. In the case of locally bounded $u$ let $S\ge1$ be such that $u\le S$ in $\Omega'$. We fix $r_0\in(0,1)$ such that
\[
14r_0<d,\qquad 6r_0<R_\cW,\qquad 48r_0^\theta\le1,\qquad 12r_0\le\rho_\mu,
\]
and, in the bounded case, $6r_0\le S^{-\frac{p-1}{n-p}}$, so that $\max\{R,S\}\le R^{1-\frac{n-1}{p-1}}$ for $R\le6r_0$. Let $x\in\Omega''$ and $r\in(0,r_0]$. Then $B(x,14r)\Subset\Omega'$, and, in the bounded case, $R=6r$ is admissible in the sense of~\eqref{UR} for every $x_0\in B(x,r)$ and every function $u-\lambda$ with $0\le\lambda\le\inf_{B(x_0,12r)}u$, since $u-\lambda\le S$ in $\Omega'$. We write
\[
M(\rho)=\sup_{B(x,\rho)}u,\qquad m(\rho)=\inf_{B(x,\rho)}u,\qquad \omega(\rho)=M(\rho)-m(\rho).
\]

{\em Step 1: bound on the potential.} Fix $x_0\in B(x,r)$. For $s\in(0,12r]$, by~\eqref{mu-control} and~\eqref{(A1-n)} on $B(x_0,4s)$ (note that $1\le s^{\theta-1}\le (4s)^{-1}$),
\[
\frac{\mu(B(x_0,s))}{s^{n-1}}\le c\,s^{1-\theta}\vp^+_{B(x_0,4s)}(s^{\theta-1})\le c\,s^{1-\theta}\vp^-_{B(x_0,4s)}(s^{\theta-1})\le c\,\psi^-_{\Ann{x_0}{s}}(s^{\theta-1}),
\]
since $\Ann{x_0}{s}\subset B(x_0,4s)$. By Remark~\ref{rem:frozen}(b), $\psmi{\Ann{x_0}{s}}\big(\mu(B(x_0,s))s^{1-n}\big)\le c\,s^{\theta-1}$, and therefore
\begin{equation}\label{W-Morrey}
\Wm(x_0,12r)\le c\int_0^{12r}s^{\theta-1}\,ds\le c\,r^\theta.
\end{equation}
The same argument with $B(x_0,5s)$ in place of $\Ann{x_0}{s}$ shows that $\Wb(x_0,12r)\le c\,r^\theta$. Here $c$ depends only on $\data$, $\theta$, and $c_\mu$.

{\em Step 2: a Harnack-type inequality.} Let $\lambda\in\{0,m(14r)\}$. Since $B(x_0,12r)\subset B(x,14r)$, we have $\lambda\le\inf_{B(x_0,12r)}u$. By~\eqref{eq:u-est} with $R=6r$, \eqref{W-Morrey}, $B(x_0,R/3)=B(x_0,2r)\supset B(x,r)$, and $6r\le 6r^\theta$, we obtain
\[
 u(x_0)-\lambda\leq C_U\left(\inf_{B(x_0,2r)}u-\lambda+ 6r + \Wm(x_0,12r)\right)\le c\left(m(r)-\lambda+ r^\theta\right).
\]
Taking the supremum over $x_0\in B(x,r)$, we find $c_\sharp\ge2$, depending only on $\data$, $\theta$, and $c_\mu$, such that for all $x\in\Omega''$ and $r\in(0,r_0]$
\begin{equation}\label{Harnack-Morrey}
M(r)\le c_\sharp\big(m(r)+r^\theta\big)\qquad\text{and}\qquad M(r)-m(14r)\le c_\sharp\big(m(r)-m(14r)+r^\theta\big).
\end{equation}

{\em Step 3: local boundedness.} Let $S''=\sup\{u(y):\ {\rm dist}(y,\Omega'')<r_0\}$. In the bounded case $S''\le S$. If $u\in\cS_{M'}(\Omega)$, then $m(r_0)\le t_0$ for every $x\in\Omega''$ by Proposition~\ref{prop:S-basic}(ii), where $t_0$ depends only on $\data$, $M'$, $|\Omega|$ and $r_0$, so the first inequality in~\eqref{Harnack-Morrey} gives $S''\le c_\sharp(t_0+1)$. In both cases $S''<\infty$. In particular $u$ is finite everywhere in $\Omega''$ and $\omega(r_0)\le S''$ for every $x\in\Omega''$.

{\em Step 4: decay of the oscillation.} Since $M(r)\le M(14r)$, we have $m(r)-m(14r)\le\omega(14r)-\omega(r)$. By the second inequality in~\eqref{Harnack-Morrey},
\[
\omega(r)=\big(M(r)-m(14r)\big)-\big(m(r)-m(14r)\big)\le(c_\sharp-1)\big(m(r)-m(14r)\big)+c_\sharp r^\theta\le(c_\sharp-1)\big(\omega(14r)-\omega(r)\big)+c_\sharp r^\theta.
\]
Dividing by $c_\sharp$, we arrive at
\begin{equation}\label{osc-decay}
\omega(r)\le\kappa\,\omega(14r)+r^\theta\qquad\text{for all }r\in(0,r_0],\qquad \kappa:=1-\frac1{c_\sharp}\in\big[\tfrac12,1\big).
\end{equation}

{\em Step 5: iteration.} Let $\rho_j=14^{-j}r_0$ for $j\ge0$. By~\eqref{osc-decay} with $r=\rho_{j+1}$ we have $\omega(\rho_{j+1})\le\kappa\,\omega(\rho_j)+\rho_{j+1}^\theta$, so by induction
\[
\omega(\rho_j)\le\kappa^j\omega(r_0)+\sum_{i=1}^j\kappa^{j-i}\rho_i^\theta\qquad\text{for } j\ge1.
\]
Let $\tau=\max\{\kappa,14^{-\theta}\}\in(0,1)$. As $\rho_i^\theta=r_0^\theta14^{-i\theta}\le r_0^\theta\tau^i$ and $\kappa\le\tau$, we get
\[
\omega(\rho_j)\le\tau^j\omega(r_0)+r_0^\theta\sum_{i=1}^j\tau^{j-i}\tau^{i}=\tau^j\big(\omega(r_0)+j\,r_0^\theta\big).
\]
Let $\gamma=\frac{\log(1/\tau)}{2\log14}$, so that $\tau^{j/2}=14^{-j\gamma}$ and $\gamma\le\frac\theta2$. Since $\sup_{t\ge0}t\,\tau^{t/2}=\frac{2}{{\rm e}\log(1/\tau)}=:c_\tau$, we obtain
\[
\omega(\rho_j)\le\tau^{j/2}\big(\tau^{j/2}\omega(r_0)+j\tau^{j/2}r_0^\theta\big)\le 14^{-j\gamma}\big(S''+c_\tau\big)\qquad\text{for all } j\ge0.
\]
For $r\in(0,r_0]$ take $j\ge0$ with $\rho_{j+1}<r\le\rho_j$. Then $14^{-j}=\rho_j/r_0<14\,r/r_0$, and hence
\begin{equation}\label{osc-final}
\omega(r)\le\omega(\rho_j)\le K\,r^\gamma\qquad\text{with}\quad K=14^\gamma r_0^{-\gamma}\big(S''+c_\tau\big),
\end{equation}
for every $x\in\Omega''$ and $r\in(0,r_0]$.

{\em Step 6: H\"older continuity.} Let $y,z\in\Omega''$. If $|y-z|<r_0/2$, then $z\in B(y,2|y-z|)$ and $2|y-z|<r_0$, so by~\eqref{osc-final} with $x=y$ we get $|u(y)-u(z)|\le K\,2^\gamma|y-z|^\gamma$. If $|y-z|\ge r_0/2$, then $|u(y)-u(z)|\le S''\le S''(2|y-z|/r_0)^\gamma$. Therefore
\[
|u(y)-u(z)|\le 2^\gamma\big(K+S''r_0^{-\gamma}\big)\,|y-z|^\gamma\qquad\text{for all }y,z\in\Omega''.
\]
As $\Omega''\Subset\Omega'\Subset\Omega$ are arbitrary, $u$ is locally H\"older continuous in $\Omega$ with the exponent $\gamma\in(0,\frac\theta2]$, which depends only on $\data$, $\theta$, and $c_\mu$.
\end{proof}

\subsection{Proof of Theorem~\ref{theo:HW}}\label{sec:HW}
We mollify $\mu$ and solve the problems with the smooth data $j_\ve*\mu$. These solutions are approximable, so both estimates of Theorem~\ref{theo:annular} hold for them on all small balls without further conditions. Lemma~\ref{lem:moll} below transfers the potentials of the mollified measures at points close to $\supp\mu$ to ball-frozen potentials of $\mu$ at points of $\supp\mu$. This is where freezing on balls is needed, since annuli centered at nearby points are not nested. For the sufficiency we integrate the upper bound against $\mu$ and obtain an energy bound uniform in $\ve$. For the necessity we integrate the lower bound and use a uniform bound for the mollified data in the dual space. In this way we need neither a superharmonic representative of the energy solution nor a pointwise interpretation of the pairing $\langle\mu,u\rangle$.

\begin{lem}[Potentials of mollified measures]\label{lem:moll}
Let $\mu$ be a nonnegative bounded Radon measure, let $j_\ve$ be a standard radial mollifier supported in $B(0,\ve)$, and let $\nu_\ve=(j_\ve*\mu)\,dx$. If $0<\ve\le R$ and $|x-z|\le\ve$, then
\[
\cW^{\nu_\ve,-}_{\vpx}(x,2R)\le c\,\Wb(z,6R)\qquad\text{with }c=c(n,p,q,L_p,L_q).
\]
Moreover, if $0<\ve\le R/3$ and $|x-z|\le\ve$, then
\[
\cW^{\nu_\ve,+}_{\vpx}(x,R)\ge c^{-1}\int_\ve^{R/3}\pspi{B(z,15\varrho)}\Big(\frac{\mu(B(z,\varrho))}{\varrho^{n-1}}\Big)d\varrho .
\]
\end{lem}
\begin{proof}
Since $0\le j_\ve*\mathds{1}_{B(x,r)}\le\min\{1,\|j_\ve\|_\infty|B_r|\}$ and this function is supported in $B(x,r+\ve)$, we have
\[
\nu_\ve(B(x,r))\le\min\{1,c\,(r/\ve)^n\}\,\mu(B(z,r+2\ve)).
\]
\emph{Case $r\in[\ve,2R]$.} Here $\nu_\ve(B(x,r))\le\mu(B(z,3r))$ and $\Ann{x}{r}\subset B(x,4r)\subset B(z,5r)$. By Remark~\ref{rem:frozen}(a),(c) and the substitution $\varrho=3r$,
\[
\int_\ve^{2R}\psmi{\Ann{x}{r}}\Big(\frac{\nu_\ve(B(x,r))}{r^{n-1}}\Big)dr\le c\int_{3\ve}^{6R}\psmi{B(z,5\varrho)}\Big(\frac{\mu(B(z,\varrho))}{\varrho^{n-1}}\Big)d\varrho .
\]
\emph{Case $r<\ve$.} Here $\nu_\ve(B(x,r))r^{1-n}\le c\,\mu(B(z,3\ve))\ve^{1-n}$ and $\Ann{x}{r}\subset B(z,5\ve)$. For $\varrho\in[3\ve,6\ve]$ we have $\mu(B(z,\varrho))\ge\mu(B(z,3\ve))$, $\varrho^{1-n}\ge 6^{1-n}\ve^{1-n}$ and $B(z,5\varrho)\supset B(z,5\ve)$. Hence, by Remark~\ref{rem:frozen}(a),(c),
\[
\int_0^{\ve}\psmi{\Ann{x}{r}}\Big(\frac{\nu_\ve(B(x,r))}{r^{n-1}}\Big)dr\le c\,\ve\,\psmi{B(z,5\ve)}\Big(\frac{\mu(B(z,3\ve))}{(3\ve)^{n-1}}\Big)\le c\int_{3\ve}^{6\ve}\psmi{B(z,5\varrho)}\Big(\frac{\mu(B(z,\varrho))}{\varrho^{n-1}}\Big)d\varrho .
\]
Summing the two estimates gives the first claim.

For the second claim let $r\in[3\ve,R]$. Since $j_\ve*\mathds{1}_{B(x,r)}=1$ on $B(x,r-\ve)\supset B(z,r-2\ve)\supset B(z,r/3)$, we have $\nu_\ve(B(x,r))\ge\mu(B(z,r/3))$. Moreover, $\Ann{x}{r}\subset B(x,4r)\subset B(z,5r)$. By Remark~\ref{rem:frozen}(a),(c) and the substitution $\varrho=r/3$,
\[
\int_{3\ve}^{R}\pspi{\Ann{x}{r}}\Big(\frac{\nu_\ve(B(x,r))}{r^{n-1}}\Big)dr\ge c^{-1}\int_{\ve}^{R/3}\pspi{B(z,15\varrho)}\Big(\frac{\mu(B(z,\varrho))}{\varrho^{n-1}}\Big)d\varrho .
\]
\end{proof}

\begin{proof}[Proof of Theorem~\ref{theo:HW}]
Let $M:=\mu(\Omega)+1$ and let $R_0\in(0,\frac1{160}]$ be such that $32R_0<{\rm dist}(\supp\mu,\partial\Omega)$. Recall that \Aonem\ implies \Aonemx\ at every point, so Theorem~\ref{theo:annular} applies with every center $x$ such that $B(x,2R)\Subset\Omega$, $R\le R_0$. The integrals of the potentials are understood as in Remark~\ref{rem:meas}.

{\em Step 1: the radius.} By (A0) and (aInc), $\psmi{E}(s)\le c\max\{s^{\frac1{p-1}},s^{\frac1{q-1}}\}$ for every set $E$. Hence for $0<R'<R$ the difference
\[
\Wb(x,R)-\Wb(x,R')\le(R-R')\sup_{r\ge R'}\psmi{B(x,5r)}\big(\mu(\Omega)r^{1-n}\big)
\]
is bounded uniformly in $x$. As $\Wb(x,\cdot)$ is nondecreasing, $\int_\Omega\Wb(x,R)\,d\mu(x)$ is finite for some $R>0$ if and only if it is finite for every $R>0$. The same applies to $\Wf$ at regular points.

{\em Step 2: sufficiency.} Let $R\le R_0$ and $\int_\Omega\Wb(x,6R)\,d\mu(x)<\infty$.

For $\ve\in(0,R)$ let $f_\ve=j_\ve*\mu\in C_c^\infty(\Omega)$. Then $\int_\Omega f_\ve\,dx=\mu(\Omega)<M$. Let $w_\ve\in W^{1,\vpx}_0(\Omega)$ be the weak solution to $-\dv\opA(x,Dw_\ve)=f_\ve$. The constant sequence $w_\ve,w_\ve,\dots$ shows that $w_\ve\in\cS_M(\Omega)$. By Proposition~\ref{prop:S-basic}(ii), $\inf_{B(x,R/3)}w_\ve\le t_0$ for every $x$, with $t_0=t_0(\data,M,|\Omega|,R)$ independent of $\ve$.

Let $z\in\supp\mu$ and $x\in B(z,\ve)$. Then $B(x,2R)\Subset\Omega$, and the measure $f_\ve\,dx$ has mass smaller than $M$. By~\eqref{eq:u-est} with $\lambda=0$ and Lemma~\ref{lem:moll},
\[
w_\ve(x)\le C_U\big(t_0+c\,\Wb(z,6R)+R\big).
\]
Consequently, $(j_\ve*w_\ve)(z)\le C_U\big(t_0+c\,\Wb(z,6R)+R\big)$ for every $z\in\supp\mu$.

Testing the equation with $w_\ve$ and using the Tonelli theorem, we get
\[
c_1^\opA\int_\Omega\vp(x,|Dw_\ve|)\,dx\le\int_\Omega w_\ve f_\ve\,dx=\int_\Omega(j_\ve*w_\ve)\,d\mu\le C_U\Big((t_0+R)\,\mu(\Omega)+c\int_\Omega\Wb(z,6R)\,d\mu(z)\Big)=:C_0,
\]
with $C_0$ independent of $\ve$. For $\eta\in C_0^\infty(\Omega)$, by~\eqref{ass-op}, the H\"older inequality, and Lemma~\ref{lem:equivalences},
\[
\Big|\int_\Omega(j_\ve*\eta)\,d\mu\Big|=\Big|\int_\Omega\eta\,f_\ve\,dx\Big|=\Big|\int_\Omega\opA(x,Dw_\ve)\cdot D\eta\,dx\Big|\le c\,(C_0+1)\,\|\eta\|_{W^{1,\vpx}(\Omega)},
\]
since $\int_\Omega\wt\vp(x,\psi(x,|Dw_\ve|))\,dx\le c\int_\Omega\vp(x,|Dw_\ve|)\,dx\le cC_0$. Letting $\ve\to0$ we obtain $|\int_\Omega\eta\,d\mu|\le c(C_0+1)\|\eta\|_{W^{1,\vpx}(\Omega)}$, so $\mu\in(W^{1,\vpx}_0(\Omega))'$.

{\em Step 3: necessity.} Let $\mu\in(W^{1,\vpx}_0(\Omega))'$, $R\le R_0$, $\ve\in(0,R/3)$, and let $f_\ve$, $w_\ve$ be as in Step~2. Recall that $w_\ve$ is continuous and nonnegative. Let $\chi\in C_0^\infty(\Omega)$ be such that $\chi=1$ in a neighbourhood of $\supp\mu$ and ${\rm dist}(\supp\chi,\partial\Omega)>R_0$. Then $\chi\,(j_\ve*w_\ve)\in C_0^\infty(\Omega)$, where $w_\ve$ is extended by zero, and by the Tonelli theorem
\[
\int_\Omega w_\ve f_\ve\,dx=\int_\Omega(j_\ve*w_\ve)\,d\mu=\big\langle\mu,\chi\,(j_\ve*w_\ve)\big\rangle\le\|\mu\|_{(W^{1,\vpx}_0(\Omega))'}\,\|\chi\,(j_\ve*w_\ve)\|_{W^{1,\vpx}(\Omega)}.
\]
Since $|j_\ve*g|\le c\,\mathcal Mg$, where $\mathcal M$ is the maximal operator, which is bounded in $L^{\vpx}(\Omega)$ under (A0), (A1) and (aInc)$_p$, $p>1$, cf.~\cite[Section~4.3]{hh_book}, and $D(j_\ve*w_\ve)=j_\ve*Dw_\ve$ on $\supp\chi$, we have $\|\chi\,(j_\ve*w_\ve)\|_{W^{1,\vpx}(\Omega)}\le c_\chi\|w_\ve\|_{W^{1,\vpx}(\Omega)}$. By the Poincar\'e inequality in $W^{1,\vpx}_0(\Omega)$, cf.~\cite[Section~6.2]{hh_book}, and the relation between the norm and the modular under (aInc)$_p$ and (aDec)$_q$, $\|w_\ve\|_{W^{1,\vpx}(\Omega)}\le c\max\{E_\ve^{1/p},E_\ve^{1/q}\}$ with $E_\ve:=\int_\Omega\vp(x,|Dw_\ve|)\,dx$. Testing the equation with $w_\ve$ and using~\eqref{ass-op} we get
\[
c_1^\opA E_\ve\le\int_\Omega w_\ve f_\ve\,dx\le C\max\{E_\ve^{1/p},E_\ve^{1/q}\},
\]
with $C$ independent of $\ve$. As $p>1$, this gives $E_\ve\le C_1$ and $\int_\Omega(j_\ve*w_\ve)\,d\mu=\int_\Omega w_\ve f_\ve\,dx\le C_2$ with $C_1,C_2$ independent of $\ve$.

Let $z\in\supp\mu$ and $x\in B(z,\ve)$. Then $B(x,2R)\Subset\Omega$, and $\nu_\ve=f_\ve\,dx$ is the measure associated with $w_\ve\in\cS_M(\Omega)$. By~\eqref{eq:u-est-low} and the second part of Lemma~\ref{lem:moll},
\[
w_\ve(x)\ge\frac1{C_L}\,\cW^{\nu_\ve,+}_{\vpx}(x,R)-C_LR\ge c^{-1}I_\ve(z)-C_LR,\qquad I_\ve(z):=\int_\ve^{R/3}\pspi{B(z,15\varrho)}\Big(\frac{\mu(B(z,\varrho))}{\varrho^{n-1}}\Big)d\varrho.
\]
Hence $(j_\ve*w_\ve)(z)\ge c^{-1}I_\ve(z)-C_LR$ for every $z\in\supp\mu$, and integration with respect to $\mu$ gives $\int_\Omega I_\ve\,d\mu\le c\,(C_2+C_LR\,\mu(\Omega))$. Letting $\ve\to0$, by the monotone convergence theorem,
\[
\int_\Omega\int_0^{R/3}\pspi{B(z,15\varrho)}\Big(\frac{\mu(B(z,\varrho))}{\varrho^{n-1}}\Big)d\varrho\,d\mu(z)<\infty.
\]
It remains to compare the integrand with that of $\Wb$, which is done as in the proof of Lemma~\ref{lem:capping}. Let $\varrho\le R/3$, $s_\varrho=\mu(B(z,\varrho))\varrho^{1-n}\le M\varrho^{1-n}$, and $\tau=\psmi{B(z,5\varrho)}(s_\varrho)$. If $\tau>1$, then $\tau\le c_0\varrho^{-m}=5^mc_0(5\varrho)^{-m}$ with $c_0=c_0(\data,M)$, so by \Aonem\ on the ball $B(z,5\varrho)$ with $\Lambda=5^mc_0$,
\[
\psi^+_{B(z,15\varrho)}(\tau)\le\psi^+_{B(z,20\varrho)}(\tau)\le c_\Lambda\psi^-_{B(z,5\varrho)}(\tau)\le c\,s_\varrho,
\]
and Remark~\ref{rem:frozen}(a),(b) gives $\tau\le c\,\pspi{B(z,15\varrho)}(s_\varrho)$. Therefore $\psmi{B(z,5\varrho)}(s_\varrho)\le c\,\pspi{B(z,15\varrho)}(s_\varrho)+1$, and $\int_\Omega\Wb(z,R/3)\,d\mu(z)<\infty$.

{\em Step 4: the potential frozen at the point.} If $x$ is a regular point of $\vp$ and $R\le\frac1{16}$, then by Lemma~\ref{lem:capping} and $\Wp\le\Wm\le\Wb$ we have $\Wf(x,R)\le c\,\Wb(x,R)+cR$ and $\Wb(x,R)\le c\,\Wf(x,R)+cR$. Hence, if $\mu$-a.e. point is regular, the conditions $\int_\Omega\Wf(x,R)\,d\mu(x)<\infty$ and $\int_\Omega\Wb(x,R)\,d\mu(x)<\infty$ are equivalent.
\end{proof}

\section*{Statements and declarations}
\noindent{\bf Funding.} I. Chlebicka and A. Karppinen are supported by NCN grant no. 2019/34/E/ST1/00120.

\noindent{\bf Data availability.} Data sharing is not applicable to this article as no datasets were generated or analysed.

\noindent{\bf Conflict of interest.} The authors declare that they have no conflict of interest.

\noindent{\bf Declaration of generative AI and AI-assisted technologies in the manuscript preparation process.} The work on this project started in 2021 and the majority of the outcome is  produced AI-free. During the preparation of the current version the authors used Claude (Anthropic) to check arguments and references against the cited sources, to propose and draft parts of the text and of some proofs, and to edit the language. After using this tool, the authors reviewed, verified and edited the content as needed and take full responsibility for the content of the published article.

\end{document}